\documentclass[10pt,reqno,twoside]{amsart}
\usepackage[numbers]{natbib}
\usepackage{amssymb,mathrsfs,graphicx, enumerate}
\usepackage{amsmath,amsfonts,amssymb,amscd,amsthm}
\usepackage{graphicx,colortbl,here,tcolorbox}
\usepackage{caption}

\usepackage{hyperref}
\usepackage{enumitem}
\usepackage{upgreek}
\usepackage{bm}

\newcommand{\opnorm}[1]{{ \vert\kern-0.25ex \vert\kern-0.25ex \vert #1 
   \vert\kern-0.25ex \vert\kern-0.25ex \vert}}

\newtheorem{theorem}{Theorem}[section]
\newtheorem{lemma}{Lemma}[section]

\newtheorem{proposition}{Proposition}[section]
\newtheorem{remark}{Remark}[section]

\newcommand{\bbr}{\mathbb {R}}
\newcommand{\R}{\mathbb {R}}

\newcommand{\e}{\e}

\newcommand{\mb}{\mathbf}

\newcommand{\eps}{\varepsilon}
\newcommand{\s}{\sigma}

\newcommand{\wt}{\widetilde}

\newcommand{\deltas}{\delta_S}
\newcommand{\deltar}{\delta_R}
\newcommand{\weak}{\rightharpoonup}
\newcommand{\weakstar}{\overset{*}{\rightharpoonup}}
\newcommand{\di}{\displaystyle}

 \newcommand{\bmat}{\begin{pmatrix}} 
  \newcommand{\emat}{\end{pmatrix}}
\allowdisplaybreaks[4]
\usepackage{natbib}  

\usepackage{fancyhdr}
\usepackage[left=2.30cm, right=2.30cm, top=2.50cm, bottom=2.50cm]{geometry}

\usepackage{tikz}
\usetikzlibrary{arrows.meta}
\begin{document}
\title{Asymptotic Stability of Composite Viscous Shock-Rarefaction Waves under Periodic Perturbations for the Barotropic Navier-Stokes Equations}


\author{Shenglun Yan}

\address[Shenglun Yan]{%
  \newline
  Academy of Mathematics and Systems Science,
  \newline
  Chinese Academy of Sciences, Beijing 100190, P. R. China
  \newline
  School of Mathematical Sciences,
  \newline
  University of Chinese Academy of Sciences, Beijing 100049, P. R. China
}
\email{yansl25@amss.ac.cn}

\date{\today}

\begin{abstract}
We establish the asymptotic stability of composite waves consisting of a rarefaction wave and a viscous shock for the one-dimensional barotropic Navier-Stokes equations under periodic perturbations at both spatial far-field. For sufficiently small wave strengths and initial perturbations, with the periodic amplitudes controlled by the wave strengths, we prove the existence of a unique global strong
solution converging uniformly in space to the composite wave with a time-dependent shock shift. The shift grows at the speed of $O(\sqrt{t})$ and its velocity tends to zero. Compared to \cite{KVW2023}, we extends the corresponding stability result for constant far-field states to non-localized periodic perturbations. The main difficulties arise from the spatial non-integrability of the periodic backgrounds and their coupling with the wave profiles and the shift. We overcome these difficulties by constructing an ansatz matching the evolving periodic solutions and adapting the method of $a$-contraction with shifts. Local solvability under periodic far-field conditions and time-integrable residual estimates provide the basis for the
global stability analysis.
\end{abstract}

\maketitle

\tableofcontents

\maketitle

\section{\label{sec:introduct}Introduction}
The one-dimensional (1-d) compressible isentropic Navier–Stokes (N-S) equations in the Lagrangian coordinates read
\begin{equation}\label{eq:NS}
    \left\{
    \begin{aligned}
       &v_t- u_x =0,\qquad \quad\quad x\in\bbr,\ t\geq 0,\\
       &u_t  +p(v)_x=  (\mu\frac{u_x}{v})_x, 
    \end{aligned}
    \right.
\end{equation}
where  the unknown functions $v=v(t,x)>0$, and  $u(t,x)$  represent respectively the specific volume, and the velocity of the gas. 
The   pressure function $p$ is  given by the well-known $\gamma-$law 
\[
p(v)=bv^{-\gamma},
\]
where $b>0, \gamma>1$ are both constants depending on the fluid, and  the constant  $\mu>0$ corresponds to the viscosity coefficient. Without loss of generality, we  normalize two of the   constants as $\mu=1$ and $b=1$.
The system is then endowed with initial values:
$$
(v,u)(0, x)=(v_0(x), u_0(x)), \qquad x\in \bbr.
$$
We  consider initial values have the following far-field behavior, that is,
\begin{equation}\label{eq:in}
    (v_0, u_0)(x) \rightarrow \left\{
    \begin{aligned}
       &(\overline{v}_{-}, \overline{u}_{-}) + (\phi_{0-}, \psi_{0-})(x) & \text{as } x \rightarrow -\infty, \\ 
       &(\overline{v}_{+}, \overline{u}_{+}) + (\phi_{0+}, \psi_{0+})(x) &\text{as } x \rightarrow +\infty,
    \end{aligned}
    \right.
\end{equation}
where \(\overline{v}_{-} > 0\), \(\overline{v}_{+} > 0\), \(\overline{u}_{-}\) and \(\overline{u}_{+}\) are constants, \((\phi_{0-}, \psi_{0-}) \in \bbr^2\) and \((\phi_{0+}, \psi_{0+}) \in \bbr^2\) are periodic functions with periods \(\pi_{-} > 0\) and \(\pi_{+} > 0\), respectively. Besides, we assume that the periodic perturbations in \eqref{eq:in}
have zero averages,
\begin{equation}\label{zero-mass}
    \int_{0}^{\pi_{-}} (\phi_{0-}, \psi_{0-})(x) dx = 0 \quad \text{and} \quad \int_{0}^{\pi_{+}} (\phi_{0+}, \psi_{0+})(x) dx = 0.
\end{equation}
On top of its physical relevance, system \eqref{eq:NS} can be seen as the typical example of viscous conservation laws involving a physical viscosity. 
\vskip0.3cm
The large-time behavior of  solutions to \eqref{eq:NS}, with initial values verifying \eqref{eq:in},  is closely related to the Riemann problem of the associated  Euler equations: 

\begin{equation}\label{eq:E}
    \left\{
    \begin{aligned}
       &v_t- u_x =0,\\
       &u_t  +p(v)_x= 0, 
    \end{aligned}
    \right.
\end{equation}
with the Riemann initial data
\begin{equation}\label{eq:Ei}
    (v,u)(t=0,x)=\left\{
    \begin{aligned}
       &(v_L,u_L),\quad x<0,\\
       &(v_R,u_R),\quad x>0, 
    \end{aligned}
    \right.
\end{equation}
corresponding to the end states \eqref{eq:in}.
\subsection{Rarefaction wave and shock wave for the inviscid model}
Let us first describe the well-known solution  of the Riemann problem for the inviscid model \eqref{eq:E}-\eqref{eq:Ei}, first proposed and solved by Riemann \cite{Riemann-1860} in the 1860s. This system of conservation laws is   strictly hyperbolic. This means that the derivative of the flux function $(-u,p(v))$ with respect to the conserved variables, about a fixed  state $(v,u)\in \R_+\times \R$:
$$
\left(
\begin{array}{cr}
0&-1\\
p'(v)&0
\end{array}
\right)
$$
is diagonalizable with real distinct eigenvalues. Note that this matrix defined the waves generated by the linearization of the system \eqref{eq:E} about this fixed state $(v,u)\in \R_{+}\times \R$.
Its  eigenvalues $\lambda_1=-\sqrt{-p'(v)}<0$ and  $\lambda_2=\sqrt{-p'(v)}>0$ generate both characteristic fields which are  genuinely nonlinear. 
These families are completely defined through their associated curves in the states plane $\bbr_{+}\times \R$.

For any  $(v_R,u_R)\in \R_{+}\times \R$, the 1-rarefaction curve $R_1(v_R,u_R)$ corresponds to the integral curve of the  first eigenvalue $\lambda_1$, and  is defined by  
\begin{equation}\label{eq:R_1}
 R_1 (v_R,u_R):=\left\{ (v, u)\Bigg{ |}v<v_R ,~u=u_R-\int^v_{v_R}
 \lambda_1(s) ds\right\}.
\end{equation}
The 2-rarefaction curve $R_2$ can be defined in the same way from the second eigenvalue  $\lambda_2$.  
For any initial values of the Riemann problem \eqref{eq:Ei}, the solution $(v^r,u^r)$ of \eqref{eq:E} is the 1-rarefaction wave defined as 
\begin{equation} \label{BESintro}
\lambda_1\left(v^r\left(\frac{x}{t}\right)\right)  = \begin{cases}
\lambda_1(v_L) , \qquad \ x < \lambda_1(v_L)t, \\[2mm]
\di\frac{x}{t}, \qquad  \lambda_1(v_L) t\leq x \leq  \lambda_1(v_R)t, \\[2mm]
\lambda_1(v_R), \qquad  x > \lambda_1(v_R)t,
\end{cases}
\end{equation}
together with 
\begin{equation}\label{rareintro}
z_1\left(v^r\left(\frac{x}{t}\right), u^r\left(\frac{x}{t}\right)\right)=  z_1 (v_L, u_L)=z_1 (v_R,u_R),
\end{equation}
where $\di z_1(v,u)=u+\int^v \lambda_1(s)ds$ is called the 1-Riemann invariant to the Euler equation \eqref{eq:E}.  The case of 2-rarefaction wave is treated similarly from the second eigenvalue $\lambda_2$.

Now, we turn to shock wave. We can define the shock curves using the Rankine-Hugoniot condition, as the one-parameter family of all the $(v,u)$  such that there exists $\sigma$ with:
\begin{equation}\label{RH}
\begin{array}{l} -\sigma(v_R-v)-(u_R-u)=0,\\[2mm]
 -\sigma(u_R-u)+(p(v_R)-p(v))=0.
\end{array}
\end{equation}

The general theory shows that this condition defines actually two curves that meet at the point $(v_R,u_R)$. For the value $\di\sigma=-\sqrt{-\frac{p(v_R)-p(v)}{v_R -v}}$, we note the 1-shock curve $S_1(v_R,u_R)$ as following
\begin{equation}\label{eq:S_1}
    S_1(v_R,u_R)
=\left\{\left(v,\ u_R+
\sqrt{(v-v_R)(v_R^{-\gamma}-v^{-\gamma})}\right):\ v>v_R\right\}.
\end{equation}
For the value $\di \sigma=\sqrt{-\frac{p(v_R)-p(v)}{v_R -v}}$, we note the 2-shock curve $S_2(v_R,u_R)$ as following
\begin{equation}\label{eq:S_2}
    S_2(v_R,u_R)
=\left\{\left(v,\ u_R+
\sqrt{(v_R-v)(v^{-\gamma}-v_R^{-\gamma})}\right):\ 0<v<v_R\right\}.
\end{equation}
Whenever $(v_L,u_L)\in S_1(v_R,u_R)\cup S_2(v_R,u_R)$, the solution $(v^s,u^s)$ to \eqref{eq:E}-\eqref{eq:Ei} with with the left state$(v_L,u_L)$ and right state $(v_R,u_R)$, is given by the discontinuous traveling wave defined as
\begin{equation} \label{BERintro}
 (v^s,u^s)(t,x)= \begin{cases}
(v_L,u_L) , \qquad x < \sigma t, \\
(v_R,u_R), \qquad x > \sigma t.
\end{cases}
\end{equation}

\subsection{Juxtaposition of a shock and a rarefaction for the inviscid model.} 
For the given state $(\overline{v}_{+},\overline{u}_{+})\in \bbr_{+}\times \R$, we can take $(v_m,u_m)\in S_2(\overline{v}_{+},\overline{u}_{+})$ and take $(\overline{v}_{-},\overline{u}_{-})\in R_1(v_m,u_m)$. Then, we define the juxtaposition of 1-rarefaction wave and 2-shock wave as following 
\begin{equation}\label{eq:juxtaposition}
\di (v,u)(t,x):=(v^r,u^r)\left(\frac{x}{t}\right)+(v^s,u^s)(t,x)-(v_m,u_m).
\end{equation}
Here, referring to \eqref{BESintro} and \eqref{rareintro}, $(v^r,u^r)$ is defined as following
\begin{equation*} 
\lambda_1\left(v^r\left(\frac{x}{t}\right)\right)  = \begin{cases}
\lambda_1(\overline{v}_{-}) , \qquad \di \frac{x}{t} < \lambda_1(\overline{v}_{-}), \\[2mm]
\di\frac{x}{t}, \qquad  \lambda_1(\overline{v}_{-}) \leq \frac{x}{t} \leq  \lambda_1(v_m), \\[2mm]
\lambda_1(v_m), \qquad \di \frac{x}{t}  > \lambda_1(v_m),
\end{cases}
\end{equation*}
together with 
\begin{equation*}
z_1\left(v^r\left(\frac{x}{t}\right), u^r\left(\frac{x}{t}\right)\right)=  z_1 (\overline{v}_{-}, \overline{u}_{-})=z_1 (v_m,u_m).
\end{equation*}
Referring to \eqref{BERintro}, $(v^s,u^s)$ is defined as following
\begin{equation*}
 (v^s,u^s)(t,x)= \begin{cases}
(v_m,u_m) , \qquad\di \frac{x}{t} < \sigma , \\[2mm]
(\overline{v}_{+},\overline{u}_{+}), \qquad \di \frac{x}{t} > \sigma.
\end{cases}
\end{equation*}
Therefore, \eqref{eq:juxtaposition} can be written as follows in different regions
\begin{equation*} 
(v,u)(t,x)= \begin{cases}
\di(v^r,u^r)\left(\frac{x}{t}\right)=(\overline{v}_{-},\overline{u}_{-}),\quad x\leq \lambda(\overline{v}_{-})t, \\[2mm]
\di(v^r,u^r)\left(\frac{x}{t}\right),\quad \lambda(\overline{v}_{-})t\leq x\leq \lambda_1(v_m)t,\\[2mm]
(v_m,u_m), \quad  \lambda_1(v_m)t\leq x<\s t, \\[2mm]
(\overline{v}_{+},\overline{u}_{+}), \quad x>\s t.
\end{cases}
\end{equation*}
To facilitate readers' understanding, we draw the following figure~\ref{fig:composite-wave-regions} that illustrates the wave regions in the \(x\)-\(t\) plane and the slice $t=t_*$.

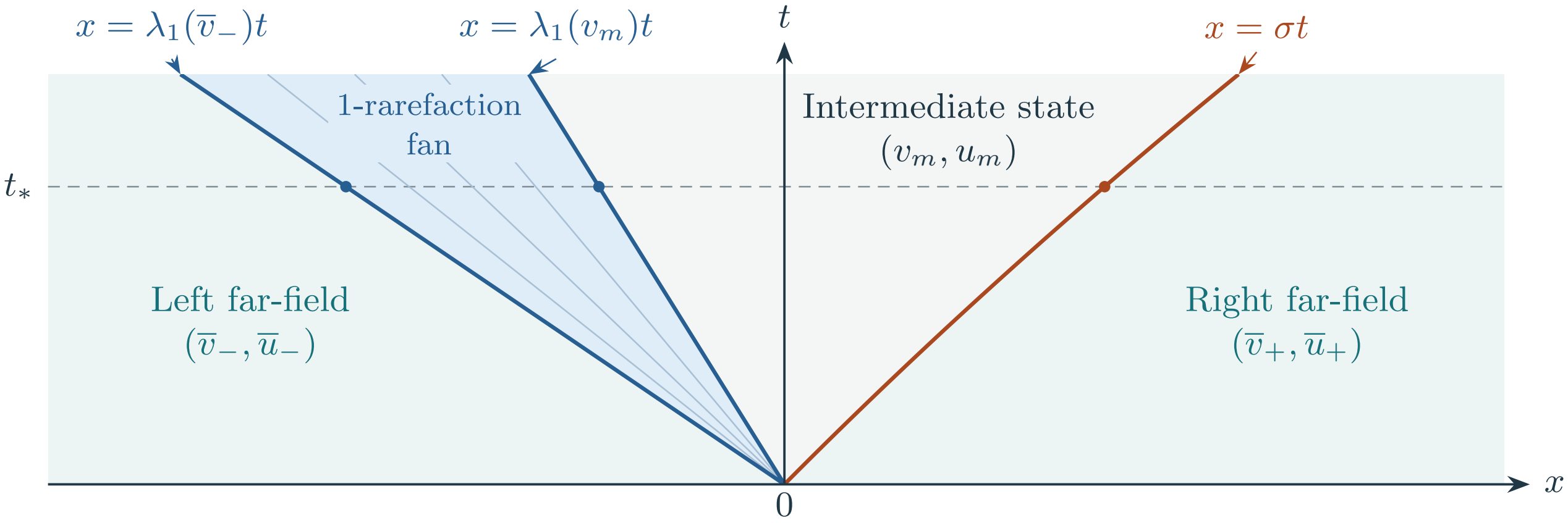
\begin{figure}[H]
\centering
\begingroup
\definecolor{cwInk}{HTML}{203746}
\definecolor{cwBlue}{HTML}{285F93}
\definecolor{cwOrange}{HTML}{AA4820}
\definecolor{cwTeal}{HTML}{16717B}
\definecolor{cwFan}{HTML}{DFEDF9}
\definecolor{cwTail}{HTML}{ECF5F4}
\definecolor{cwPlateau}{HTML}{F4F6F5}

\resizebox{\linewidth}{!}{%
\begin{tikzpicture}[
  font=\small, text=cwInk,
  axis/.style={-{Stealth[length=2mm]}, draw=cwInk, semithick},
  guide/.style={draw=cwInk!55, densely dashed, thin},
  rare/.style={draw=cwBlue, line width=1pt},
  shock/.style={draw=cwOrange, line width=1pt},
  core/.style={draw=cwInk, line width=1pt},
  periodic/.style={draw=cwTeal, densely dashed, line width=1pt},
  panel/.style={anchor=west, font=\small\bfseries},
  region/.style={align=center, inner sep=2pt},
  legend/.style={anchor=west, inner sep=1pt, font=\footnotesize}
]
\def\xLeft{-6.55}
\def\xRight{6.4}
\def\tTop{3.65}
\def\tSample{2.65}
\def\xFanL{-3.9}
\def\xFanR{-1.65}

\pgfmathsetmacro{\xFanLTop}{\xFanL*\tTop/\tSample}
\pgfmathsetmacro{\xFanRTop}{\xFanR*\tTop/\tSample}
\pgfmathdeclarefunction{cwtrack}{1}{%
  \pgfmathparse{.99*(#1)+.032*(#1)^2}}
\pgfmathsetmacro{\xShock}{cwtrack(\tSample)}
\pgfmathsetmacro{\xShockTop}{cwtrack(\tTop)}

\begin{scope}
  \clip (\xLeft,0) rectangle (\xRight,\tTop);
  \fill[cwTail] (\xLeft,0) rectangle (\xRight,\tTop);
  \fill[cwPlateau] (\xFanRTop,\tTop) -- (0,0)
    -- plot[domain=0:\tTop,samples=50] ({cwtrack(\x)},\x) -- cycle;
  \fill[cwFan] (0,0) -- (\xFanLTop,\tTop) -- (\xFanRTop,\tTop) -- cycle;
  \draw[guide] (\xLeft,\tSample) -- (\xRight,\tSample);
  \foreach \fraction in {.25,.50,.75}{
    \draw[cwBlue!40, thin] (0,0)
      -- ({\xFanLTop+\fraction*(\xFanRTop-\xFanLTop)},\tTop);
  }
  \draw[rare] (\xFanLTop,\tTop) -- (0,0) -- (\xFanRTop,\tTop);
  \draw[shock] plot[domain=0:\tTop,samples=60] ({cwtrack(\x)},\x);
\end{scope}

\draw[axis] (\xLeft,0) -- (6.63,0) node[right] {\(x\)};
\draw[axis] (0,0) -- (0,3.94) node[above] {\(t\)};
\node[below,inner sep=2pt] at (0,0) {\(0\)};
\node[left] at (\xLeft,\tSample) {\(t_*\)};
\node[text=cwBlue] (fanLeftLabel) at (-5.45,4.07)
  {\(x=\lambda_1(\overline{v}_-)t\)};
\node[text=cwBlue] (fanRightLabel) at (-2.03,4.07)
  {\(x=\lambda_1(v_m)t\)};
\node[text=cwOrange] (shockLabel) at (4.20,4.07)
  {\(x=\sigma t\)};
\draw[rare,thin,-{Stealth}] (fanLeftLabel.south) -- (\xFanLTop,\tTop);
\draw[rare,thin,-{Stealth}] (fanRightLabel.south) -- (\xFanRTop,\tTop);
\draw[shock,thin,-{Stealth}] (shockLabel.south) -- (\xShockTop,\tTop);

\node[region,text=cwTeal] at (-4.75,1.42)
  {Left far-field\\$(\overline{v}_{-},\overline{u}_{-})$};
\node[region,font=\footnotesize,text=cwBlue,fill=cwFan] at (-3.16,3.21)
  {\(1\)-rarefaction\\fan};
\node[region] at (1.46,3.14)
  {Intermediate state\\\((v_m,u_m)\)};
\node[region,text=cwTeal] at (4.56,1.42)
  {Right far-field\\$(\overline{v}_+,\overline{u}_+)$};
\fill[cwBlue] (\xFanL,\tSample) circle (1.45pt) (\xFanR,\tSample) circle (1.45pt);
\fill[cwOrange] (\xShock,\tSample) circle (1.45pt);
\end{tikzpicture}%
}
\endgroup
\caption{A \(1\)-rarefaction wave and a viscous \(2\)-shock with periodic
far fields.}
\label{fig:composite-wave-regions}
\end{figure}

\subsection{Previous time-asymptotic results for the viscous model}
For the Cauchy problem, Mellet-Vasseur \cite{MV2008} established global existence and uniqueness of strong solutions for \eqref{eq:NS}. This well-posedness theory will be used in Section \ref{sec-slon} for the cutoff approximation under periodic far-field conditions.

The time-asymptotic behavior of the solution to \eqref{eq:NS} depends on whether the associated Riemann solution to the associated inviscid model \eqref{eq:E}-\eqref{eq:Ei} involves shock waves or rarefaction waves. In the case where \eqref{eq:Ei} is a shock, the viscous counterpart   for \eqref{eq:NS}, called viscous shock, is the traveling wave $(\wt v^S(x-\sigma t), \wt  u^S(x-\sigma t))$ defined by the following ODE:
\begin{equation}\label{VSintro}
\left\{
\begin{array}{ll}
\di -\sigma (\wt v^S)^\prime-( \wt u^S)^\prime=0,\\[3mm]
\di -\sigma( \wt u^S)^\prime+(p( \wt v^S))^\prime=\Big(\frac{( \wt u^S)^\prime}{ \wt v^S}\Big)^\prime,\\[3mm]
\di ( \wt v^S, \wt u^S)(-\infty)=(v_L, u_L), \qquad ( \wt v^S, \wt u^S)(+\infty)=(v_R, u_R).
\end{array}
\right.
\end{equation}
A viscous shock is a smooth traveling-wave solution of the compressible Navier-Stokes equations connecting two constant end states. Integration of the traveling-wave equations shows that the end states and the wave speed satisfy the Rankine-Hugoniot relations for the corresponding Euler shock. 

The nonlinear stability of viscous shocks has been studied extensively for localized initial perturbations. Matsumura-Nishihara \cite{MN1985} proved the asymptotic stability of shock profiles for a one-dimensional model of compressible viscous gas under small perturbations with zero integral. Kawashima-Matsumura \cite{KM1985} treated traveling waves for several gas-dynamical systems, including a viscous heat-conducting ideal gas, by applying energy estimates to the integrated equations. For more general viscous conservation laws, foundational contributions were made by Liu \cite{Liu1985}, Goodman \cite{Goodman1986}, and Szepessy-Xin \cite{SzepessyXin1993}. For perturbations with nonzero integral, a translation of the shock can account for the component of the conserved excess in the direction of the jump between the end states. Other components may propagate away from the shock as diffusion waves.

Pointwise Green's function methods provide a more detailed description of the evolution near a viscous shock. Mascia-Zumbrun \cite{MZ2004} established nonlinear orbital stability and sharp decay rates for large-amplitude Lax shock profiles in a class of hyperbolic--parabolic systems under a spectral stability condition. Liu-Zeng \cite{LiuZeng2015} obtained detailed pointwise estimates for small perturbations of weak shocks in systems with physical viscosity. For the one-dimensional isentropic Navier-Stokes equations with density-dependent viscosity, Matsumura-Wang \cite{MW2010} and Vasseur-Yao \cite{VasseurYao2016} established stability of shocks of arbitrary amplitude for small perturbations with zero integral, under the respective assumptions on the viscosity law.

The large-time behavior of solutions toward rarefaction waves has been extensively studied for compressible viscous flows. Rarefaction waves arise as self-similar solutions to the Riemann problem for the corresponding Euler equations. For the Navier--Stokes equations, a smooth approximate rarefaction wave is often constructed through the Burgers equation and used as a reference profile in the energy
estimates. 

For a one-dimensional model of compressible viscous gas, Matsumura-Nishihara \cite{MN1986} proved the asymptotic stability of weak rarefaction waves by an energy method. They later established a global stability result for the barotropic system under suitable assumptions on the adiabatic exponent \cite{MN1992}. For the full compressible Navier-Stokes equations, Nishihara-Yang-Zhao \cite{NYZ2004} studied the nonlinear stability of strong rarefaction waves under suitable small initial perturbations. We refer to these works and the references therein for further results on rarefaction waves in one-dimensional viscous flows.

\subsection{Present works on periodic pertubation} We next review the stability of nonlinear waves under spatially
periodic perturbations at infinity. For one-dimensional convex scalar conservation laws, Xin-Yuan-Yuan studied the large-time behavior of shocks and rarefaction waves under such perturbations in both the inviscid and viscous settings
\cite{XYY2019,XYY2021}. In the viscous case, the periodic oscillations can contribute to the limiting shock shift even when they have zero mean over each period. In particular, the limiting shift reflects both the localized part of the initial perturbation and the evolution of the periodic tails.

For the one-dimensional isentropic Navier-Stokes equations, Huang-Yuan \cite{HY2021} proved the asymptotic stability of a large-amplitude viscous shock under small periodic perturbations satisfying a zero-mass-type compatibility condition. They constructed an ansatz that matches the two time-dependent periodic solutions at spatial infinity, which made it possible to estimate the remaining perturbation in a Sobolev space on the whole line. Chang-He-Ma \cite{ChangHeMa2024} studied the corresponding strong-shock stability problem on the half-line. In three dimensions,
Huang-Xu-Yuan \cite{HXY22} established the stability of planar rarefaction waves under periodic perturbations, and Yuan \cite{QianYuan2025} obtained stability results for planar viscous shocks with spatial oscillations. Periodic-perturbation results have also been obtained for rarefaction waves in the Navier-Stokes-Korteweg
system \cite{ChenLi2024} and separately for viscous shocks and rarefaction waves in the Navier-Stokes-Poisson system
\cite{LiMeiYuan2025}.

For composite waves in the one-dimensional full compressible
Navier-Stokes equations, Yuan-Yuan \cite{YuanYuan2022} proved stability of two viscous shocks under periodic perturbations at the two ends, with a separate limiting shift for each shock. Liu-Wang-Xu \cite{LiuWangXu2023} considered the superposition of a viscous contact wave and two rarefaction waves under a common zero-mean periodic perturbation of the conserved variables. In both cases,
constructing an ansatz that captures the far-field
oscillations is central to the energy estimates.

\subsection{Introduction of $a$-contraction method} The method of \(a\)-contraction with shifts was derived from the relative entropy approach to the stability of shocks. L\'eger and Vasseur \cite{LegerVasseur2011} established stability of type \(L^2\) up to a shift for extremal shocks and certain contact discontinuities of hyperbolic systems. Kang and Vasseur \cite{KangVasseur2016} developed contraction criteria based on a relative entropy functional with different weights on the two sides of the moving discontinuity. For small extrenal shocks, Golding, Krupa, and Vasseur \cite{GKV2023} showed that the difference between the two weights can be chosen proportional to the strength of the shock.

In the viscous setting, Kang and Vasseur \cite{KangVasseur2017} proved \(L^2\)-contraction up to a shift for scalar viscous shocks under suitable assumptions on the flux. For the one-dimensional barotropic Navier-Stokes equations, they established a weighted contraction estimate for small-amplitude viscous shocks in a class allowing large perturbations \cite{Kang-V-NS17}. Their proof uses an effective velocity, a smooth weight tied to the shock profile, and a nonlinear Poincar\'e-type inequality. The smallness of the shock strength is significant in this framework. Choi-Kang-Kwon et al. \cite{CKKV2020} extended the
contraction framework to large perturbations of traveling waves in a hyperbolic-parabolic system arising from a chemotaxis model. However, the $a$-contraction method has limitations. Blochas and Cheng \cite{BlochasCheng2026} showed that \(a\)-contraction can fail for sufficiently strong viscous shocks in certain models.

An important application of the method is the stability of composite waves. Kang-Vasseur-Wang \cite{KVW2023} proved the time-asymptotic stability of the superposition of \(1\)-rarefaction wave and a viscous \(2\)-shock for the one-dimensional barotropic Navier-Stokes equations. The weighted relative entropy estimate combines the dissipation associated with the shifted shock and the favorable sign of the rarefaction terms. The separation of the two waves, including the effect of the shock shift, is used to control their interaction. Han-Kang-Kim \cite{HKK2023} treated two viscous shocks with independently small strengths and a separate shift for each shock. For the full Navier-Stokes-Fourier equations, Kang-Vasseur-Wang \cite{KVW2025} proved stability of a composite wave consisting of a viscous shock, a viscous contact wave, and a rarefaction wave. Han et al. \cite{HanEtAl2026} applied the method to the half-line inflow problem for the superposition of a degenerate boundary layer, a rarefaction wave, and a viscous shock. Further developments include the stability of composite weak planar
waves for general multidimensional viscous systems \cite{Meng2025} and the analysis of weak viscous shocks, including the requisite profile derivative estimates, for general one-dimensional viscous systems \cite{KMV2026}.

The method of $a$-contraction with shift in the viscous cases relies on the following Poincar\'e type inequality (see \cite[Lemma 2.9]{Kang-V-NS17}).  
\begin{lemma}\label{lem-poin}
For any $f:[0,1]\to\bbr$ satisfying $\di\int_0^1 y(1-y)|f'|^2 dy<\infty$, 
\begin{equation}\label{poincare}
\int_0^1\Big|f-\int_0^1 f dy \Big|^2 dy\le \frac{1}{2}\int_0^1 y(1-y)|f'|^2 dy.
\end{equation}
\end{lemma}

\subsection{Main result}
In \cite{KVW2023}, the authors considered the asymptotic stability of composite waves of viscous shock and rarefaction for 1-d Navier-Stokes equation \eqref{eq:NS}. Therefore, a natural question arises:
\begin{tcolorbox}
When the far-field behavior of the initial data is periodic \eqref{eq:in}, is there still a similar conclusion as in \cite{KVW2023}?
\end{tcolorbox}
This article provides a positive answer to this question. We have proven that when the amplitude of the spatial periodic oscillation is less than the intensity of the shock wave and the rarefaction wave, the asymptotic behavior of \eqref{eq:NS} is the juxtaposition of a rarefaction wave and  a shock wave with a shift $\mathscr{X}(t)$. The specific expression is as follows.

\begin{theorem}\label{thm:main}
For a given constant state $(\overline{v}_+,\overline{u}_+)\in\bbr_+\times\bbr$, there exist constants $\delta_0, \eps_0>0$ such that the following holds true.\\
For any $(v_m,u_m)\in S_2(\overline{v}_+,\overline{u}_+)$ and $(\overline{v}_-,\overline{u}_-)\in R_1(v_m,u_m)$ such that 
$$|\overline{v}_+-v_m|+|v_m-\overline{v}_{-}|\leq \delta_0,$$ 
denote $(v^r,u^r)\left(\frac{x}{t}\right)$ the 1-rarefaction in \eqref{eq:E} with end states $(\overline{v}_-,\overline{u}_-)$ and $(v_m,u_m)$, and $(\tilde{v}^S,\tilde{u}^S)(x-\sigma t)$ the 2-viscous shock solution of  \eqref{VSintro} with end states $(v_m,u_m)$ and $(\overline{v}_+,\overline{u}_+)$.
Let $(v_0, u_0)$ be  any initial data such that 
\begin{equation}\label{eq:i-p}
\sum_{\pm}\|(v_0,u_0)-(\overline{v}_{\pm}+\phi_{0\pm},\overline{u}_{\pm}+\psi_{0\pm})\|_{H^3(\bbr_{\pm})} < \eps_0,\quad \text{and} \quad 
(v_0,u_0)\in H^1_{\mathrm{loc}}(\mathbb R),
\end{equation}
where $\bbr_- :=-\bbr_+ = (-\infty,0)$. Furthermore, we assume that 
\[\eps_{\mathrm{per}}:=\sum_{\pm}\|(\phi_{0\pm},\psi_{0\pm})\|_{H^3(\pi_\pm)}\leq \min\{|\overline{v}_+-v_m|,|v_m-\overline{v}_{-}|\}.\]
 Then,  the compressible Navier-Stokes system \eqref{eq:NS} admits a unique global-in-time solution $(v,u)$. Moreover, there exists an absolutely continuous shift $\mathscr{X}(t)$ such that
 \begin{align}
\begin{aligned}\label{ext-main}
&v(t,x)- \Big( v^r\left(\frac{x}{t}\right)+\wt v^S(x-\s t-\mathscr{X}(t))-v_m +\wt v^{\mathrm{per}}(t,x)\Big) \in C(0,+\infty;H^1(\bbr)),\\
& u(t,x)- \Big( u^r\left(\frac{x}{t}\right)+\wt u^S(x-\s t-\mathscr{X}(t))-u_m +\wt u^{\mathrm{per}}(t,x)\Big) \in C(0,+\infty;H^1(\bbr)),\\
& u_{xx}(t,x)-\wt u^S_{xx}(x-\s t-\mathscr{X}(t))-\wt u_{xx}^{\mathrm{per}}(t,x)\in L^2(0,+\infty; L^2(\bbr)).
\end{aligned}
\end{align}
Here, $\wt v^{\mathrm{per}}$ and $\wt u^{\mathrm{per}}$ are defined in \eqref{eq:ansatz-per}. In addition, as $t\to+\infty$,
\begin{equation}\label{con}
\sup_{x\in\bbr}\Big|(v,u)(t,x)-  \Big(v^r\left(\frac{x}{t}\right)+\wt v^S(x-\s t-\mathscr{X}(t))-v_m,u^r\left(\frac{x}{t}\right)+\wt u^S(x-\s t-\mathscr{X}(t))-u_m \Big) \Big| \to 0,
\end{equation}
and
\begin{equation}\label{as}
\lim_{t\rightarrow \infty}\frac{\mathscr{X}(t)}{\sqrt{t}}=0,\quad \lim_{t\rightarrow \infty}\dot {\mathscr{X}}(t) =0.
\end{equation}
\end{theorem}
Although the form of this theorem is quite similar to \cite[Theoem 1.1]{KVW2023}, this generalization is \textbf{non-trivial} due to the far-field non-integrability of the periodic initial value. Therefore, although we generally follow the approach of \cite{KVW2023}, there are still fundamental difficulties. The difficulties are mainly reflected in the following aspects.
\begin{itemize}
    \item The first difficulty lies in constructing a new ansatz. Compared to \cite{KVW2023}, the new ansatz should match the periodic solutions at both ends at far-field on the left and right, while allowing the periodic correction $\wt v^{\mathrm{per}}$ and $\wt u^{\mathrm{per}}$ to transition along the composite wave structure of "left state - intermediate state - right state".

    \item  New residuals (see \eqref{eq:sws-u} and \eqref{eq:f1f2}) arise under the new ansatz. The main difficulty is that the periodic perturbations are not spatially integrable and interact with both wave profiles and the time-dependent shift defined by \eqref{X(t)}. To overcome this difficulty, we exploit the equations satisfied by the periodic solutions to \eqref{eq:NS} to cancel the non-integrable contributions from the far-field. The remaining terms are controlled by combining the exponential decay of priodic perturbations (see Lemma \ref{lem: period}) with the spatial structure of the composite wave (see Lemma \ref{lem:esti-intp}) and the bound on the shift velocity in \eqref{eq:xprop}. This yields the time-integrable residual bounds in \eqref{res-est}, which allow us to close the weighted relative entropy and higher-order energy estimates.

    \item Another difficulty concerns the effective-velocity formulation $h=u-(\ln v)_x$ in the presence of periodic far-field oscillations. To match the periodic effective velocities at both spatial infinities, we modify the ansatz as in \eqref{eq:ansatz-h}. This matching is essential to obtaining the finite-energy estimate \eqref{eq:hhe}, as the periodic derivatives themselves are generally not belong to $L^2(\bbr)$. However, differentiating the periodic corrections produces additional residuals, including $R_3$ in \eqref{eq:f1f2}, involving the interpolation profiles and the shift velocity. We exploit the periodic equations to cancel the
    non-integrable far-field contributions, and control the remaining terms using the exponential decay of the periodic solutions, the interpolation estimates in Lemma \ref{lem:esti-intp}, and the preliminary bound \eqref{dxbound} on $\dot{\mathscr X}$. This yields the time-integrable residual estimates in Lemma \ref{lem:res-est}, allowing the modified ansatz to be used in the weighted relative entropy argument.

    \item Since the periodic backgrounds are not spatially integrable, constructing local strong solutions under periodic far-field conditions is also a difficulty. We introduce a smooth ansatz connecting the two periodic solutions and truncate it to apply the conclusion abouy constant far-field states. The key step is to control the truncation errors and derive uniform estimates for the corresponding perturbations, which yield a uniform existence interval and preserve a positive lower bound for the specific volume; see \eqref{eq:all-uniform} and \eqref{eq:v-uniform}. A compactness argument then gives a local strong solution, while uniqueness follows from an energy estimate for the difference of two solutions. This construction establishes the local solvability framework needed to extend the a priori estimates to global stability under periodic far-field conditions. Please see Proposition~\ref{prop:soln} for details.
\end{itemize}

The rest of this paper is organized as follows. Section 2 collects preliminary estimates for the relative quantities, the wave profiles, and the periodic solutions. In  Section \ref{sec-thm}, we construct the ansatz and the shift and state the main a priori estimates. Section \ref{sec-acontraction} is devoted to the wave interaction and residual estimates, as well as the weighted relative entropy estimates in the effective-velocity variables. In Section\ref{sec-vu}, we derive further energy estimates in the original variables and complete the proof of the a priori estimates. Section \ref{sec-slon} establishes local existence and uniqueness under periodic far-field conditions through cutoff approximation and uniform estimates. In Section \ref{sec:main}, we prove global existence and the large-time behavior. A brief conclusion is given in Section 8. 

\section{Basic Estimates}
\subsection{Relative quantities}

As explained in the introduction, the $a$-contraction with shifts theory is based on the relative entropy, and the specific volume variable $v\in \bbr_{+}$ is of particular importance. 
 For any function $F$ defined on  $\bbr_{+}$, we define the associated relative quantity defined for  $v,w\in \R_+$ as 
$$
F(v|w)=F(v)-F(w)-F'(w)(v-w).
$$
We gather, in the following lemma, useful explicit inequalities on the relative quantities associated to the pressure $p(v)=v^{-\gamma}$, and the internal energy $Q(v)=v^{1-\gamma}/(\gamma-1)$. The proofs are simply based on Taylor expansions, and can be found in  \cite[Lemmas 2.4, 2.5 and 2.6]{Kang-V-NS17}

\begin{lemma}\cite{Kang-V-NS17}\label{lem-useful}
For given constants $\gamma>1$, and $\overline{v}_{-}>0$, their exist constants $C, \delta_*>0$, such that the following holds true.\\
1) For any $v,w$ such that  $0<w<2\overline{v}_{-}, 0<v\le 3\overline{v}_{-}$,
\begin{equation}\label{rel_Q}
 |v-w|^2\le C Q(v|w),
 \end{equation}
 \begin{equation}\label{rel_p}
 |v-w|^2\le C p(v|w).
 \end{equation}
2) For any $v, w>\overline{v}_{-}/2$,
\begin{equation}\label{pressure2}
|p(v)-p(w)| \le C |v-w|.
\end{equation}
3) For any $0<\delta<\delta_*$, and for any $(v, w)\in \bbr_{+}^2$ 
satisfying $|p(v)-p(w)|<\delta$, and  $|p(w)-p(\overline{v}_{-})|<\delta$, the following holds true:
\begin{equation}\label{p-est1}
p(v|w)\le \bigg(\frac{\gamma+1}{2\gamma} \frac{1}{p(w)} + C\delta \bigg) |p(v)-p(w)|^2,
\end{equation}
\begin{equation}\label{Q-est11}
Q(v|w)\ge \frac{p(w)^{-\frac{1}{\gamma}-1}}{2\gamma}|p(v)-p(w)|^2 -\frac{1+\gamma}{3\gamma^2} p(w)^{-\frac{1}{\gamma}-2}(p(v)-
p(w))^3,
\end{equation}
\begin{equation}\label{Q-est1}
Q(v|w)\le \bigg( \frac{p(w)^{-\frac{1}{\gamma}-1}}{2\gamma} +C\delta  \bigg)|p(v)-p(w)|^2.
\end{equation}
\end{lemma}

\subsection{Rarefaction wave}

We now recall important properties of the 1-rarefaction waves. Consider a $(v_m, u_m)$ in \eqref{eq:in}, and $(\overline{v}_{-},\overline{u}_{-})\in R_1(v_m, u_m)$.
Set $\overline{w}_{-} = \lambda_1(\overline{v}_{-}), w_m = \lambda_1(v_m)$, and
consider the Riemann problem for the inviscid Burgers equation:
\begin{equation} \label{BE}
\begin{cases}
\displaystyle w_t + ww_x = 0, \\
\displaystyle w(0, x) = w_0^r(x) = \begin{cases}
\overline{w}_{-},  \quad x < 0,\\
w_m,  \quad x > 0.
\end{cases}
\end{cases}
\end{equation}
If $w_{-} < w_m$, then \eqref{BE} has the rarefaction wave fan $w^r(t, x) = w^r(x/t)$ given by
\begin{equation} \label{BES}
w^r(t, x) = w^r(\frac{x}{t}) = \begin{cases}
\overline{w}_{-} , \qquad x < \overline{w}_{-}t, \\[2mm]
\di\frac{x}{t}, \qquad \overline{w}_{-}t \leq x \leq w_mt, \\[2mm]
w_m , \qquad x > w_mt.
\end{cases}
\end{equation}
 It is easy to check that the 1-rarefaction wave $(v^r, u^r)(t, x) = (v^r, u^r) (v^r, u^r)\left(\frac{x}{t}\right)$ to the Riemann problem \eqref{eq:E}-\eqref{eq:Ei}, defined in \eqref{BESintro}-\eqref{rareintro},  is given explicitly by
\begin{equation}\label{rare}
\begin{array}{ll}
  &\di\lambda_1\left(v^r\left(\frac{x}{t}\right)\right) = w^r\left(\frac{x}{t}\right), \\[4mm]
  &\di z_1\left(v^r\left(\frac{x}{t}\right), u^r\left(\frac{x}{t}\right)\right)=  z_1 (\overline{v}_{-}, \overline{u}_{-})=z_1 (v_m,u_m).
\end{array}
\end{equation}
 The self-similar 1-rarefaction wave $\di (v^r, u^r)\left(\frac{x}{t}\right)$ is Lipschitz continuous and satisfies the Euler system a.e. for $t>0$,
 \begin{equation}\label{E-ra}
    \left\{
    \begin{aligned}
       & v^r_t- u^r_x =0,\\
       &u^r_t  +p(v^r)_x= 0, 
    \end{aligned}
    \right.
\end{equation}
Let $\delta_R:=|v_m-\overline{v}_{-}|$ denote the strength of the rarefaction wave. Notice that $\delta_R\sim |u_m-u_{-}|$ by $\eqref{rare}_2$.

\subsection{Viscous shock wave}
We turn to the 2-viscous shock wave connecting $(v_m, u_m)$ and $(\overline{v}_{+},\overline{u}_{+})$ such that $(v_m, u_m)\in S_2(\overline{v}_{+},\overline{u}_{+})$. Recall the Rankine-Hugoniot condition \eqref{RH} and the Lax entropy condition
\begin{equation}\label{ec}
\lambda_2(\overline{v}_{+})<\sigma<\lambda_2(v_m).
\end{equation}
The Riemann problem \eqref{eq:E}-\eqref{eq:Ei} admits a unique 2-shock solution
\begin{equation}\label{Shock}
    (v^s,u^s)(t,x)=\left\{
    \begin{aligned}
       & (v_m,u_m),\quad x<\sigma t,\\
       &(\overline{v}_{+},\overline{u}_{+}),\quad x>\sigma t,
    \end{aligned}
    \right.
\end{equation}

By \eqref{RH}, it holds that
\begin{equation}
\sigma=\sqrt{-\frac{p(\overline{v}_{+})-p(v_m)}{\overline{v}_{+}-v_m}}.
\end{equation}

By introducing a new variable $\xi=x-\sigma t$, the the 2-viscous shock wave $(\wt v^S, \wt u^S)(\xi)$ satisfies the ODE
\begin{equation}\label{VS}
\left\{
\begin{array}{ll}
\di -\sigma (\wt v^S)^\prime-( \wt u^S)^\prime=0,\qquad\qquad ^\prime=\frac{d}{d\xi},\\[3mm]
\di -\sigma( \wt u^S)^\prime+(p( \wt v^S))^\prime=\Big(\frac{( \wt u^S)^\prime}{ \wt v^S}\Big)^\prime,\\[3mm]
\di ( \wt v^S, \wt u^S)(-\infty)=(v_m, u_m), \qquad ( \wt v^S, \wt u^S)(+\infty)=(\overline{v}_{+}, \overline{u}_{+}).
\end{array}
\right.
\end{equation}

The properties of the 2-viscous shock wave $( \wt v^S, \wt u^S)(\xi)$ can be listed as follows. The proof of this lemma can be found in \cite{MN1985}(see also \cite{Kang-V-NS17}).

\begin{lemma} \label{lem:ASW}
For any state  $(\overline{v}_{+},\overline{u}_{+})$, there exists a constant $C>0$ such that the following is true. For any end state such that $(v_m, u_m)\in R_2(\overline{v}_{+},\overline{u}_{+})$, there exists a unique solution  $( \wt v^S, \wt u^S)(\xi)$ to \eqref{VS}. Let $\delta_S$ denote the strength of the shock as $\delta_S:=|p(\overline{v}_{+})-p(v_m)|)(\sim|\overline{v}_{+}-v_m|\sim |\overline{u}_{+}-u_m|$). It holds that
\begin{equation*}
    \wt u^S_\xi<0, \qquad  \wt v^S_\xi >0,
\end{equation*}
	and
    \begin{align*}
& |\wt v^S(\xi) -v_m|\leq C\deltas\ e^{-C\delta_S |\xi|}, \quad \xi<0,\\[1mm]
& |\wt v^S(\xi) -\overline{v}_{+}|\leq C\deltas\ e^{-C\delta_S |\xi|}, \quad \xi>0,\\[1mm]
    &|( \wt v^S_\xi, \wt u^S_\xi)|\leq C\deltas^2\ e^{-C\delta_S |\xi|}, \quad\forall\xi\in\bbr,\\[1mm]
    &|( \wt v^S_{\xi\xi}, \wt u^S_{\xi\xi})|\leq C\delta_S |( \wt v^S_\xi, \wt u^S_\xi)|, \quad \forall\xi\in\bbr.
  \end{align*}	
\end{lemma}

\subsection{Composite waves of viscous shock and rarefaction}
We recall t
\begin{lemma}\cite{HY2021}\label{lem: period}
    Assume that \((v_0, u_0)(x) \in H^3(0, \pi)\) is periodic with period \(\pi > 0\) and average \((\overline{v}, \overline{u})\). Then there exists \(\varepsilon_{\text{per}} > 0\) such that if
    \begin{equation*}
    \|(v_0, u_0) - (\overline{v}, \overline{u})\|_{H^3(0, \pi)}\quad \text{is sufficiently small.}
    \end{equation*}
    Then, the problem \eqref{eq:NS} with initial data \((v_0, u_0)\) admits a unique periodic solution
    \begin{equation*}
    (v, u)(t,x) \in C(0, +\infty; H^k(0, \pi)),
    \end{equation*}
    which has same period and average as \((v_0, u_0)\). Moreover, it holds that
    \begin{equation}
    \|(v, u) - (\overline{v}, \overline{u})\|_{H^k(0, \pi)} \le C\|(v_0, u_0) - (\overline{v}, \overline{u})\|_{H^3(0, \pi)} e^{-\alpha t}, \quad t \ge 0, 
    \end{equation}
    where the constants \(C > 0\) and \(\alpha > 0\) are independent of \(\varepsilon\) and \(t\).
\end{lemma}
Given the end states $(\overline{v}_\pm, \overline{u}_\pm)\in\bbr_{+}\times\bbr$ in \eqref{eq:in}, we consider the case that there exists a unique intermediate state $(v_m, u_m)$ such that 
\begin{equation}
(\overline{v}_{-},\overline{u}_{-})\in R_1(v_m, u_m), \qquad  (v_m, u_m)\in S_2 (\overline{v}_{+}, \overline{u}_{+}).
\end{equation}
We note $(v_{\pm},u_{\pm})$ as the solution of \eqref{eq:NS} of the initial data $(\overline{v}_{\pm}+\phi_{0\pm},\overline{u}_{-}+\psi_{0\pm}) $ defined in \eqref{eq:i-p}. The existence of $(v_{\pm},u_{\pm})$ are guaranteed by Lemma \ref{lem: period}. We will consider a superposition wave:
\begin{equation}\label{SW}
\left( v^r\left(\frac{x}{t}\right)+\wt v^S(x-\s t)-v_m, u^r\left(\frac{x}{t}\right)+\wt u^S(x-\s t)-u_m \right),
\end{equation}
where $( v^r,  u^r)\left(\frac{x}{t}\right)$ is the 1-rarefaction wave defined in \eqref{rare} and $( \wt v^S, \wt u^S)(\xi)$ is the 2-viscous shock wave defined in Lemma \ref{lem:ASW}.

\section{Set-up of the problem, and proof of Main Theorem}\label{sec-thm}
\setcounter{equation}{0}

\subsection{Construction of approximate rarefaction wave}
As in \cite{MN1986}, we will consider a smooth approximate solution of the 1-rarefaction wave, by using the smooth solution to the Burgers equation:
\begin{equation} \label{ABE}
\begin{cases}
\displaystyle w_t + ww_x = 0, \\
\displaystyle w(0, x) = w_0(x) = \frac{w_m + w_{-}}{2} + \frac{w_m - w_{-}}{2} \tanh x.
\end{cases}
\end{equation}
Then, by the characteristic methods, the solution $w(t, x)$ of the problem \eqref{ABE} has the following properties and their proofs can be found in \cite{MN1986}.
\begin{lemma}\cite{MN1986} \label{lemma2.1}
  Suppose $w_m > w_{-}$ and set $\tilde{w} = w_m - w_{-}$. Then the problem \eqref{ABE} has a unique smooth global solution $w(t, x)$ such that
   
  (1)~$w_{-} < w(t, x) < w_m, ~w_x >0$ for $x \in \bbr$ and $t \geq 0$.
   
  (2)~The following estimates hold for all $t > 0$ and $p \in [1, + \infty]$:

  \begin{align}
    &\|w_x(t, \cdot)\|_{L^p} \leq C \min(|\tilde{w}|, |\tilde{w}|^{1/p}t^{-1+1/p}), \\
    &\|w_{xx}(t, \cdot)\|_{L^p} \leq C \min(|\tilde{w}|,t^{-1}). 
  \end{align}
  
  (3)~ If $w_m<0,$ then it holds that $\forall x\geq 0, \forall t\geq 0$,
   \begin{align*}
    &|w(t, x)-w_m| \leq \tilde{w} e^{-2(|x|+|w_m|t)}, \\
    &|(w_x, w_{xx})(t, x)|\leq C\tilde{w} e^{-2(|x|+|w_m|t)}.   
  \end{align*}
  
(4)~  It holds that $\forall x\le w_{-}t,\,  \forall t\geq 0$,
   \begin{align*}
    &|w(t, x)-w_{-}| \leq \tilde{w}e^{-2|x-w_{-}t|}, \\
    &|(w_x, w_{xx})(t, x)|\leq C\tilde{w} e^{-2|x-w_{-}t|}.
  \end{align*}

  (5)~$\di\lim_{t \to +\infty} \sup_{x \in \bbr}\left|w(t, x) - w^r\left(\frac{x}{t}\right)\right| = 0$.
\end{lemma}

We now construct the smooth approximate 1-rarefaction wave $(\wt v^R, \wt  u^R)(t, x)$ of the 1-rarefaction wave fan $(v^r, u^r)\left(\frac{x}{t}\right)$ by
\begin{align}
  \begin{aligned} \label{AR}
   &\lambda_1(\overline{v}_{-}) = w_{-},\ \lambda_1(v_m) = w_m,\\
    &\lambda_1(\wt   v^R)(t, x) = w(1+t, x), \\
    &z_1(\wt   v^R, \wt   u^R)(t, x) = z_1 (\overline{v}_{-}, u_{-})=z_1 (v_m,u_m),
  \end{aligned}
\end{align}
where $w(t,x)$ is the smooth solution to the Burgers equation in \eqref{ABE}.
One can easily check that the above approximate rarefaction wave $(\wt   v^R,\wt   u^R)$ satisfies the system:
\begin{equation}  \label{ARW}
  \begin{cases}
    \displaystyle \wt v^R_t -\wt u^R_x = 0, \\
    \displaystyle \wt u^R_t + p(\wt  v^R)_x = 0. \\
  \end{cases}
\end{equation}
Moreover, by applying the invariance of $z_1$ and the Euler system \eqref{ARW}, we have
\begin{equation}\label{eigen}
    \wt v^R_t =\wt u^R_x=-\lambda_1(\wt v^R)\wt v_x^R
\end{equation}
The following lemma comes from Lemma \ref{lemma2.1} (cf. \cite{MN1986}).
\begin{lemma}\cite{MN1986} \label{lem:ARW}
	The smooth approximate 1-rarefaction wave $(\wt  v^R, \wt  u^R)(t,x)$ defined in \eqref{AR} satisfies the following properties. Let $\delta_R$ denote the strength of the rarefaction wave  as $\delta_R := |v_m - \overline{v}_{-}|(\sim |u_m-\overline{u}_{-}|)$.\\
	
	(1)~$\di \wt  u^R_x = \frac{2}{(\gamma + 1)\wt  v^R}w_x > 0$ and $ \wt  v^R_x = \frac{( \wt  v^R)^{\frac{\gamma+1}{2}}}{\sqrt\gamma} \wt  u^R_x>0,$ for all $x \in \bbr$ and $t \geq 0$.
	
	(2)~The following estimates hold for all $t \geq 0$ and $p \in [1, + \infty]$:
	\begin{align*}
	&\|( \wt v^R_x, \wt u^R_x)\|_{L^p} \leq C \min\{\deltar, \deltar^{1/p}(1+t)^{-1+1/p}\}, \\
	&\|( \wt v^R_{xx}, \wt  u^R_{xx})\|_{L^p} \leq C \min\{\deltar, (1+t)^{-1}\}, \\
	&|\wt u^R_{xx}| \leq C |\wt  u^R_{x}| ,\quad \forall x\in\bbr.
	\end{align*}
	
	(3)~ For $x\geq 0, t\geq 0,$ it holds that
	\begin{align*}
    &|( \wt  v^R, \wt  u^R)(t, x)-(v_m,u_m)| \leq C\deltar \ e^{-2(|x|+|\lambda_1(v_m)|t)}, \\
    &|( \wt  v^R_x, \wt  u^R_x)(t, x)|\leq C\deltar\ e^{-2(|x|+|\lambda_1(v_m)|t)}.
  \end{align*}
  
  (4)~ For $x\le\lambda_1(\overline{v}_{-}) t$ and $ t\geq 0,$ it holds that
	\begin{align*}
    &|( \wt  v^R, \wt  u^R)(t, x)-(\overline{v}_{-},\overline{u}_{-})| \leq C\delta_R \ e^{-2|x-\lambda_1(\overline{v}_{-})t|}, \\
    &|( \wt  v^R_x, \wt  u^R_x)(t, x)|\leq C\delta_R\ e^{-2|x-\lambda_1(\overline{v}_{-})t|}.
  \end{align*}
  
(5)~$\di \lim_{t \to +\infty} \sup_{x \in \bbr} \left|( \wt  v^R, \wt  u^R)(t, x) - (v^r, u^r)\left( \frac xt\right)\right| = 0$.
\end{lemma}

The following proposition establishes the local strong solutions of \eqref{eq:NS} under periodic far fields. This proposition is an extension of \cite[Theorem 1.1]{MV2008} and a foundation of the global existence of \eqref{eq:NS}.
\begin{proposition} \label{prop:soln}
If we take $\chi\in C^\infty(\R)$ such that
\[0\le\chi(x)\le1,\qquad \chi(x)=0\ (x\le-1),\qquad \chi(x)=1\ (x\ge1),\]
and define
\begin{equation}\label{eq:reference}
V(t,x)=(1-\chi(x))v_{-}(t,x)+\chi(x) v_+(t,x),\qquad
U(t,x)=(1-\chi(x))u_{-}(t,x)+\chi(x) u_{+}(t,x).
\end{equation}

Let the above periodic solution and ansatz be given. Assume that the initial data satisfy
\begin{equation}\label{eq:initial-perturbation}
\phi_0:=v_0-V(0,\cdot)\in H^1(\R),\qquad
\psi_0:=u_0-U(0,\cdot)\in H^1(\R),
\end{equation}
and that there exist constants $M_0,\underline{\kappa}_0,\overline{\kappa}_0$ such that
\begin{equation}\label{eq:initial-positive}
\begin{aligned}
&\|v_0-V(0,\cdot)\|_{H^1(\bbr)} +\|u_0 -U(0,\cdot)\|_{H^1(\bbr)}  \le M_0,\\
&0< \underline{\kappa}_0 \leq v_0(x)\leq  \overline \kappa_0,\qquad  \forall x\in \bbr.
\end{aligned}
\end{equation}
Then, for any constants $M_1, \underline{\kappa}_1, \overline\kappa_1$ with $M_1>M_0>0$ and $\overline \kappa_1>\overline \kappa_0>  \underline{\kappa}_0>\underline{\kappa}_1>0$, there exists $T_0>0$ such that \eqref{eq:NS} has a unique local strong solution, and
\begin{equation}\label{eq:main-conclusion}
\begin{aligned}
&v-V\in C([0,T_0];H^1(\R)),\\
&u-U\in C([0,T_0];H^1(\R))\cap L^2(0,T_0;H^2(\R)),\\
&u_t-U_t\in L^2(0,T_0;L^2(\R)).
\end{aligned}
\end{equation}
Moreover,
\begin{equation}\label{eq:bddab}
\begin{aligned}
&\underline{\kappa}_1\le v(t,x)\le \overline{\kappa}_1,\quad \forall (t,x)\in [0,T_0]\times \bbr,\\
&\|v-V\|_{L^\infty(0,T_0;H^1(\bbr))} + \|u-U\|_{L^\infty(0,T_0;H^1(\bbr))} \le M_1.
\end{aligned}
\end{equation}
The equations hold in the sense of distributions, and the initial data are attained by the above time continuity. 
\end{proposition}
\begin{remark}
    In fact, the constructed solution also satisfies
\begin{equation}\label{eq:stronger-conclusion}
v-V\in H^1(0,T_0;H^1(\R)).
\end{equation}
\end{remark}
\begin{proof}
    Please see Section \ref{sec-slon}.
\end{proof}

\subsection{Local in time estimates on the solution} 
For simplification of our analysis, we rewrite the compressible Navier-Stokes system \eqref{eq:NS} into the following system, based on the change of variable associated to the speed of propagation of the shock $(t,x)\mapsto (\tau,\xi)$. The relationship between them is as following.
\begin{align*}
\begin{cases}
    \tau=t,\\
    \xi=x-\s t,
\end{cases}
\Longleftrightarrow
\begin{cases}
    t=\tau,\\
    x=\xi+\s\tau.
\end{cases}
\end{align*}
For simplicity, we define $\mb{f}$ in $(\tau,\xi)$-coordinate as
\[\mb f(\tau,\xi):=f(\tau,\xi+\s \tau)=f(t,x),\quad \forall f\in C(\bbr_{+}\times \bbr). \]
Conversely, we have
\[f(t,x)=\mb{f}(t,x-\s t).\]
So the differential operators have the following relationship.
\begin{align*}
\begin{cases}
    \partial_\tau\mb{f}(\tau,\xi)=(\partial_tf+\s \partial_xf)(\tau,\xi+\s \tau),\\
    \partial_\xi \mb{f}(\tau,\xi)=\partial_xf(\tau,\xi+\s \tau),
\end{cases}
\Longleftrightarrow
\begin{cases}
    \partial_tf(t,x)=(\partial_\tau-\s \partial_\xi)\mb{f}(t,x-\s t),\\
    \partial_xf(t,x)=\partial_\xi\mb{f}(t,x-\s t).
\end{cases}
\end{align*}
And for constants and functions on defined on $\xi$-variable, we do not distinguish whether boldface is used, like
\[\mb{C}=C\quad\text{and}\quad \mb{g}(\xi):=g(\xi)\left(=g(x-\s t)=\mb{g}(x-\s t)\right).\]
Therefore, \eqref{eq:NS} can be written in the following form.
\begin{align}
\begin{aligned}\label{NS-1}
\left\{ \begin{array}{ll}
       &\mb{v}_\tau-\sigma \mb{v}_\xi-\mb{u}_\xi =0,\\
&\mb{u}_\tau-\sigma \mb{u}_\xi+p(\mb{v})_\xi= \left(\frac{\mb{u}_\xi}{\mb{v}}\right)_\xi. \\
        \end{array} \right.
\end{aligned}
\end{align}
We first construct the ansatz. Before this, we first introduce the following notation. Let \((v_{\pm}, u_{\pm})(t,x)\) be the unique periodic solution to \eqref{eq:NS} with the periodic initial data
\[
(v_{\pm}, u_{\pm})(0,x) = (\overline{v}_{\pm}, \overline{u}_{\pm}) + (\phi_{0\pm}, \psi_{0\pm})(x),
\]
where \((\phi_{0\pm}, \psi_{0\pm})\) is given in \eqref{eq:in}. We then introduce the interpolation of the approximate rarefaction wave and the viscous shock wave as following 
\begin{equation*}
    \mb{g}^S(\xi):=\frac{\wt{\mb{v}}^S(\xi)-{\mb{v}}_m}{\overline{\mb{v}}_{+}-\mb{v}_m}
        =\frac{\wt{\mb{u}}^S(\xi)-\mb{u}_m}{\overline{\mb{u}}_{+}-\mb{u}_m}\ \in(0,1),\qquad\text{and}\qquad g^R(t,x):=\frac{\wt v^R(t,x)-\overline{v}_{-}}{v_m-\overline{v}_{-}}\ \in[0,1].
\end{equation*}
For simplicity, we note $\mb{g}^S_{-\mathscr X}(\xi):=\mb{g}^S(\xi-\mathscr{X}(\tau))$. $\mathscr{X}(\tau)$ will be defined in \eqref{X(t)}. Finally, We look for our ansatz as in the form,
\begin{equation}\label{eq:ansatz-v}
\begin{aligned}
\wt{\mb{v}}(\tau,\xi)\;=\;&\wt{\mb{v}}^R(\tau,\xi)
+\wt{\mb{v}}^S\big(\xi-\mathscr{X}(\tau)\big)-\mb{v}_m\\[2pt]
&+\big(\mb{v}_{-}-\overline{\mb{v}}_{-}\big)(\tau,\xi)
\ \big(1-\mb{g}^R(\tau,\xi)\big)\big(1-\mb{g}^S_{-\mathscr{X}}(\xi)\big)\\[2pt]
&+\big(\mb{v}_{+}-\overline{\mb{v}}_{+}\big)(\tau,\xi)
\ \Big[\mb{g}^R(\tau,\xi)\big(1-\mb{g}^S_{-\mathscr{X}}(\xi)\big)+\mb{g}^S_{-\mathscr{X}}(\xi)\Big],
\end{aligned}
\end{equation}

\begin{equation}\label{eq:ansatz-u}
\begin{aligned}
\wt{\mb{u}}(\tau,\xi)\;=\;&\wt{\mb{u}}^R(\tau,\xi)
+\wt{\mb{u}}^S\big(\xi-\mathscr{X}(\tau)\big)-\mb{u}_m\\[2pt]
&+\big(\mb{u}_{-}-\overline{\mb{u}}_{-}\big)(\tau,\xi)
\ \big(1-\mb{g}^R(\tau,\xi)\big)\big(1-\mb{g}^S_{-\mathscr{X}}(\xi)\big)\\[2pt]
&+\big(\mb{u}_{+}-\overline{\mb{u}}_{+}\big)(\tau,\xi)
\ \Big[\mb{g}^R(\tau,\xi)\big(1-\mb{g}^S_{-\mathscr{X}}(\xi)\big)+\mb{g}^S_{-\mathscr{X}}(\xi)\Big].
\end{aligned}
\end{equation}
\begin{remark}\label{rem:idea-ansatz}
    In the $(t,x)$ coordinates, the ansatz \eqref{eq:ansatz-v}-\eqref{eq:ansatz-u} has the following form
    \begin{equation*}
    \begin{aligned}
    \wt v(t,x)\;=\;&\wt v^R(t,x)
+\wt v^S\big(x-\s t-\mathscr{X}(t)\big)-v_m\\[2pt]
    &+\big(v_{-}-\overline{v}_{-}\big)(t,x)
\ \big(1-g^R(t,x)\big)\big(1-g^S(x-\s t-\mathscr{X}(t))\big)\\[2pt]
&+\big(v_{+}-\overline{v}_{+}\big)(t,x)
\ \Big[g^R(t,x)\big(1-g^S(x-\s t -\mathscr{X}(t))\big)+g^S(x-\s t-\mathscr{X}(t))\Big],
\end{aligned}
\end{equation*}

\begin{equation*}
\begin{aligned}
\wt u(t,x)\;=\;&\wt u^R(t,x)
+\wt u^S\big(x-\s t-\mathscr{X}(t)\big)-u_m\\[2pt]
    &+\big(u_{-}-\overline{u}_{-}\big)(t,x)
\ \big(1-g^R(t,x)\big)\big(1-g^S(x-\s t-\mathscr{X}(t))\big)\\[2pt]
&+\big(u_{+}-\overline{u}_{+}\big)(t,x)
\ \Big[g^R(t,x)\big(1-g^S(x-\s t -\mathscr{X}(t))\big)+g^S(x-\s t-\mathscr{X}(t))\Big].
\end{aligned}
\end{equation*}
\end{remark}
\begin{remark}[Motivation for the ansatz]
    The ansatz is motivated by the three-state structure of the underlying inviscid rarefaction--shock composite wave
\[
v^r+v^s-v_m.
\]
Let
\[
g^r:=\frac{v^r-\overline{v}_-}{v_m-\overline{v}_-},
\qquad
g^s:=\frac{v^s-v_m}{\overline{v}_+-v_m}.
\]
Since the rarefaction lies to the left of the shock,
\[g^s(1-g^r)=0.\]
Consequently,
\begin{equation}\label{eq:three-state
structure}
    v^r+v^s-v_m=\overline{v}_{-}(1-g^r)(1-g^s)+v_m g^r(1-g^s)+\overline{v}_+g^s.
\end{equation}
Then, we replaced $g^r$, $g^s$, $\overline{v}_{\pm}$ and $v_m$ in \eqref{eq:three-state
structure} by $g^R$, $g^S$, $v_{\pm}$ and $v_m+(v_{+}-\overline{v}_{+})$ respectively to obtain the ansatz of $v$ \eqref{eq:ansatz-v}. And the structure of the ansatz of $u$ \eqref{eq:ansatz-u}is the same as \eqref{eq:ansatz-v}.

\end{remark}
\begin{remark}\label{rem:intp}
    For the interpolation of the viscous shock wave, we have
    \begin{align*}
        &\|\mb{g}^S_{\xi}\|_{L^1(\bbr)}\leq\frac{C}{\deltas}\|\wt{u}^S_\xi\|_{L^1(\bbr)}\leq \frac{C}{\deltas}\int_{\bbr}\deltas^2e^{-C\deltas |\xi|}\ d\xi\leq C ,\\
        &\|\mb{g}^S_{\xi}\|_{L^\infty(\bbr)}\leq \frac{C}{\deltas}\|\wt{u}^S_\xi\|_{L^\infty(\bbr)}\leq \frac{C}{\deltas}\cdot C\deltas^2\leq C\deltas,
    \end{align*}
    and
    \begin{align*}
        &\|\mb{g}^S_{\xi\xi}\|_{L^1(\bbr)}\leq\frac{C}{\deltas}\|\wt{u}^S_{\xi\xi}\|_{L^1(\bbr)}\leq \frac{1}{\deltas}\ C\deltas\|\wt{u}^S_\xi\|_{L^1(\bbr)} \leq C\deltas,\\
        &\|\mb{g}^S_{\xi\xi}\|_{L^\infty(\bbr)}\leq\frac{C}{\deltas}\|\wt{u}^S_{\xi\xi}\|_{L^\infty(\bbr)}\leq \frac{1}{\deltas}\ C\deltas\|\wt{u}^S_\xi\|_{L^\infty(\bbr)} \leq C\deltas^2\quad \mbox{by Lemma \ref{lem:ASW}}.
    \end{align*}
    This implies that for $p\in[1,\infty]$
    \begin{equation*}
        \|\mb{g}^S_{\xi}\|_{L^p(\bbr)}\leq \left(\|\mb{g}^S_{\xi}\|_{L^\infty(\bbr)}^{p-1}\|\mb{g}^S_{\xi}\|_{L^1(\bbr)}\right)^{\frac1p}\leq C\deltas^{1-\frac1p},\quad \text{and}\quad\|\mb{g}^S_{\xi\xi}\|_{L^p(\bbr)}\leq \left(\|\mb{g}^S_{\xi\xi}\|_{L^\infty(\bbr)}^{p-1}\|\mb{g}^S_{\xi\xi}\|_{L^1(\bbr)}\right)^{\frac1p}\leq C\deltas^{2-\frac1p}.
    \end{equation*}
    For the interpolation of the approximate rarefaction wave
    and $p\in[1,\infty]$, we have
    \begin{equation*}
        \|g_x^R\|_{L^p(\bbr)}\leq\frac{C}{\deltar}\|\wt{v}^R_x\|_{L^p(\bbr)}\leq \frac{1}{\delta_R}\ C\delta_R\leq C,
    \end{equation*}
    and
    \begin{equation*}
        \|g_{xx}^R\|_{L^p(\bbr)}\leq\frac{C}{\deltar}\|\wt{v}^R_{xx}\|_{L^p(\bbr)}\leq \frac{1}{\delta_R}\ C\delta_R\leq C\quad \mbox{by Lemma \ref{lem:ARW}}.
    \end{equation*}

\end{remark}
\begin{remark}\label{rem: ansatz bound}
    We assert that for any $t>0$, there exists $\nu_1$ and $\nu_2$ such that $0<\nu_1\leq\wt{\mb{v}}\leq\nu_2$. Indeed, from Lemma \ref{lem:ASW} and Lemma \ref{lem:ARW}, we observe that 
    \begin{equation*}
        \overline{v}_{-}\leq \wt{\mb{v}}^R(\tau,\xi)+\wt{\mb v}^S\big(\xi-\mathscr{X}(\tau)\big)-v_m \leq\overline{v}_{+}.
    \end{equation*}
    Moreover, by applying Lemma \ref{lem: period} and the interpolation inequality, there exist a constant $C$ such that 
    \begin{equation*}
        \|(v_{+}-\overline{v}_{+},v_{-}-\overline{v}_{-})\|_{L^\infty(\bbr_{+}\times\bbr)}\leq C\varepsilon_{\text{per}}.
    \end{equation*}
    Since $\eps_{\text{per}}$ is fully small, we reach the conclusion.
\end{remark}
    For simplicity, we note that 
    \begin{equation}\label{shwave}
           (\wt{\mb{v}}^{\mathrm{core}}, \widetilde{\mb u}^{\mathrm{core}})(\tau, \xi) := \left( \begin{aligned}
& \wt{\mb{v}}^R(\tau,\xi) + \wt{\mb{v}}^S(\xi - \mathscr{X}(\tau)) - \mb{v}_m, \\
& \wt{\mb{u}}^R(\tau,\xi) + \wt{\mb{u}}^S(\xi - \mathscr{X}(\tau)) - \mb{u}_m
\end{aligned} \right),
    \end{equation}
    and
    \begin{equation}\label{eq:ansatz-per}
        \begin{aligned}
             \wt{\mb{v}}^{\mathrm{per}}(\tau,\xi):=&
\big(\mb{v}_{-}-\overline{\mb{v}}_{-}\big)(\tau,\xi)\ 
\big(1-\mb{g}^R(\tau,\xi)\big)\big(1-\mb{g}^S_{-\mathscr{X}}(\xi)\big)\\[2pt]
&+\big(\mb{v}_{+}-\overline{\mb{v}}_{+}\big)(\tau,\xi)\ 
\Big[\mb{g}^R(\tau,\xi)\big(1-\mb{g}^S_{-\mathscr{X}}(\xi)\big)+\mb{g}^S_{-\mathscr{X}}(\xi)\Big],\\
\wt{\mb{u}}^{\mathrm{per}}(\tau,\xi):=&
\big(\mb{u}_{-}-\overline{\mb{u}}_{-}\big)(\tau,\xi)\ 
\big(1-\mb{g}^R(\tau,\xi)\big)\big(1-\mb{g}^S_{-\mathscr{X}}(\xi)\big)\\[2pt]
&+\big(\mb{u}_{+}-\overline{\mb{u}}_{+}\big)(\tau,\xi)\ 
\Big[\mb{g}^R(\tau,\xi)\big(1-\mb{g}^S_{-\mathscr{X}}(\xi)\big)+\mb{g}^S_{-\mathscr{X}}(\xi)\Big].
        \end{aligned}
    \end{equation}
   
It follows from \eqref{ARW} that $(\wt{\mb{v}}^R,\wt{\mb{u}}^R)(\tau,\xi):=(\wt v^R(\tau,\xi+\sigma \tau),\wt u^R(\tau,\xi+\sigma \tau)) $ verifies 
\begin{equation}  \label{rarexi}
  \begin{cases}
    \displaystyle \wt{\mb{v}}^R_\tau -\s \wt{\mb{v}}^R_\xi -\wt{\mb{u}}^R_\xi = 0, \\
\displaystyle \wt{\mb{u}}^R_\tau -\s \wt{\mb{u}}^R_\xi + p(\wt{\mb{v}}^R)_\xi = 0.
  \end{cases}
\end{equation}
Therefore, using \eqref{VS} and \eqref{rarexi} we find that the approximated combination of waves $(\wt{\mb{v}}^{\mathrm{core}}, \wt{\mb{u}}^{\mathrm{core}}) $ defined in \eqref{shwave} solves the system: 
\begin{align}
\begin{aligned}\label{core}
\left\{ \begin{array}{ll}
       \di (\wt{\mb{v}}^{\mathrm{core}})_\tau
-\sigma(\wt{\mb{v}}^{\mathrm{core}})_\xi
+\dot{\mathscr{X}}(\tau)(\wt{\mb{v}}^S)^{-\mathscr{X}}_\xi
-(\wt{\mb{u}}^{\mathrm{core}})_\xi =0,\\[2mm]
\di (\wt{\mb{u}}^{\mathrm{core}})_\tau
-\sigma(\wt{\mb{u}}^{\mathrm{core}})_\xi
+\dot{\mathscr{X}}(\tau)(\wt{\mb{u}}^S)^{-\mathscr{X}}_\xi
+\bigl(p(\wt{\mb{v}}^{\mathrm{core}})\bigr)_\xi
=
\left(
\frac{(\wt{\mb{u}}^{\mathrm{core}})_\xi}
{\wt{\mb{v}}^{\mathrm{core}}}
\right)_\xi
+F_1+F_2,
        \end{array} \right.
\end{aligned}
\end{align}
where $(\wt{\mb{v}}^S)^{-\mathscr{X}}_\xi:=\wt{\mb{v}}^S_\xi(\xi -\mathscr{X}(\tau))$,
$(\wt{\mb{u}}^S)^{-\mathscr{X}}_\xi:=\wt{\mb{u}}^S_\xi(\xi -\mathscr{X}(\tau))$ and
\begin{equation}\label{ff1f2}
F_1:=\left(\frac{ ({\wt{\mb{u}}}^S_\xi)^{-\mathscr{X}} }{ ({\wt{\mb{v}}}^S)^{-\mathscr{X}}}\right)_\xi
- \left(\frac{(\wt{\mb{u}}^{\mathrm{core}})_\xi}
{\wt{\mb{v}}^{\mathrm{core}}}\right)_\xi ,
\quad
F_2:=\big[p(\wt{\mb{v}}^{\mathrm{core}})
-p(\wt{\mb{v}}^R)
-p\big((\wt{\mb{v}}^S)^{-\mathscr{X}}\big)\big]_\xi.
\end{equation}
This implies the ansatz \eqref{eq:ansatz-v}-\eqref{eq:ansatz-u} satisfies
\begin{align}
\begin{aligned}\label{eq:sws-u}
\left\{ \begin{array}{ll}
       \di \wt{\mb{v}}_\tau
       -\sigma\wt{\mb{v}}_\xi
       +\dot{\mathscr{X}}(\tau)(\wt{\mb{v}}^S)^{-\mathscr{X}}_\xi
       -\wt{\mb{u}}_\xi =R_1,\\[2mm]
      \di \wt{\mb{u}}_\tau
      -\sigma\wt{\mb{u}}_\xi
      +\dot{\mathscr{X}}(\tau)(\wt{\mb{u}}^S)^{-\mathscr{X}}_\xi
      +(p(\wt{\mb{v}}))_\xi
      =\left(\frac{\wt{\mb{u}}_\xi}{\wt{\mb{v}}}\right)_\xi
      +F_1 +F_2+R_2,
        \end{array} \right.
\end{aligned}
\end{align}
where
\begin{equation}\label{residual}
    \begin{aligned}
    &R_1:=\wt{\mb{v}}^{\mathrm{per}}_\tau
    -\s \wt{\mb{v}}^{\mathrm{per}}_\xi
    -\wt{\mb{u}}^{\mathrm{per}}_\xi,\\
    &R_2:=\wt{\mb{u}}^{\mathrm{per}}_\tau
    -\s \wt{\mb{u}}^{\mathrm{per}}_\xi
    + [p(\wt{\mb{v}})-p(\wt{\mb{v}}^{\mathrm{core}})]_\xi
    -\left(
    \frac{(\wt{\mb{u}})_\xi}{\wt{\mb{v}}}
    -
    \frac{(\wt{\mb{u}}^{\mathrm{core}})_\xi}{\wt{\mb{v}}^{\mathrm{core}}}
    \right)_\xi.
\end{aligned}
\end{equation}

\begin{lemma}\label{R_1}
The explicit form of $R_1$ (see \eqref{residual}) has the following form,
\begin{equation}
    R_1=\big(1-\mb{g}^S_{-\mathscr{X}}\big)\mb{g}^R_\xi B_1
+\big(1-\mb{g}^R\big)\,(\mb{g}^S_{-\mathscr{X}})_{\xi} B_2,\\[4pt]
\end{equation}
where
    \begin{equation*}
        \begin{aligned}   
        B_1:=&\big[\lambda_1(\wt{\mb v}^R)(\mb v_{-}-\mb v_{+})+(\mb u_{-}-\mb u_{+})\big]-\big[\lambda_1(\wt{\mb v}^R)(\overline{\mb v}_{-}-\overline{\mb v}_{+})+(\overline{\mb u}_{-}-\overline{\mb u}_{+})\big],\\[4pt]
        B_2:=&\big[(\sigma+\dot{\mathscr{X}})(\mb v_{-}-\mb v_{+})+(\mb u_{-}-\mb u_{+})\big]-\big[(\sigma+\dot{\mathscr{X}})(\overline{\mb v}_{-}-\overline{\mb v}_{+})+(\overline{\mb u}_{-}-\overline{\mb u}_{+})\big].
        \end{aligned}
    \end{equation*}
\end{lemma}
\begin{proof}
We directly differentiate $\wt{\mb{v}}^{\mathrm{per}}$ with respect to $t$ and $\xi$ respectively,
\begin{align*}
\wt{\mb{v}}^{\mathrm{per}}_\tau(\tau,\xi)
=&(\mb{v}_{-})_{\tau}(\tau,\xi)\,
(1-\mb{g}^R(\tau,\xi))(1-\mb{g}^S_{-\mathscr{X}}(\xi))\\
&+(\mb{v}_{+})_{\tau}(\tau,\xi)\,
\Big[\mb{g}^R(\tau,\xi)\big(1-\mb{g}^S_{-\mathscr{X}}(\xi)\big)+\mb{g}^S_{-\mathscr{X}}(\xi)\Big]\\
&+\big[(\mb{v}_{+}-\overline{\mb{v}}_{+})-(\mb{v}_{-}-\overline{\mb{v}}_{-})\big](\tau,\xi)\,
(1-\mb{g}^S_{-\mathscr{X}}(\xi))\,\mb{g}^R_\tau(\tau,\xi)\\
&+\big[(\mb{v}_{+}-\overline{\mb{v}}_{+})-(\mb{v}_{-}-\overline{\mb{v}}_{-})\big](\tau,\xi)\,
(1-\mb{g}^R(\tau,\xi))\big(-\dot{\mathscr{X}}(\tau)(\mb{g}^{S}_{-\mathscr{X}})_{\xi}(\xi)\big),\\[4pt]
\wt{\mb{v}}^{\mathrm{per}}_\xi(\tau,\xi)
=&(\mb{v}_{-})_{\xi}(\tau,\xi)\,
(1-\mb{g}^R(\tau,\xi))(1-\mb{g}^S_{-\mathscr{X}}(\xi))\\
&+(\mb{v}_{+})_{\xi}(\tau,\xi)\,
\Big[\mb{g}^R(\tau,\xi)\big(1-\mb{g}^S_{-\mathscr{X}}(\xi)\big)+\mb{g}^S_{-\mathscr{X}}(\xi)\Big]\\
&+\big[(\mb{v}_{+}-\overline{\mb{v}}_{+})-(\mb{v}_{-}-\overline{\mb{v}}_{-})\big](\tau,\xi)\,
(1-\mb{g}^S_{-\mathscr{X}}(\xi))\,\mb{g}^R_\xi(\tau,\xi)\\
&+\big[(\mb{v}_{+}-\overline{\mb{v}}_{+})-(\mb{v}_{-}-\overline{\mb{v}}_{-})\big](\tau,\xi)\,
(1-\mb{g}^R(\tau,\xi))\,(\mb{g}^{S}_{-\mathscr{X}})_{\xi}(\xi).
\end{align*}
    
    By same token, we differentiate $\wt{u}^{\mathrm{per}}$ with $\xi$ to obtain
    \begin{align*}
        \wt{\mb{u}}^{\mathrm{per}}_\xi(\tau,\xi)
=&(\mb{u}_{-})_{\xi}(\tau,\xi)\,
(1-\mb{g}^R(\tau,\xi))(1-\mb{g}^S_{-\mathscr{X}}(\xi))\\
&+(\mb{u}_{+})_{\xi}(\tau,\xi)\,
\Big[\mb{g}^R(\tau,\xi)\big(1-\mb{g}^S_{-\mathscr{X}}(\xi)\big)+\mb{g}^S_{-\mathscr{X}}(\xi)\Big]\\
&+\big[(\mb{u}_{+}-\overline{\mb{u}}_{+})-(\mb{u}_{-}-\overline{\mb{u}}_{-})\big](\tau,\xi)\,
(1-\mb{g}^S_{-\mathscr{X}}(\xi))\,\mb{g}^R_\xi(\tau,\xi)\\
&+\big[(\mb{u}_{+}-\overline{\mb{u}}_{+})-(\mb{u}_{-}-\overline{\mb{u}}_{-})\big](\tau,\xi)\,
(1-\mb{g}^R(\tau,\xi))\,(\mb{g}^{S}_{-\mathscr{X}})_{\xi}(\xi).
    \end{align*}
    Finally, we combine the above equality to reach the result,
    \begin{align*}
&\wt{\mb{v}}^{\mathrm{per}}_\tau-\sigma\wt{\mb{v}}^{\mathrm{per}}_\xi
-\wt{\mb{u}}^{\mathrm{per}}_\xi\\
={}&
\big(1-\mb{g}^S_{-\mathscr{X}}(\xi)\big)\,
\big[(\mb{v}_{+}-\overline{\mb{v}}_{+})-(\mb{v}_{-}-\overline{\mb{v}}_{-})\big](\tau,\xi)\,
\mb{g}^R_\tau(\tau,\xi)\\
&-\big(1-\mb{g}^S_{-\mathscr{X}}(\xi)\big)\,
\Big\{\sigma\big[(\mb{v}_{+}-\overline{\mb{v}}_{+})-(\mb{v}_{-}-\overline{\mb{v}}_{-})\big]
+\big[(\mb{u}_{+}-\overline{\mb{u}}_{+})-(\mb{u}_{-}-\overline{\mb{u}}_{-})\big]\Big\}(\tau,\xi)\,
\mb{g}^R_\xi(\tau,\xi)\\
&-\big(1-\mb{g}^R(\tau,\xi)\big)\,(\mb{g}^S_{-\mathscr{X}})_{\xi}(\xi)\,
\Big\{(\dot{\mathscr{X}}(\tau)+\s)\big[(\mb{v}_{+}-\overline{\mb{v}}_{+})-(\mb{v}_{-}-\overline{\mb{v}}_{-})\big]\\
&\qquad\qquad\qquad+\big[(\mb{u}_{+}-\overline{\mb{u}}_{+})-(\mb{u}_{-}-\overline{\mb{u}}_{-})\big]\Big\}(\tau,\xi)\\
=&-\bigl(1-\mb{g}^S_{-\mathscr{X}}(\xi)\bigr)\,
\mb{g}^R_\xi(\tau,\xi)\,
\Bigl\{
\lambda_1(\wt{\mb{v}}^R)\,
\bigl[(\mb{v}_{+}-\overline{\mb{v}}_{+})-(\mb{v}_{-}-\overline{\mb{v}}_{-})\bigr](\tau,\xi)\\
&\qquad\qquad\qquad+\bigl[(\mb{u}_{+}-\overline{\mb{u}}_{+})-(\mb{u}_{-}-\overline{\mb{u}}_{-})\bigr](\tau,\xi)
\Bigr\}\\[2pt]
&-\bigl(1-\mb{g}^R(\tau,\xi)\bigr)\,
(\mb{g}^S_{-\mathscr{X}})_{\xi}(\xi)\,
\Bigl\{(\dot{\mathscr{X}}(\tau)+\s)\,
\bigl[(\mb{v}_{+}-\overline{\mb{v}}_{+})-(\mb{v}_{-}-\overline{\mb{v}}_{-})\bigr](\tau,\xi)\\
&\qquad\qquad\qquad+\bigl[(\mb{u}_{+}-\overline{\mb{u}}_{+})-(\mb{u}_{-}-\overline{\mb{u}}_{-})\bigr](\tau,\xi)
\Bigr\}.
\end{align*}
where we used $(\mb{v}_{\pm})_\tau-\s(\mb{v}_{\pm})_\xi-(\mb{u}_{\pm})_\xi=0$ and $\mb{g}^R_\tau-\s \mb{g}^R_\xi+\lambda_1(\widetilde{\mb v}^R) \mb{g}_\xi^R=0$ with \eqref{eigen}.
\end{proof}

\subsection{Construction of shift} For the continuation argument, the main tool is the a priori estimates of  Proposition \ref{prop2}. These estimates depend on the shift function, and for this reason, we are giving its definition right now. The definition depends on the weight function  $a:\bbr\to\bbr$ defined in \eqref{eq:weight}. For now, we will only use the fact that $\|a\|_{C^1(\bbr)}\leq 2$. We set $\wt h^S := \wt u^S - (\ln \wt v^S)_\xi$
We then define the shift  $\mathscr{X}$ as a solution to the ODE:
\begin{equation}\label{X(t)}
\left\{
\begin{array}{ll}
\di \dot{\mathscr{X}}(\tau)=-\frac{M}{\delta_S}\Big[\int_{\bbr}\frac{a(\xi-\mathscr{X})}{\sigma} \partial_\xi  \wt h^S(\xi-\mathscr{X}) (p(\mb{v})-p(\wt{\mb{v}})) d\xi\\[4mm]
\di \qquad \qquad\qquad  -\int_{\bbr}a(\xi-\mathscr{X}) \partial_\xi p(\wt v^S(\xi-\mathscr{X})) (\mb{v}-\wt{\mb{v}}) d\xi\Big],\\
\di \mathscr{X}(0)=0,
\end{array}
\right.
\end{equation}
where $M$ is the specific constant chosen as $M:=\frac{5(\gamma+1)\sigma_m^3}{8\gamma p(v_m)}$ with $\s_m:=\sqrt{-p'(v_m)}$, which will be used in the proof of Lemma \ref{lem-sharp}.

We introduce a technical lemma at first. We will use the following lemma as a simple adaptation of the well-known Cauchy-Lipschitz theorem.  \\

 \begin{lemma} \cite[Lemma A.1]{CKKV2020} \label{lem_CKKV2020}
 Let $p>1$ and $T>0$. Suppose that a function 
 $V:[0,T]\times\bbr\rightarrow\bbr$  satisfies 
 $$\sup_{x\in\bbr }|S(\tau,x)|\leq f(\tau) \quad\mbox{and}\quad
\sup_{x,y\in\bbr,x\neq y }\Big|\frac{S(\tau,x)-S(\tau,y)}{x-y}\Big|\leq g(\tau)
\quad \mbox{for } \tau\in[0,T] $$ for some functions $f \in L^1(0,T)$ and $\, g\in L^p(0,T)$. Then for any $x_0\in\bbr$, there exists a unique absolutely continuous function $\mathscr{X}:[0,T]\rightarrow \bbr$ satisfying
\begin{equation}\label{ode_eq}\left\{ \begin{array}{ll}
        \dot{\mathscr{X}}(\tau) = S(\tau,\mathscr{X}(\tau))\quad\mbox{for \textit{a.e.} }t\in[0,T],\\
       \mathscr{X}(0)=x_0.\end{array} \right.\end{equation}
 \end{lemma}
The following lemma ensures that \eqref{X(t)} has a unique absolutely continuous solution defined on any interval in time $[0,T]$ for which \eqref{eq:bddab} is verified.
\begin{lemma}\label{lem:xex}
For any $c_1,c_2>0$, there exists a constant $C>0$ such that the following is true.  For any $T>0$, and any   function $v\in L^\infty ((0,T)\times \R)$ 
verifying
\begin{equation}\label{odes}
c_1 \le \mb{v}(\tau,\xi)\le c_2,\qquad \forall (\tau,\xi)\in [0,T]\times \bbr,
\end{equation}
 the ODE \eqref{X(t)} has a unique absolutely continuous solution $\mathscr{X}$ on $[0,T]$. Moreover, 
\begin{equation}\label{roughx}
|{\mathscr{X}}(\tau)| \le C\tau,\quad \forall \tau\le T.
\end{equation}
\end{lemma}
\begin{proof}
To apply Lemma \eqref{odes}, let $S(\tau,\mathscr{X})$ denote the right-hand side of the ODE \eqref{X(t)}. Then the sufficient conditions of the above lemma are verified thanks to Lemma \ref{lem:ASW}, Lemma \ref{lem:ARW}, Remark \ref{rem: ansatz bound} and the fact that $\|a\|_{C^1(\bbr)}\leq 2$.
Indeed, using \eqref{odes}, we find that for some constant $C>0$,
\begin{equation}\label{f1t}
\begin{aligned}
|F(\tau,\mathscr{X})| &\le \frac{M}{\delta_S} \left[ \int_{\bbr} |a(\xi - \mathscr{X})| |\partial_{\xi} \tilde{h}^S(\xi - \mathscr{X})| |p(\mb  v) - p(\wt{\mb{v}})| d\xi \right. \\
&\quad \left. + \int_{\bbr} |a(\xi - \mathscr{X})| |\partial_{\xi} p(\tilde{v}^S(\xi - \mathscr{X}))| |\mb v - \wt{\mb{v}}| d\xi \right] \\
&\le \frac{C}{\delta_S} \left[ \|p(\mb v) - p(\wt{\mb{v}})\|_{L^\infty(\bbr)} \int_{\bbr} |\partial_{\xi} \tilde{h}^S| d\xi + \|\mb v - \wt{\mb{v}}\|_{L^\infty(\bbr)} \int_{\bbr} |\partial_{\xi} p(\tilde{v}^S)| d\xi \right] \\
&\le \frac{C}{\delta_S} \left( \|p(\mb v) - p(\wt{\mb{v}})\|_{L^\infty(\bbr)} + \|\mb v - \wt{\mb{v}}\|_{L^\infty(\bbr)} \right) \int_{\bbr} |\tilde{v}_{\xi}^S| d\xi \\
&\le \frac{C}{\delta_S} \cdot C \cdot (C \delta_S) \\
&\le C,
\end{aligned}
\end{equation}
and
\begin{equation}
    \begin{aligned}
        |\partial_{\mathscr{X}} F(\tau, \mathscr{X})|
&\le \frac{C}{\delta_S} \|a\|_{C^1} \|(|p(\mb v)|, |p(\wt{\mb{v}})|, |\mb v|, |\wt{\mb{v}}|)\|_{L^\infty(\bbr)}  \int_{\bbr} \left( |\tilde{v}_{\xi}^S| + |\tilde{v}_{\xi\xi}^S| + |\tilde{v}_{\xi}^S|^2 \right) d\xi \\
&\le \frac{C}{\delta_S} \|a\|_{C^1} \|(|p(\mb v)|, |p(\wt{\mb{v}})|, |\mb v|, |\wt{\mb{v}}|)\|_{L^\infty(\bbr)} \int_{\bbr} |\tilde{v}_{\xi}^S| d\xi \\
&\le \frac{C}{\delta_S} \cdot C \cdot C \cdot (C \delta_S) \\
&\le C.
    \end{aligned}
\end{equation}
Especially, since $|\dot{\mathscr{X}}(\tau)| \le C$ by \eqref{f1t}, we have \eqref{roughx}.
\end{proof}

\subsection{A priori estimates}\ref{thm:main}. 

\begin{proposition} \label{prop2}
For a given point $(\overline{v}_{+},\overline{u}_{+})\in\bbr_{+}\times\bbr$, there exist positive constants $C_0, \delta_0,\eps_1$ such that the following holds. Suppose that $(\mb{v},\mb{u})$ is the solution to \eqref{NS-1} on $[0,T]$ for some $T>0$,  and $(\wt{\mb{v}}, \wt{\mb{u}})$ is defined in \eqref{eq:ansatz-v}-\eqref{eq:ansatz-u} with $\mathscr{X}$ being the absolutely continuous solution to \eqref{X(t)} with weight function $a$ defined in \eqref{eq:weight}. Assume that both the rarefaction and shock waves strength satisfy $\deltar, \deltas<\delta_0$ and that 
\begin{align*}
\begin{aligned}
&\mb{v} -\wt{\mb{v}} \in C([0,T];H^1(\bbr)), \\
& \mb{u} -\wt{\mb{u}} \in C([0,T];H^1(\bbr)) \cap  L^2(0,T;H^2(\bbr)),
\end{aligned}
\end{align*}
and 
\begin{equation}\label{apri-ass}
\|\mb{v}-\wt{\mb{v}}\|_{L^\infty(0,T;H^1(\bbr))} + \|\mb{u}-\wt{\mb{u}}\|_{L^\infty(0,T;H^1(\bbr))} \le \eps_1.
\end{equation}
Then,  for all $t\le T$,
\begin{equation}
\begin{aligned}
&\sup_{t\in[0,T]}\Big[\|\mb v-\wt{\mb v}\|_{H^1(\bbr)} +\|\mb{u}-\wt{\mb u}\|_{H^1(\bbr)}\Big] +\sqrt{\deltas\int_0^t|\dot{\mathscr{X}}|^2 ds} \\
&\qquad\quad +\sqrt{\int_0^t \big(\mb{G}^S(U)+\mb{G}^R(U)+D(U)+D_1(U)+D_2(U) \big) ds}\\
&\quad\le C_0\left( \|\mb{v_0}-\wt{\mb v}(0,\cdot)\|_{H^1(\bbr)} +\|\mb{u_0} -\wt{\mb u}(0,\cdot)\|_{H^1(\bbr)} \right) + C_0\deltar^{1/6} ,
\end{aligned}
\end{equation}
where $C_0$ is independent of $T$ and
\begin{align}
\begin{aligned}\label{maingood}
&\mb{G}^S(U):=\int_\bbr |\wt{\mb v}^S_\xi(\xi -\mathscr{X}(t)) | |\mb v-\wt {\mb v}|^2 d\xi,\\
& \mb{G}^R(U):= \int_\bbr  |\wt{\mb u}^R_\xi | |\mb{v}-\wt{\mb v}|^2 d\xi, \\
& D(U):= \int_\bbr  |\partial_\xi \big(p(\mb v)-p(\wt{\mb v})\big)|^2 d\xi,\\
&D_1(U):=  \int_\bbr \big|(\mb{u}-\wt{\mb u})_{\xi} \big|^2  d\xi,\\
&D_2(U):=  \int_\bbr \big|(\mb{u}-\wt{\mb u})_{\xi\xi} \big|^2  d\xi.
\end{aligned}
\end{align}
In addition, by \eqref{X(t)},
\begin{equation}\label{eq:xprop}
|\dot{\mathscr{X}}(\tau)|\leq C_0\|(\mb{v}-\wt{\mb v})(\tau,\cdot)\|_{L^\infty(\bbr)},\qquad \tau\le T.
\end{equation}
\end{proposition}
\begin{proof}
    We postpone the proof of this key proposition to Sections \ref{sec-acontraction} and \ref{sec-vu}.
\end{proof}
The proof of Theorem \ref{thm:main} is provided in 
Section \ref{sec:main}.

\section{Energy estimates for the system of $(v,h)$-variables}\label{sec-acontraction}
\setcounter{equation}{0}
\noindent$\bullet$ {\bf Notations:} In what follows, we use the following notations  for notational simplicity. \\
1. $C$ denotes a positive $O(1)$-constant which may change from line to line, but which is independent of the small constants $\delta_0, \eps_1, \deltas,\deltar$, $\lambda$ (to appear in \eqref{eq:weight}) and the time $T$.\\
2. For any function $\mb f(\tau,\xi) : \bbr_{+}\times \bbr\to \bbr$, $\mb g(\xi) : \bbr_{+}\times \bbr\to \bbr$ and any time-dependent shift $\mathscr{X}(\tau)$, 
\[
\mb f^{\pm \mathscr{X}}(\tau, \xi):=\mb f(\tau,\xi\pm \mathscr{X}(\tau))\quad\text{and}\quad \mb g^{\pm \mathscr{X}}(\xi):=\mb{g}(\xi\pm\mathscr{X}(\tau))\left(=\mb g(x-\s t\pm\mathscr{X}(t)\right).
\]
And it can be observed that
\[f^{\pm \mathscr{X}}(t,x)=f^{\pm \mathscr{X}}(\tau,\xi +\s \tau)=\mb f^{\pm \mathscr{X}}(\tau, \xi)\quad\text{and}\quad g^{\pm \mathscr{X}}(\xi)=\mb g^{\pm \mathscr{X}}(\xi).\]
3. When not causing confusion, the functions with space-time variables will not be bolded in this and subsequent sections to distinguish the coordinate system. That is
\[f:=f(t,x)=\mb{f}(\tau,\xi),\quad f\in C(\bbr_{+}\times\bbr).\]
Furthermore, it can be observed that
\[f_\tau=f_t+\s f_x,\quad\text{and}\quad f_\xi=f_x.\]
In contrast, we have
\[f_t=f_\tau-\s f_\xi\quad\text{and}\quad f_x=f_\xi.\]

We introduce a new effective velocity 
\begin{equation}\label{h}
h:= u-(\ln v)_\xi.
\end{equation}
 Then, the system \eqref{NS-1} is transformed into
\begin{align}
\begin{aligned}\label{hNS-1}
\left\{ \begin{array}{ll}
 v_\tau-\sigma v_\xi -h_\xi= (\ln v)_{\xi\xi}, \\
        h_\tau-\sigma h_\xi+p(v)_\xi =0.\\
        \end{array} \right.
\end{aligned}
\end{align}
We set $\wt h^S:= \wt u^S -(\ln \wt v^S)_\xi$. Then, it follows from \eqref{VS} that
\begin{equation}\label{hVS}
\left\{
\begin{array}{ll}
\di -\sigma (\wt v^S)^\prime-(\wt h^S)^\prime=(\ln \wt v^S)'',\\[3mm]
\di -\sigma(\wt h^S)^\prime+(p(\wt v^S))^\prime=0,\\[3mm]
\di (\wt v^S,\wt h^S)(-\infty)=(v_m, u_m),\qquad  (\wt v^S,\wt h^S)(+\infty)=(\overline{v}_{+}, \overline{u}_{+}).
\end{array}
\right.
\end{equation}
Set, for brevity,
\begin{equation*}\label{Ws}
\mb{W}(\tau,\xi):=\big(1-\mb{g}^R(\tau,\xi)\big)\big(1-\mb{g}^S_{-\mathscr{X}}(\xi)\big),\qquad
\mb{s}(\tau,\xi):=\left[\mb{g}^R(\tau,\xi)\big(1-\mb{g}^S_{-\mathscr{X}}(\xi)\big)+\mb{g}^S_{-\mathscr{X}}(\xi)\right],\quad W+s\equiv1,
\end{equation*}
and define the effective velocity of the shifted wave by
\begin{equation}\label{eq:ansatz-h}
\wt{\mb{h}}(\tau,\xi):=\wt{\mb{u}}(\tau,\xi)-(\ln \wt{\mb{v}}^S)^{-\mathscr{X}}_\xi(\xi)
-\mb{W}(\tau,\xi)(\ln {\mb{v}}_{-})_\xi(\tau,\xi)-\mb{s}(\tau,\xi)(\ln {\mb{v}}_{+})_\xi(\tau,\xi),
\end{equation}
where $\tau\in[0,T]$. Equivalently, $\wt h=\wt u^R+(\wt h^S)^{-\mathscr{X}}-u_m+F_h$, where
\begin{equation}\label{Fh}
F_h:=\wt{u}^{\mathrm{per}}-W(\ln v_{-})_\xi-s(\ln v_{+})_\xi,
\end{equation}
Then, it holds from \eqref{eq:sws-u} and \eqref{hVS} that
\begin{align*}
\begin{aligned}\label{SWS}
\left\{ \begin{array}{ll}
       \di \wt v_\tau-\sigma\wt v_\xi+\dot{\mathscr{X}}(\tau)(\wt v^S)^{-\mathscr{X}}_\xi-\wt h_\xi =(\ln \wt v)_{\xi\xi}+F_3+R_1,\\[3mm]
      \di \wt h_\tau-\sigma \wt h_\xi+\dot{\mathscr{X}}(\tau)(\wt h^S)^{-\mathscr{X}}_\xi +(p(\wt v))_\xi= F_2+ R_3, \\[3mm]
        \end{array} \right.
\end{aligned}
\end{align*}
where $F_2$ is the core-based quantity defined in \eqref{ff1f2}, and
\begin{equation}\label{eq:f1f2}
\begin{gathered}
    F_3=\big(\ln (\wt v^S)^{-\mathscr{X}} -\ln \wt v\big)_{\xi\xi}
+\Big[W(\ln v_{-})_\xi+s(\ln v_{+})_\xi\Big]_\xi,\\
R_3=(F_h)_\tau-\s(F_h)_\xi+\big[p(\wt v)-p(\wt v^{\mathrm{core}})\big]_\xi.
\end{gathered}
\end{equation} 
\subsection{Wave interaction estimates}
\begin{lemma}\label{interaction}
Let $\mathscr{X}$ be the shift defined by \eqref{X(t)}. Under the same hypotheses as in Proposition \ref{prop2}, the following holds: $\forall \tau\le T$,\\
\begin{align*}
&\|(\wt v^S)^{-\mathscr{X}}_{\xi} (\wt v^R-v_m) \|_{L^1(\bbr)} + \| \wt v^R_\xi (\wt v^S)^{-\mathscr{X}}_\xi \|_{L^1(\bbr)} \le C\deltar \deltas e^{-C \deltas \tau},\\
&\|(\wt v^S)^{-\mathscr{X}}_{\xi} (\wt v^R-v_m) \|_{L^2(\bbr)} + \| \wt v^R_\xi (\wt v^S)^{-\mathscr{X}}_\xi \|_{L^2(\bbr)} \le C\deltar \deltas^{\frac32} e^{-C \deltas \tau},\\
&\|\wt v^R_\xi ((\wt v^S)^{-\mathscr{X}}-v_m)\|_{L^2(\bbr)} \le C\deltar \deltas e^{-C \deltas \tau} .
\end{align*}
\end{lemma}
\begin{proof}
    First, we notice that the a priori assumption \eqref{apri-ass} with the Sobolev embedding and \eqref{pressure2} implies
\begin{equation}\label{smp1}
\|p(v)-p(\wt v)\|_{L^\infty((0,T)\times\bbr)}\le C\|v-\wt v\|_{L^\infty((0,T)\times\bbr)} \le C\eps_1.
\end{equation}
This smallness together with \eqref{X(t)}, \eqref{apri-ass} and \eqref{pressure2} yields that
\begin{equation}\label{dxbound}
|\dot{\mathscr{X}}(\tau)| \le \frac{C}{\deltas}  \||p(v)-p(\wt v)|+|v-\wt v| \|_{L^\infty(\bbr)} \int_\bbr (\wt v^S)^{-\mathscr{X}}_\xi d\xi \le C\|v-\wt v\|_{L^\infty(\bbr)} \le C\eps_1,
\end{equation}
which together with $\mathscr{X}(0)=0$ yields
\begin{equation*}
    |{\mathscr{X}}(\tau)|\le C\eps_1\tau.
\end{equation*}
The rest of the proof is the same as \cite[Lemma 4.2]{KVW2023}, so we put this part in Appendix \ref{apd:A} and finish the proof.
\end{proof}

\begin{lemma}[Estimate of interplation and its cross terms]\label{lem:esti-intp}
    There exists a constant $C>0$ such that 
\[\begin{aligned}
    &\|W(\wt v^{\mathrm{core}}-\overline{v}_{-})\|_{L^p(\bbr)}\leq C(1+t)^{\frac1p},\\
    &\|s(\wt v^{\mathrm{core}}-\overline{v}_{+})\|_{L^p(\bbr)}\leq C\left(1+t+\frac{\deltar}{\deltas}\right)^{\frac 1p},\\
    &\|Ws\|_{L^p(\bbr)}\leq C\left(1+t+\frac{1}{\deltas}\right)^{\frac1p}.
\end{aligned}\]
\end{lemma}
\begin{proof}
The purpose of this lemma is to estimate the period residual term.\\
\noindent$\bullet$ {\bf Estimate on the term $(1 - g^R) (g^S)^{-\mathscr{X}}$ :} For simplicity, we reuse the variable $(t,x)$. We take $\eps_1$ sufficiently smal to obtain
\[\di{|\mathscr{X}(t)|\leq C\eps_1t\leq\frac{\s}{2}t}, \text{ and this implies } x-\s t-\mathscr{X}(t)\leq x-\frac{\s}{2}t.\]
From Lemma \ref{lem:ARW} and Lemma \ref{lem:ASW}, we have
\begin{align*}
    \int_\bbr (1-g^R(t,x))g^S(x-\s t-\mathscr{X}(t))dx&\leq \int_{-\infty}^0 g^S(x-\s t-\mathscr{X}(t))\ dx+\int_0^\infty 1-g^R(t,x)\ dx\\
    &\leq \int_{-\infty}^0Ce^{- C\deltas(x-\s t-\mathscr{X}(t))}\ dx+\int_0^\infty Ce^{-2(x+|\lambda_1(v_m)|t)}\ dx\\
    &\leq \frac{C}{\deltas}e^{-C\deltas t}+Ce^{-2|
    \lambda_1(v_m)|t}\leq  \frac{C}{\deltas}e^{-C\deltas t}.
\end{align*}
We combine the above estimate with $|(1-g^R)(g^S)^{-\mathscr{X}}|\leq1$ to obtain
\[\|(1-g^R)(g^S)^{-\mathscr{X}}\|_{L^p(\bbr)}\leq  C{\deltas^{-\frac1p}}e^{-C\deltas \tau},\quad p\in[1,\infty].\]

\noindent$\bullet$ {\bf Estimate on the term $g^R(1-(g^S)^{-\mathscr{X}})$:} We split $\bbr$ into the three following area:
\[
\begin{aligned}
I_1&=(-\infty,\lambda_1(\overline v_{-})t],\\
I_2&=[\lambda_1(\overline v_{-})t,\mathscr{X}(t)+\s t],\\
I_3&=[\mathscr{X}(t)+\s t,+\infty).
\end{aligned}
\]
Therefore, we have
\begin{align*}
    &\int_{\bbr}g^R(t,x)(1-g^S(x-\s t-\mathscr{X}(t))\ dx\\\
    \leq &\int_{I_1} g^R(t,x) \ dx+\int_{\lambda_1(\overline v_{-})t}^{\mathscr{X}(t)+\s t}1\ dx+\int_{I_3}1-g^S(x-\s t-\mathscr{X}(t)) \ dx\\
    \leq& C\int_{-\infty}^{\lambda_1(\overline v_{-})t}
e^{-2(\lambda_1(\overline v_{-})t-x)}\ dx+Ct+ \int_0^\infty 1-g^S(\xi)\ d\xi=C(1+t).
\end{align*}

\noindent$\bullet$ {\bf Estimate on the term $g^R(1-g^R)$:} Similarity, we have
\begin{align*}
    \int_{\bbr}g^R(1-g^R)\,dx&=\int_{-\infty}^{\lambda_1(\overline{v}_{-})t}g^R(1-g^R)\,dx+\int_{\lambda_1(\overline{v}_{-})t}^{0}g^R(1-g^R)\,dx+\int_0^\infty g^R(1-g^R)\,dx\\
    &\leq C\int_{-\infty}^{\lambda_1(\overline{v}_{-})t}
e^{-2[\lambda_1(v_{-})t-x]}\,dx+|\lambda_1(\overline{v}_{-})|t+C\int_0^\infty e^{-2(x+|\lambda_1(v_m)|t)}\ dx\\
&\leq C(1+t).
\end{align*}

\noindent$\bullet$ {\bf Estimate on the term $(g^S)^{-\mathscr{X}}(1-(g^S)^{-\mathscr{X}})$:} Similarity, we have
\begin{align*}
    \int_{\bbr}(g^S)^{-\mathscr{X}}(\xi)\ (1-(g^S)^{-\mathscr{X}}(\xi))d\xi&=\int_\bbr g^S(\xi)(1-g^S(\xi))\ d\xi=\int_{-\infty}^0 g^S(\xi)\ d\xi+\int_0^\infty 1-g^S(\xi) \ d\xi\\
    &\leq C\int_\bbr e^{-C\deltas |\xi|}d\xi\leq\frac{C}{\deltas}.
\end{align*}

Obviously, we have
\[\begin{aligned}
    \wt v^{\mathrm{core}}&=(\overline{v}_{+}-v_m)(g^S)^{-\mathscr{X}}+\overline{v}_{-}+g^R(v_m-\overline{v}_{-})\\
    &=\overline{v}_{+}-(\overline{v}_{+}-v_m)(1-(g^S)^{-\mathscr{X}})-(v_m-\overline{v}_{-})(1-g^R).
\end{aligned}\]
Therefore, 
\[\begin{aligned}
    \|W(\wt v^{\mathrm{core}}-\overline{v}_{-})\|_{L^1(\bbr)}&=\|(1-g^R)(1-(g^S)^{-\mathscr{X}})(\wt v^{\mathrm{core}}-\overline{v}_{-})\|_{L^1(\bbr)}\\
    &=\|(1-g^R)(1-(g^S)^{-\mathscr{X}})[(\overline{v}_{+}-v_m)(g^S)^{-\mathscr{X}}+(v_m-\overline{v}_{-})g^R]\|_{L^1(\bbr)}\\
    &\leq \deltar\|(1-g^R)g^R]\|_{L^1(\bbr)}+\deltas\|(1-(g^S)^{-\mathscr{X}})(g^S)^{-\mathscr{X}}\|_{L^1(\bbr)}\\
    &\leq  C(1+t).
\end{aligned}\]
and
\[\begin{aligned}
    \|s(\wt v^{\mathrm{core}}-\overline{v}_{+})\|_{L^1(\bbr)}&=\|[g^R(1-(g^S)^{-\mathscr{X}})+(g^S)^{-\mathscr{X}}](\wt v^{\mathrm{core}}-\overline{v}_{+})\|_{L^1(\bbr)}\\
    &\leq \deltas\|g^R(1-(g^S)^{-\mathscr{X}})\|_{L^1(\bbr)} +\deltar\|g^R(1-g^R)\|_{L^1(\bbr)} \\
    &\quad+\deltas\|(g^S)^{-\mathscr{X}}(1-(g^S)^{-\mathscr{X}})\|_{L^1(\bbr)}+ \deltar\|(g^S)^{-\mathscr{X}}(1-g^R)\|_{L^1(\bbr)}\\
    &\leq C(1+t)+C(1+t)+C+C\frac{\deltar}{\deltas}\\
    &\leq  C\left(1+t+\frac{\deltar}{\deltas}\right).
\end{aligned}\]
Since $\|W(\wt v^{\mathrm{core}}-\overline{v}_{-})\|_{L^\infty(\bbr)}$, $\|s(\wt v^{\mathrm{core}}-\overline{v}_{+})\|_{L^1(\bbr)}\leq C\delta_0<\infty$, we immediately obtain
\[\|W(\wt v^{\mathrm{core}}-\overline{v}_{-})\|_{L^p(\bbr)}\leq C(1+t)^{\frac1p},\quad \|s(\wt v^{\mathrm{core}}-\overline{v}_{+})\|_{L^p(\bbr)}\leq C\left(1+t+\frac{\deltar}{\deltas}\right)^{\frac 1p}.\]

For the term $Ws$, we have
\[\begin{aligned}
     \|Ws\|_{L^p(\bbr)}&\leq \|Ws\|_{L^1(\bbr)}^{\frac1p}\\
&\leq \left(\|g^R(1-g^R)\|_{L^1(\bbr)}+\|(g^S)^{-\mathscr{X}}(1-(g^S)^{-\mathscr{X}})\|_{L^1(\bbr)}\right)^{\frac1p}\\
&\leq C\left(1+t+\frac{1}{\deltas}\right)^{\frac1p}.
\end{aligned}\]
\end{proof}
\begin{lemma}[Estimate of Ansatz \eqref{eq:ansatz-v}-\eqref{eq:ansatz-u}]\label{lem:esti-ansatz}
    \begin{equation}
        \|(\wt v^{\mathrm{per}},\wt u^{\mathrm{per}})\|_{W^{2,\infty}(\bbr)}\leq C\eps_{\mathrm{per}}e^{-\alpha t}\leq C\min\{\deltar,\deltas\}e^{-\alpha t}
    \end{equation}
\end{lemma}
\begin{proof}
By the definition of \eqref{eq:ansatz-v}-\eqref{eq:ansatz-u}, Lemma \ref{lem: period}, and the Sobolev inequality, we have
\begin{equation*}
    \begin{aligned}
        \|(\wt v^{\mathrm{per}},\wt u^{\mathrm{per}})\|_{L^\infty(\bbr)}
    &\leq C\sum_{\pm}\left(\|v_{\pm}-\overline{v}_{\pm}\|_{L^\infty(\bbr)}+\|u_{\pm}-\overline{u}_{\pm}\|_{L^\infty(\bbr)}\right)\\
    &\leq C\sum_{\pm}\left(\|v_{\pm}-\overline{v}_{\pm}\|_{H^1(\pi_{\pm})}+\|u_{\pm}-\overline{u}_{\pm}\|_{H^1(\pi_{\pm})}\right)\\
    &\leq C\eps_{\mathrm{per}}e^{-\alpha t}.
    \end{aligned}
\end{equation*}

This implies
\begin{equation*}
    \|(\wt v^{\mathrm{per}},\wt u^{\mathrm{per}})(t,\cdot)\|_{L^\infty(\bbr)}\leq C\eps_{\mathrm{per}}e^{-\alpha t}\leq C\min\{\deltar,\deltas\}e^{-\alpha t}.
\end{equation*}

For the $L^\infty$-estimate of $(\wt v^{\mathrm{per}},\wt u^{\mathrm{per}})$,
\begin{equation*}
\begin{aligned}
    \|\wt v_\xi^{\mathrm{per}}\|_{L^{\infty}(\bbr)}&\leq \sum_{\pm}\|(v_{\pm})_x\|_{L^{\infty}(\bbr)}+\|v_{\pm}-\overline{v}_{\pm}\|_{L^\infty(\bbr)}\left(\|g_x^R\|_{L^\infty(\bbr)}+\|g^S_{\xi}\|_{L^\infty(\bbr)}\right)\\
    &\leq C\sum_{\pm}\|v_{\pm}\|_{W^{1,\infty}(\bbr)}\leq C\sum_{\pm}\|v_{\pm}\|_{H^2(\pi_\pm)}\\
    &\leq C\eps_{\mathrm{per}}e^{-\alpha t}\leq C\min\{\deltar,\deltas\}e^{-\alpha t}.
\end{aligned}
\end{equation*}

Similarly, we have
\begin{equation*}
     \|\wt u_\xi^{\mathrm{per}}\|_{L^{\infty}(\bbr)} \leq C\eps_{\mathrm{per}}e^{-\alpha t}\leq C\min\{\deltar,\deltas\}e^{-\alpha t}.
\end{equation*}
And by same token, we have
\begin{equation*}
     \|(\wt v_{\xi\xi}^{\mathrm{per}},\wt u_{\xi\xi}^{\mathrm{per}})\|_{L^{\infty}(\bbr)} \leq C\sum_{\pm}\|v_{\pm}\|_{H^3(\bbr)}\leq C\eps_{\mathrm{per}}e^{-\alpha t}\leq C\min\{\deltar,\deltas\}e^{-\alpha t}.
\end{equation*}
So far, we have reached the conclusion.
\end{proof}

\begin{lemma}[Residual estimates]\label{lem:res-est}
Under the hypotheses of Proposition \ref{prop2}, there exists
$C$ which depends only on $\alpha,\s,\s_m,\deltas,\deltar$ such that for all $t\in[0,T]$,
\begin{equation}\label{res-est}
\begin{gathered}
    \|R_1\|_{H^1(\bbr)}\le C\eps_{\mathrm{per}}e^{-\alpha t},\\
\|R_2\|_{L^2(\bbr)}\le C\sqrt{\eps_{\mathrm{per}}}e^{-\alpha t}\sqrt{1+t},\\
\|R_3\|_{L^2(\bbr)}\le C\sqrt{\eps_{\mathrm{per}}}e^{-\alpha t}\sqrt{1+t},
\end{gathered}
\end{equation}
where $R_1,R_2$ and $R_3$ are as in \eqref{residual} and \eqref{eq:f1f2}.
\end{lemma}

\begin{proof}
\noindent$\bullet$ {\bf Estimate on the term $R_1$:} From Lemma \ref{R_1} and Remark \ref{rem:intp}, we have
\begin{equation*}
    \|B_1\|_{L^\infty(\bbr)}+\|B_2\|_{L^\infty(\bbr)}\leq \sum_{\pm}\|v_{\pm}-\overline{v}_{\pm}\|_{L^\infty(\bbr)}+\|u_{\pm}-\overline{u}_{\pm}\|_{L^\infty(\bbr)}\leq C\eps_{\mathrm{per}}e^{-\alpha t}.
\end{equation*}
So this yields
\[\|R_1(t,\cdot)\|_{L^2(\bbr)}\leq C\eps_{\mathrm{per}}e^{-\alpha t}\left(\|g_x^R\|_{L^2(\bbr)}+\|g^S_{\xi}\|_{L^2(\bbr)}\right)\leq C\eps_{\mathrm{per}}e^{-\alpha t}.\]
For simplicity, we note that
\begin{equation}\label{eq:decomposition}
    q_{\pm}=v-\overline{v}_{\pm},\ r_{\pm}=u_{\pm}-\overline{u}_{\pm}.
\end{equation}
So we have
\[
\begin{aligned}
B_1&=\lambda_1(\wt{v}^R)(q_--q_+)+(r_--r_+),\\
B_2&=(\sigma+\dot{\mathscr X})(q_--q_+)+(r_--r_+).
\end{aligned}
\]
And this implies that
\[
\begin{aligned}
\partial_\xi B_1
=&\lambda_1'(\wt{v}^R)\wt{v}_\xi^R(q_--q_+)
+\lambda_1(\wt{v}^R)\partial_\xi(q_--q_+)
+\partial_\xi(r_--r_+),\\
\partial_\xi B_2
=&(\sigma+\dot{\mathscr X})\partial_\xi(q_--q_+)
+\partial_\xi(r_--r_+).
\end{aligned}
\]
Thus, we have the $L^\infty$-estimate of $\partial_\xi B_1$ and $\partial_\xi B_2$,
\[\|\partial_\xi B_1\|_{L^\infty(\bbr)}+\|\partial_\xi B_2\|_{L^\infty(\bbr)}\leq C\eps_{\mathrm{per}}e^{-\alpha t.}\]
Through a direct calculation, we have
\[
\begin{aligned}
\partial_\xi R_1
={}&(1-(g^S)^{-\mathscr{X}})g^R_{\xi\xi} B_1
 +(1-g^R)(g^S)^{-\mathscr{X}}_{\xi\xi}B_2
 -g_\xi^R (g^S)^{-\mathscr{X}}_\xi(B_1+B_2)\\
&+(1-(g^S)^{-\mathscr{X}})g_\xi^R\,\partial_\xi B_1
 +(1-g^R)(g^S)^{-\mathscr{X}}_\xi\,\partial_\xi B_2 .
\end{aligned}
\]
Finally, $\|\partial_\xi R_1\|_{L^2(\bbr)}$ can be estimated as 
\[\begin{aligned}
\|\partial_\xi R_1(t)\|_{L^2(\bbr)}
&\le C\varepsilon_{\mathrm{per}}e^{-\alpha t}
(\|g_{\xi\xi}^R\|_{L^2(\bbr)}+\|(g^S)^{-\mathscr{X}}_{\xi\xi}\|_{L^2(\bbr)}
+\|g_\xi^R\|_{L^2(\bbr)}+\|g_\xi^R\|_{L^2(\bbr)}+\|(g^S)^{-\mathscr{X}}_\xi\|_{L^2(\bbr)})\\
&\leq  C\varepsilon_{\mathrm{per}}e^{-\alpha t}.
\end{aligned}\]

\noindent$\bullet$ {\bf Estimate on the term $R_2$:}
Since $W+s=1$, we have $W_t+s_t=0$ and $W_\xi+s_\xi=0$. By applying \eqref{eq:NS}, we have
\begin{align*}
\wt u^{\mathrm{per}}_\tau
-\sigma\wt u^{\mathrm{per}}_\xi&=(\partial_\tau-\s \partial_\xi)(Wr_{-}+sr_{+})\\
&=(W_\tau-\sigma W_\xi)(r_{-}-r_{+})+W[(r_{-})_\tau-\sigma(r_{-})_\xi]+s[(r_{+})_\tau-\sigma(r_{+})_\xi]\\
&=-W[p(v_{-})-p(\overline v_{-})]_\xi
-s[p(v_{+})-p(\overline v_{+})]_\xi+W\left(\frac{(r_{-})_{\xi}}{v_{-}}\right)_\xi
+s\left(\frac{(r_{+})_{\xi}}{v_{+}}\right)_\xi\\
&\qquad+(W_\tau-\sigma W_\xi)(r_{-}-r_{+})\\
&=W_\xi\left[
p(v_{-})-p(\overline v_{-})
-p(v_{+})+p(\overline v_{+})
-\frac{(r_{-})_{\xi}}{v_{-}}
+\frac{(r_{+})_{\xi}}{v_{+}}
\right]\\
&\qquad+\partial_\xi\left[
-W[p(v_{-})-p(\overline v_{-})]
-s[p(v_{+})-p(\overline v_{+})]
+W\frac{(r_{-})_{\xi}}{v_{-}}
+s\frac{(r_{+})_{\xi}}{v_{+}}\right]\\
&\qquad+(W_\tau-\sigma W_\xi)(r_{-}-r_{+}).
\end{align*}

Therefore
\begin{align*}
R_2=&(W_\tau-\sigma W_\xi)(r_{-}-r_{+})\\
&+W_\xi\left[
p(v_{-})-p(\overline v_{-})-p(v_{+})+p(\overline v_{+})-\frac{(r_{-})_{\xi}}{v_{-}}+\frac{(r_{+})_{\xi}}{v_{+}}\right]\\
&+\partial_\xi\Bigg\{
p(\wt v)-p(\wt v^{\mathrm{core}})-W[p(v_{-})-p(\overline v_{-})]
-s[p(v_{+})-p(\overline v_{+})]\Bigg\}\\
&\qquad+\partial_\xi\Bigg\{-\frac{\wt{u}_\xi}
{\wt{v}}
+\frac{(\wt{u}^{\mathrm{core}})_\xi}{\wt v^{\mathrm{core}}}
+W\frac{(r_{-})_{\xi}}{v_{-}}+s\frac{(r_{+})_{\xi}}{v_{+}}\Bigg\}\\
&=:R_{21}+R_{22}+R_{23}+R_{24}.
\end{align*}

We first estimate $R_{21}+R_{22}$. By applying $g_t^R+\lambda_1(\wt v^R)g_x^R=0$, we have
\[\begin{aligned}
    W_\tau-\sigma W_\xi=W_t=\lambda_1(\wt v^R)g_x^R(1-(g^S)^{-\mathscr{X}})+(\sigma+\dot{\mathscr X})
(1-g^R)(g^S)^{-\mathscr{X}}_{\xi}.
\end{aligned}\]
The boundedness of  $\lambda_1(\wt v^R),\sigma$, and $\dot{\mathscr  X}$ implies
\[
|W_\tau-\sigma W_\xi|
+|W_\xi|
\le C(|g_x^R|+|(g^S)^{-\mathscr{X}}_\xi)|).
\]
On the other hand, we have\[
\|r_{-}-r_{+}\|_{L^\infty(\bbr)}\le\|r_{-}\|_{L^\infty(\bbr)}+\|r_{+}\|_{L^\infty(\bbr)}\leq C\eps_{\mathrm{per}}e^{-\alpha t},
\]
and
\[
\left\|
p(v_{-})-p(\overline v_{-})-p(v_{+})+p(\overline v_{+})-\frac{(r_{-})_{\xi}}{v_{-}}+\frac{(r_{+})_{\xi}}{v_{+}}\right\|_{L^\infty(\bbr)}\le C\eps_{\mathrm{per}}e^{-\alpha t}.
\]
Therefore, the above estimates yields
\begin{equation}\label{eq:R21+R22}
    \|R_{21}\|_{L^p(\bbr)}+\|R_{22}\|_{L^p(\bbr)}\leq C\eps_{\mathrm{per}}e^{-\alpha t},\ p=1,2.
\end{equation}

Then, we estimate $R_{23}$. We first process
\[
\partial_\xi\left\{p(\wt v)-p(\wt v^{\mathrm{core}})
-W[p(v_{-})-p(\overline v_{-})]-s[p(v_{+})-p(\overline v_{+})]\right\}.
\]
By applying $\wt v-\wt v^{\mathrm{core}}=\wt v^{\mathrm{per}}=Wq_{-}+sq_{+}$, we compute that
\begin{align*}
&p(\wt v)-p(\wt v^{\mathrm{core}})
-W[p(v_{-})-p(\overline v_{-})]-s[p(v_{+})-p(\overline v_{+})]\\
=&Wq_{-}\int_0^1
\left[p'(\wt v^{\mathrm{core}}+\theta\wt v^{\mathrm{per}})
-p'(\overline v_{-}+\theta q_{-})\right]d\theta+sq_{+}\int_0^1
\left[p'(\wt v^{\mathrm{core}}+\theta\wt v^{\mathrm{per}})
-p'(\overline v_{+}+\theta q_{+})\right]d\theta.
\end{align*}
By a direct calculation, we obtain
\begin{align*}
    &\partial_\xi\left[p'(\wt v^{\mathrm{core}}+\theta\wt v^{\mathrm{per}})
-p'(\overline v_{-}+\theta q_{-})\right]\\
&=p''(\wt v^{\mathrm{core}}+\theta\wt v^{\mathrm{per}})\bigl[(\wt v^{\mathrm{core}})_\xi+\theta(\wt v^{\mathrm{per}})_\xi\bigr]-\theta p''(\overline v_{-}+\theta q_{-})(q_{-})_{\xi}\\
&=p''(\wt v^{\mathrm{core}}+\theta\wt v^{\mathrm{per}})(\wt v^{\mathrm{core}})_\xi+\theta p''(\wt v^{\mathrm{core}}+\theta\wt v^{\mathrm{per}})
\bigl[(\wt v^{\mathrm{per}})_\xi-(q_{-})_{\xi}\bigr]\\
&\quad+\theta\left[
p''(\wt v^{\mathrm{core}}+\theta\wt v^{\mathrm{per}})
-p''(\overline v_{-}+\theta q_{-})
\right](q_{-})_{\xi}
\end{align*}
Observing then $\wt v^{\mathrm{per}}=Wq_{-}+sq_{+}$ and $(\wt v^{\mathrm{per}})_\xi-(q_{-})_{\xi}
=s((q_{+})_{\xi}-(q_{-})_{\xi})+W_\xi(q_{-}-q_{+})$, we have
\begin{align*}
    &|\partial_\xi\left[p'(\wt v^{\mathrm{core}}+\theta\wt v^{\mathrm{per}})
-p'(\overline v_{-}+\theta q_{-})\right]|\\
&\leq |(\wt v^{\mathrm{core}})_{\xi}|+C\eps_{\mathrm{per}}e^{-\alpha t}\left(s+|W_\xi|+|(\wt v^{\mathrm{core}}+\theta\wt v^{\mathrm{per}})-(\overline v_{-}+\theta q_{-})|\right)\\
&\leq |(\wt v^{\mathrm{core}})_{\xi}|+C\eps_{\mathrm{per}}e^{-\alpha t}\left(s+|W_\xi|+|\wt v^{\mathrm{core}}-\overline v_{-}+\theta s(q_{+}-q_{-})|\right)\\
&\leq |(\wt v^{\mathrm{core}})_{\xi}|+C\eps_{\mathrm{per}}e^{-\alpha t}\left(s+|W_\xi|+|\wt v^{\mathrm{core}}-\overline v_{-}|\right)
\end{align*}
The above estimates yields
\begin{equation}
    \begin{aligned}
    &\left|\partial_\xi\left\{Wq_{-}\int_0^1
\left[p'(\wt v^{\mathrm{core}}+\theta\wt v^{\mathrm{per}})
-p'(\overline v_{-}+\theta q_{-})\right]d\theta\right\}\right|\\
\leq&|W_\xi||q_{-}|+W|(q_{-})_\xi|(|\wt v^{\mathrm{core}}-\overline v_{-}|+|\wt v^{\mathrm{per}}-q_{-}|)\\
&+W|q_{-}|\sup_{\theta\in[0,1]}|\partial_\xi\left[p'(\wt v^{\mathrm{core}}+\theta\wt v^{\mathrm{per}})
-p'(\overline v_{-}+\theta q_{-})\right]|\\
\leq &\ C\eps_{\mathrm{per}}|W_\xi|e^{-\alpha t}+ C\eps_{\mathrm{per}}e^{-\alpha t}(W|\wt v^{\mathrm{core}}-\overline v_{-}|+Ws)\\
&+C\eps_{\mathrm{per}}e^{-\alpha t}(|W_\xi|+|(\wt v^{\mathrm{core}})_\xi|
+W|\wt v^{\mathrm{core}}-\overline v_{-}|+Ws)\\
\leq& C\eps_{\mathrm{per}}e^{-\alpha t}(|W_\xi|+|(\wt v^{\mathrm{core}})_\xi|
+W|\wt v^{\mathrm{core}}-\overline v_{-}|+Ws).
\end{aligned}
\end{equation}
By replacing \(W,q_{-},\overline v_{-}\) into \(s,q_{+},\overline v_{+}\), we have
\begin{equation*}\label{R23p}
    \begin{aligned}
&\left|
\partial_\xi\left\{sq_{+}\int_0^1[p'(\wt v^{\mathrm{core}}+\theta\wt v^{\mathrm{per}})-p'(\overline v_{+}+\theta q_{+})]\,d\theta
\right\}\right|\\
&\le C\eps_{\mathrm{per}}e^{-\alpha t}(|W_\xi|+|(\wt v^{\mathrm{core}})_\xi|+s|\wt v^{\mathrm{core}}-\overline v_{+}|+Ws).
\end{aligned}
\end{equation*}
Finally we obtain the estimate of $R_{23}$ as following
\begin{equation}\label{eq:R23}
    \begin{aligned}
       |R_{23}|&= |\partial_\xi\left\{p(\wt v)-p(\wt v^{\mathrm{core}})
-W[p(v_{-})-p(\overline v_{-})]-s[p(v_{+})-p(\overline v_{+})]\right\}|\\
&\le C\eps_{\mathrm{per}}e^{-\alpha t}(|W_\xi|+|(\wt v^{\mathrm{core}})_\xi|+W|\wt v^{\mathrm{core}}-\overline v_{-}|+s|\wt v^{\mathrm{core}}-\overline v_{+}|+Ws).
    \end{aligned}
\end{equation}

We next process $R_{24}$. That is
\[R_{24}=\partial_\xi\left[-\frac{\wt{u}_\xi}
{\wt{v}}
+\frac{(\wt{u}^{\mathrm{core}})_\xi}{\wt v^{\mathrm{core}}}
+W\frac{(r_{-})_{\xi}}{v_{-}}
+s\frac{(r_{+})_{\xi}}{v_{+}}\right].\]
By noticing that $(\wt u^{\mathrm{per}})_\xi=W_\xi(r_{-}-r_{+})+W(r_{-})_{\xi}+s(r_{+})_{\xi}$, we have
\begin{align*}
    &-\frac{\wt{u}_\xi}{\wt{v}}+\frac{(\wt{u}^{\mathrm{core}})_\xi}{\wt v^{\mathrm{core}}}+W\frac{(r_{-})_{\xi}}{v_{-}}+s\frac{(r_{+})_{\xi}}{v_{+}}\\
    &=\frac{(\wt{u}^{\mathrm{core}})_\xi \wt{v}^{\mathrm{per}}}{\wt v\wt v^{\mathrm{core}} }-\frac{(\wt{u}^{\mathrm{per}})_\xi}{\wt v}+W\frac{(r_{-})_{\xi}}{v_{-}}+s\frac{(r_{+})_{\xi}}{v_{+}}\\
    &=\frac{(\wt{u}^{\mathrm{core}})_\xi\wt v^{\mathrm{per}}}{\wt v\wt v^{\mathrm{core}}}-\frac{W_\xi(r_{-}-r_{+})}{\wt v}+W(r_{-})_{\xi}\left(\frac1{v_{-}}
-\frac1{\wt v}\right)+s(r_{+})_{\xi}\left(\frac1{v_{+}}-\frac1{\wt v}\right).
\end{align*}
We then estimate the $\partial_\xi$ of these four terms. For the first term,we have
\[
\begin{aligned}
\left|\partial_\xi
\left(
\frac{(\wt{u}^{\mathrm{core}})_\xi\wt v^{\mathrm{per}}}{\wt v^{\mathrm{core}}\wt v}
\right)\right|&\leq\left|\frac{(\wt{u}^{\mathrm{core}})_{\xi\xi}\wt v^{\mathrm{per}}
+(\wt{u}^{\mathrm{core}})_\xi(\wt v^{\mathrm{per}})_\xi}
{\wt v^{\mathrm{core}}\wt v}\right|+\left|\frac{(\wt{u}^{\mathrm{core}})_\xi\wt v^{\mathrm{per}}
[(\wt v^{\mathrm{core}})_\xi\wt v+\wt v^{\mathrm{core}}\wt v_\xi]}{(\wt v^{\mathrm{core}})^2\wt v^2}\right|\\
&\leq C\eps_{\mathrm{per}}e^{-\alpha t}(|(\wt{u}^{\mathrm{core}})_\xi|+|(\wt{u}^{\mathrm{core}})_{\xi\xi}|).
\end{aligned}
\]
For the second term, $|r_{-}-r_{+}|+|(r_{-})_{\xi}-(r_{+})_{\xi}|
\le C\eps_{\mathrm{per}}e^{-\alpha t}$ yields
\[
\begin{aligned}
\left|\partial_\xi\left(-\frac{W_\xi(r_{-}-r_{+})}{\wt v}
\right)\right|&\leq\left|\frac{W_{\xi\xi}(r_{-}-r_{+})}{\wt v}\right|+\left|\frac{W_\xi((r_{-})_{\xi}-(r_{+})_{\xi})}{\wt v}\right|+\left|\frac{W_\xi(r_{-}-r_{+})\wt v_\xi}{\wt v^2}\right|\\
&\leq C\eps_{\mathrm{per}}e^{-\alpha t}(|W_{\xi\xi}|+|W_\xi|).
\end{aligned}
\]

For the third term, we have
\[\partial_\xi\left\{W(r_{-})_{\xi}\left(\frac1{v_{-}}
-\frac1{\wt v}\right)\right\}=W_\xi (r_{-})_{\xi}\left(\frac1{v_{-}}
-\frac1{\wt v}\right)+W(r_{-})_{\xi\xi}\left(\frac1{v_{-}}
-\frac1{\wt v}\right)+W(r_{-})_{\xi}\left(\frac1{v_{-}}
-\frac1{\wt v}\right)_\xi.\]
It's easy to observe that
\[\left|W_\xi (r_{-})_{\xi}\left(\frac1{v_{-}}
-\frac1{\wt v}\right)\right|\leq C\eps_{\mathrm{per}}e^{-\alpha t}|W_\xi|.\]
Through a direct calculation, we have
\[
\wt v-v_{-}=\wt v^{\mathrm{core}}+Wq_{-}+sq_{+}-(\overline v_{-}+q_{-})=\wt v^{\mathrm{core}}-\overline v_{-}+s(q_{+}-q_{-}).
\]
And this imply that
\[|\wt v-v_{-}|
\le |\wt v^{\mathrm{core}}-\overline v_{-}|+C\eps_{\mathrm{per}}e^{-\alpha t}s.\]
Therefore, we obtain
\[\left|W(r_{-})_{\xi\xi}\left(\frac1{v_{-}}
-\frac1{\wt v}\right)\right|\leq C\eps_{\mathrm{per}}e^{-\alpha t}W|\wt v-v_{-}|\leq C\eps_{\mathrm{per}}e^{-\alpha t}W(|\wt v^{\mathrm{core}}-\overline v_{-}|+s).\]
By recalling $\wt v^{\mathrm{per}}=Wq_{-}+sq_{+}$, $(\wt v^{\mathrm{per}})_\xi-(q_{-})_{\xi}
=s((q_{+})_{\xi}-(q_{-})_{\xi})+W_\xi(q_{-}-q_{+})$ and $(v_{\pm})_\xi=(q_{\pm})_\xi$, we compute that
\[\begin{aligned}
    \left|W(r_{-})_{\xi}\left(\frac1{v_{-}}
-\frac1{\wt v}\right)_\xi\right|&\leq C\eps_{\mathrm{per}}e^{-\alpha t}|W|\left(\left|\frac{\wt{v}_\xi-(q_{-})_\xi}{(v_{-})^2}\right|+|\wt{v}_\xi|\left|\frac{1}{(\wt{v})^2}-\frac{1}{(v_{-})^2}\right|\right)\\
& \leq C\eps_{\mathrm{per}}e^{-\alpha t}|W|\left(|\wt{v}_\xi-(q_{-})_\xi|+|\wt v-v_{-}|\right)\\
&\leq C\eps_{\mathrm{per}}e^{-\alpha t}|W|(|(\wt{v}^{\mathrm{core}})_\xi|+|(\wt{v}^{\mathrm{per}})_\xi-(q_{-})_\xi|+|\wt{v}^{\mathrm{core}}-\overline{v}_{-}|+|\wt{v}^{\mathrm{per}}-q_{-}|)\\
&\leq  C\eps_{\mathrm{per}}e^{-\alpha t}|W|(|(\wt{v}^{\mathrm{core}})_\xi|+|\wt{v}^{\mathrm{core}}-\overline{v}_{-}|+s|q_{+}-q_{-}|+s+|W_\xi|)\\
&\leq C\eps_{\mathrm{per}}e^{-\alpha t}|W|(|(\wt{v}^{\mathrm{core}})_\xi|+|\wt{v}^{\mathrm{core}}-\overline{v}_{-}|+s+|W_\xi|).
\end{aligned}\]
So the third term can be estimated as
\[\left|\partial_\xi\left\{W(r_{-})_{\xi}\left(\frac1{v_{-}}
-\frac1{\wt v}\right)\right\}\right|\leq C\eps_{\mathrm{per}}e^{-\alpha t}(|W_\xi|+|(\wt{v}^{\mathrm{core}})_\xi|+W|\wt{v}^{\mathrm{core}}-\overline{v}_{-}|+Ws).
\]

Similarly, the forth term can be estimated as
\[\left|\partial_\xi\left\{s(r_{+})_{\xi}\left(\frac1{v_{+}}-\frac1{\wt v}\right)\right\}\right|\le C\eps_{\mathrm{per}}e^{-\alpha t}(|W_\xi|+|(\wt{v}^{\mathrm{core}})_\xi|+s|\wt{v}^{\mathrm{core}}-\overline v_{+}|+Ws).
\]

Finally, we obtained the estimate of $R_{24}$
\begin{equation}\label{eq:R24}
\begin{aligned}
|R_{24}|&=\left|
\partial_\xi\left\{
-\frac{\wt u_\xi}{\wt v}+\frac{\wt u^{\mathrm{core}}_\xi}{\wt v^{\mathrm{core}}}+W\frac{(r_{-})_{\xi}}{v_{-}}+s\frac{(r_{+})_{\xi}}{v_{+}}\right\}\right|\\
&\le C\eps_{\mathrm{per}}e^{-\alpha t}\bigl[|W_\xi|+|W_{\xi\xi}|+|(\wt{v}^{\mathrm{core}})_\xi|+|(\wt{u}^{\mathrm{core}})_\xi|+|(\wt{u}^{\mathrm{core}})_{\xi\xi}|\\
&\quad+W|\wt{v}^{\mathrm{core}}-\overline v_{-}|+s|\wt{v}^{\mathrm{core}}-\overline v_{+}|+Ws\bigr].
\end{aligned}
\end{equation}
By combining \eqref{eq:R21+R22}, \eqref{eq:R23} and \eqref{eq:R24}, $R_2$ can be estimated as 
\[\begin{aligned}
    \|R_2\|_{L^p(\bbr)}&\leq C\eps_{\mathrm{per}}e^{-\alpha t}(1+\|W(\wt{v}^{\mathrm{core}}-\overline v_{-})\|_{L^p(\bbr)}+\|s(\wt{v}^{\mathrm{core}}-\overline v_{+})\|_{L^p(\bbr)}+\|Ws\|_{L^p(\bbr)})\\
    &\leq C\eps_{\mathrm{per}}e^{-\alpha t}\left(1+\frac{1}{\deltas}+t\right)^{\frac{1}{p}}.
\end{aligned}\]
Especially, when $p=2$ we have
\[\begin{aligned}
    \|R_2\|_{L^2(\bbr)}&\leq C\sqrt{\eps_{\mathrm{per}}}e^{-\alpha t}\sqrt{1+t}.
\end{aligned}\]

\noindent$\bullet$ {\bf Estimate on the term $R_3$:} Since $\partial_t=\partial_\tau-\s\partial_\xi$ and \eqref{eq:NS} yields
\[
\partial_t\left[u_{\pm}-\overline u_{\pm}-(\ln v_{\pm})_x
\right]=-[p(v_{\pm}-p(\overline v_{\pm})]_x,\]
we have
\[(\partial_\tau -\sigma\partial_\xi)
\left[r_{\pm}-(\ln v_{\pm})_\xi\right]=-[p(v_{\pm})-p(\overline v_{\pm})]_\xi.\]
By applying $W+s=1$, we have
\[
\begin{aligned}
(F_h)_\tau-(F_h)_\xi&=(W_\tau-\sigma W_\xi)
\left[r_{-}-(\ln v_{-})_\xi\right]+W(\partial_\tau-\sigma\partial_\xi)
\left[r_{-}-(\ln v_{-})_\xi\right]\\
&\quad+(s_\tau-\sigma s_\xi)
\left[r_{+}-(\ln v_{+})_\xi\right]+s(\partial_\tau-\sigma\partial_\xi)
\left[r_{+}-(\ln v_{+})_\xi\right]\\
&=(W_\tau-\sigma W_\xi)
\left[
r_{-}-r_{+}
-(\ln v_{-})_\xi+(\ln v_{+})_\xi
\right]\\
&\quad-W[p(v_{-})-p(\overline v_{-})]_\xi-s[p(v_{+})-p(\overline v_{+})]_\xi\\
&=(W_\tau-\sigma W_\xi)
\left[
r_{-}-r_{+}-(\ln v_{-})_\xi+(\ln v_{+})_\xi
\right]+W_\xi
\left[
p(v_{-})-p(\overline v_{-})
-p(v_{+})+p(\overline v_{+})
\right]\\
&\quad-\partial_\xi
\left\{
W[p(v_{-})-p(\overline v_{-})]
+s[p(v_{+})-p(\overline v_{+})]
\right\}.
\end{aligned}
\]
Thus, we obtain
\[
\begin{aligned}
R_3&=(F_h)_\tau-\s (F_h)_\xi
+[p(\wt v)-p(\wt v^{\mathrm{core}})]_\xi\\
&=(W_\tau-\sigma W_\xi)
\left[
r_{-}-r_{+}-(\ln v_{-})_\xi+(\ln v_{+})_\xi
\right]\\
&\quad+W_\xi\left[
p(v_{-})-p(\overline v_{-})
-p(v_{+})+p(\overline v_{+})
\right]\\
&\quad+\partial_\xi\Big\{
p(\wt v)-p(\wt v^{\mathrm{core}})-W[p(v_{-})-p(\overline v_{-})]
-s[p(v_{+})-p(\overline v_{+})]
\Big\}\\
&=:R_{31}+R_{32}+R_{33}.
\end{aligned}
\]
Now, we recall that
\[
|W_\tau-\sigma W_\xi|
+|W_\xi|
\le C(|g_x^R|+|(g^S)^{-\mathscr{X}}_\xi)|).
\]
Therefore, $R_{31}$ can be estimated as
\[\begin{aligned}
    |R_{31}|&\leq  C(|g_x^R|+|(g^S)^{-\mathscr{X}}_\xi)|)\cdot(|r_{-}-r_{+}|+|(v_{-})_\xi|+|(v_{+})_{\xi})|)\\
    &\leq C\eps_{\mathrm{per}}e^{-\alpha t}(|g_x^R|+|(g^S)^{-\mathscr{X}}_\xi)|).
\end{aligned}\]
And $R_{32}$ can be estimated as
\[\begin{aligned}
    |R_{32}|&\leq  C(|g_x^R|+|(g^S)^{-\mathscr{X}}_\xi)|)\cdot(|v_{-}-\overline{v}_{-}|+|v_{+}-\overline{v}_{+}|)\\
    &\leq C\eps_{\mathrm{per}}e^{-\alpha t}(|g_x^R|+|(g^S)^{-\mathscr{X}}_\xi)|).
\end{aligned}\]
By a direct observation, we find that $R_{33}=R_{23}$, so we have
\begin{equation}
    \begin{aligned}
       |R_{33}|&= |\partial_\xi\left\{p(\wt v)-p(\wt v^{\mathrm{core}})
-W[p(v_{-})-p(\overline v_{-})]-s[p(v_{+})-p(\overline v_{+})]\right\}|\\
&\le C\eps_{\mathrm{per}}e^{-\alpha t}(|W_\xi|+|(\wt v^{\mathrm{core}})_\xi|+W|\wt v^{\mathrm{core}}-\overline v_{-}|+s|\wt v^{\mathrm{core}}-\overline v_{+}|+Ws).
    \end{aligned}
\end{equation}
Finally, we obtained the estimate of $R_{3}$
\[\|R_{3}\|_{L^p\bbr)}\leq C\eps_{\mathrm{per}}e^{-\alpha t}\left\{\left(1+\frac{\deltar}{\deltas}+t\right)^{\frac{1}{p}}+\left(\frac{1}{\deltas}\right)^{\frac{1}{p}}\right\}.\]
And especially, we have
\[\|R_{3}\|_{L^2\bbr)}\leq C\sqrt{\eps_{\mathrm{per}}}e^{-\alpha t}\sqrt{1+t}.\]
\end{proof}

\subsection{Construction of weight function}
We define the weight function $a$ by
\begin{equation}\label{eq:weight}
a(\xi):=1+\frac{\lambda}{\deltas}(p(v_m)-p(\wt v^S(\xi))),
\end{equation}
where the constant $\lambda$ is chosen to be so small but far bigger than $\deltas$ such that 
\begin{equation}\label{eq:lamsmall}
\deltas\ll \lambda \le C\sqrt{\deltas}.
\end{equation}
Notice that 
\begin{equation}\label{eq:a-bound}
1<a(\xi)<1+\lambda,
\end{equation}
and 
\begin{equation}\label{eq:a-prime}
a^\prime(\xi)=-\frac{\lambda}{\deltas}p^\prime(\wt v^S)\wt v^S_\xi>0,
\end{equation}
and so,
\begin{equation}\label{eq:d-weight}
|a'|\sim \frac{\lambda}{\deltas} |\wt v^S_\xi|.
\end{equation}

\subsection{Relative entropy method} \label{ssec:ent}
We rewrite the system \eqref{hNS-1} in the flux form. Set
\begin{equation}
U:=\begin{pmatrix}v\\ h\end{pmatrix},\qquad
A(U):=\begin{pmatrix}-\s v-h\\ -\s h+p(v)\end{pmatrix}.
\end{equation}
Then \eqref{hNS-1} is equivalent to
\begin{equation}\label{system-0}
\partial_\tau U +\partial_\xi A(U)= \begin{pmatrix} \big(\ln v\big)_{\xi\xi} \\ 0\end{pmatrix},
\end{equation}
Consider the entropy $\eta(U):=\frac{h^2}{2}+Q(v)$ with $Q'(v)=-p(v)$, so that
\begin{equation}\label{vh-nabla}
\nabla\eta(U)=\begin{pmatrix}-p(v)\\ h\end{pmatrix}.
\end{equation}
Since $-p'(v)v=\gamma p(v)$, we have
\begin{equation}\label{vh-log}
(\ln v)_{\xi\xi}=\Big(\frac{(-p(v))_\xi}{\gamma p(v)}\Big)_\xi .
\end{equation}

Using the non-negative matrix
\begin{equation}
M(U):=\begin{pmatrix}\dfrac1{\gamma p(v)}&0\\[2mm]0&0\end{pmatrix},
\end{equation}
the system \eqref{system-0} reads
\begin{equation}\label{vh-flux}
\partial_t U+\partial_\xi A(U)=\partial_\xi\big(M(U)\partial_\xi\nabla\eta(U)\big).
\end{equation}

Let
\begin{equation}\label{tilU}
\wt U:=\begin{pmatrix}\wt v\\[1mm] \wt h\end{pmatrix}
=\begin{pmatrix}
\wt v^R+(\wt v^S)^{-\mathscr{X}}-v_m+\wt{v}^{\mathrm{per}}\\[1mm]
\wt u^R+(\wt h^S)^{-\mathscr{X}}-u_m+F_h
\end{pmatrix},
\end{equation}
with $F_h$ as in \eqref{Fh}, then
\begin{equation}\label{tilU-sys}
\partial_t\wt U+\partial_\xi A(\wt U)
=\partial_\xi\big(M(\wt U)\partial_\xi\nabla\eta(\wt U)\big)
-\dot{\mathscr{X}}\,\partial_\xi(\wt U^S)^{-\mathscr{X}}
+\begin{pmatrix}F_3+R_1\\[1mm] F_2+R_3\end{pmatrix},
\end{equation}
where $\wt U^S:=(\wt v^S,\wt h^S)$, $F_2$ is the core-based quantity in \eqref{ff1f2},
\begin{equation}\label{defent}
\eta(U|V)=\eta(U)-\eta(V) -\nabla\eta(V) (U-V),
\end{equation}
and the relative flux defined by
\begin{equation}\label{defa}
A(U|V)=A(U)-A(V) -\nabla A(V) (U-V).
\end{equation}

Let $G(\cdot;\cdot)$ be the flux of the relative entropy defined by
\begin{equation}\label{defg}
G(U;V) = G(U)-G(V) -\nabla \eta(V) (A(U)-A(V)),
\end{equation}
where $G$ is the entropy flux of $\eta$, i.e., $\nabla G(U)=\nabla\eta(U)\nabla A(U)$. In fact, we can compute that 
\begin{equation*}
    G(U)=p(v)h-\frac{\s}{2}h^2-\s Q(v).
\end{equation*}

By a straightforward computation, for the system \eqref{system-0}, we have
\begin{align}
\begin{aligned}\label{relative_e}
&\eta(U|\wt U)=\frac{|h-\wt h |^2}{2} + Q(v|\wt v),\\
& A(U|\wt U)={0 \choose p(v|\wt v)},\\
&G(U;\wt U)=(p(v)-p(\wt v)) (h-\wt h)-\s \eta(U|\wt U),
\end{aligned}
\end{align}
where the relative pressure is defined as
\begin{equation}\label{pressure-relative}
p(v|w)=p(v)-p(w)-p'(w)(v-w).
\end{equation}

Below, we will estimate the relative entropy (weighted by $a(\xi)$ defined in \eqref{eq:weight}) of the solution $U$ of \eqref{vh-flux} w.r.t. the shifted wave \eqref{tilU-sys} as follows: 
\[
a^{-\mathscr{X}}\eta\big(U|\wt U \big).
\]

\begin{lemma}[Relative Entropy Evolution Identity]\label{lem:relent}
Let $a$ be a weight function, then we have
\begin{equation}\label{master}
\ \frac{d}{d\tau}\int_\R a^{-\mathscr{X}}(\xi)\,\eta(U|\wt U)\,d\xi
=\dot{\mathscr{X}}(\tau)\,\mathcal{Y}(U)+\mathcal{J}^{\mathrm{bad}}(U)-\mathcal{J}^{\mathrm{good}}(U)
+\mathcal{R}^{\mathrm{per}}(U),\ 
\end{equation}
where
\begin{equation}\label{Y}
\mathcal{Y}(U):= - \int_{\bbr} \!a_\xi^{-\mathscr{X}} \eta(U|\wt U ) d\xi +\int_\bbr a^{-\mathscr{X}} \nabla^2\eta(\wt U) (\wt U^S)_\xi^{-\mathscr{X}}  (U-\wt U) d\xi,
\end{equation}
\begin{equation}\label{Jbad}
\begin{aligned}
\mathcal{J}^{bad}(U):= &\int_\bbr a_\xi^{-\mathscr{X}} \big(p(v)-p(\wt v)\big) \big(h-\wt h\big) d\xi + \s\int_\bbr a^{-\mathscr{X}}  (\wt v^S)^{-\mathscr{X}}_\xi p(v|\wt v) d\xi  \\
& \quad -\int_\bbr a_\xi^{-\mathscr{X}}\frac{p(v)-p(\wt v)}{\gamma p(v)}  \partial_\xi \big(p(v)-p(\wt v)\big)  d\xi +\int_\bbr a_\xi^{-\mathscr{X}} \big(p(v)-p(\wt v)\big)^2  \frac{\partial_{\xi} p(\wt v)}{\gamma p(v)p(\wt v)}   d\xi\\
&\quad   -\int_\bbr a^{-\mathscr{X}} \partial_\xi \big(p(v)-p(\wt v)\big)  \frac{p(\wt v)-p(v)}{\gamma p(v)p(\wt v)}\partial_{\xi} p(\wt v)  d\xi+\int_\bbr a^{-\mathscr{X}} (p(v)-p(\wt v)) F_3 d\xi \\
& \quad  -\int_\bbr a^{-\mathscr{X}} (h-\wt h) F_2 d\xi,
\end{aligned}
\end{equation}
\begin{equation}\label{Jgood}
\begin{aligned}
\mathcal{J}^{good}(U):= &\frac{\sigma}{2}\int_\bbr a_\xi^{-\mathscr{X}}\left| h-\wt h\right|^2 d\xi  +\sigma  \int_\bbr  a_\xi^{-\mathscr{X}} Q(v|\wt v) d\xi + \int_\bbr a^{-\mathscr{X}}  \wt u^R_\xi  p(v|\wt v) d\xi \\
& \quad +\int_\bbr \frac{a^{-\mathscr{X}}}{\gamma p(v)} |\partial_\xi \big(p(v)-p(\wt v)\big)|^2 d\xi.
\end{aligned}
\end{equation}
and the \textbf{newly added periodic residual} is
\begin{equation}\label{eq:Rper}
\begin{aligned}
\mathcal{R}^{\mathrm{per}}(U):=&\int_\R a^{-\mathscr{X}}\big(p(v)-p(\wt v)\big)R_1\,d\xi
-\int_\R a^{-\mathscr{X}}\,p(v|\wt v)\,R_1\,d\xi\\
&-\int_\R a^{-\mathscr{X}}\big(h-\wt h\big)R_3d\xi-\int_\R a^{-\mathscr{X}}\,\wt{u}^{\mathrm{per}}_\xi\,p(v|\wt v)\,d\xi .
\end{aligned}
\end{equation}

\end{lemma}

\begin{proof}
By the definition of the relative entropy with \eqref{defent} and \eqref{vh-flux}, we first have
\begin{equation}
\begin{aligned}
&\frac{d}{d\tau}\int_{\bbr}  a^{-\mathscr{X}}(\xi) \eta\big(U(\tau,\xi)|\wt U(\tau,\xi) \big) d\xi \\
&=-\dot{\mathscr{X}} (\tau)\int_{\bbr} \!a_\xi^{-\mathscr{X}} \eta(U|\wt U ) d\xi  
+\int_\bbr \!\!  a^{-\mathscr{X}} \bigg[\Big(\nabla\eta(U)-\nabla\eta(\wt U)\Big) \partial_\tau U  -\nabla^2\eta(\wt U) (U-\wt U) \partial_t \tilde U \bigg] d\xi\\
&=-\dot{\mathscr{X}} (t)\int_{\bbr} \!a_\xi^{-\mathscr{X}} \eta(U|\wt U ) d\xi  + \int_\bbr \!\!  a^{-\mathscr{X}}\Bigg[\Big(\nabla\eta(U)-\nabla\eta(\wt  U)\Big)\!\Big(\!\!\!-\partial_\xi A(U)+ \partial_\xi\Big(M(U)\partial_\xi\nabla\eta(U) \Big) \Big)\\
&\qquad -\nabla^2\eta(\wt U) (U-\wt U) \cdot\Bigg(-\partial_\xi A(\wt U)+ \partial_\xi\Big(M(\wt U)\partial_\xi\nabla\eta(\wt U) \Big)-\dot{\mathscr{X}} \partial_\xi \big((\wt U^S)^{-\mathscr{X}} \big)+ \bmat F_3+R_1\\[1mm] F_2+R_3\emat \Bigg)  \Bigg] d\xi.
\end{aligned}
\end{equation}
Substituting \eqref{vh-flux} for $U$ and \eqref{tilU-sys} for $\wt U$
(note that $\wt U$ satisfies \eqref{tilU-sys} with residual vector
$\big(F_3+R_1,\ F_2+R_3\big)^T$), and using the definitions
\eqref{defa}--\eqref{defg} with the same computation as in \cite[Lemma 4.3]{KVW2023}, we have
\begin{equation}\label{eq:rel-2}
\frac{d}{d\tau}\int_\bbr a^{-\mathscr{X}}(\xi)\eta(U|\wt U)\,d\xi
=\dot{\mathscr{X}}(\tau)\,\mathcal{Y}(U)+\sum_{i=1}^{6}I_i+I_6^{\mathrm{per}},
\end{equation}
where $\mathcal{Y}$ is as in \eqref{Y} (coming from the term
$-\dot{\mathscr{X}}\,\partial_\xi(\wt U^S)^{-\mathscr{X}}$ in \eqref{tilU-sys}), and
\begin{equation}\label{genrhs} 
\begin{aligned}
I_1&:=-\int_\bbr a^{-\mathscr{X}}\partial_\xi G(U;\wt U)\,d\xi,\qquad
I_2:=-\int_\bbr a^{-\mathscr{X}}\partial_\xi\nabla\eta(\wt U)\,A(U|\wt U)\,d\xi,\\[1mm]
I_3&:=\int_\bbr a^{-\mathscr{X}}\big(\nabla\eta(U)-\nabla\eta(\wt U)\big)
\partial_\xi\Big(M(U)\partial_\xi\big(\nabla\eta(U)-\nabla\eta(\wt U)\big)\Big)d\xi,\\[1mm]
I_4&:=\int_\bbr a^{-\mathscr{X}}\big(\nabla\eta(U)-\nabla\eta(\wt U)\big)
\partial_\xi\Big(\big(M(U)-M(\wt U)\big)\partial_\xi\nabla\eta(\wt U)\Big)d\xi,\\[1mm]
I_5&:=\int_\bbr a^{-\mathscr{X}}(\nabla\eta)(U|\wt U)\,\partial_\xi\big(M(\wt U)\partial_\xi\nabla\eta(\wt U)\big)d\xi,\\[1mm]
I_6&:=-\int_\bbr a^{-\mathscr{X}}\nabla^2\eta(\wt U)(U-\wt U)
\begin{pmatrix}F_3\\F_2\end{pmatrix}d\xi,\qquad\\
I_6^{\mathrm{per}}&:=-\int_\bbr a^{-\mathscr{X}}\nabla^2\eta(\wt U)(U-\wt U)
\begin{pmatrix}R_1\\R_3\end{pmatrix}d\xi .
\end{aligned}
\end{equation}
In the above calculation, we have used the following relationship
\begin{equation*}
\begin{aligned}
    &\nabla^2\eta (V)(U-V) \cdot\partial_\xi A(V)=\partial_\xi \nabla \eta(V)\cdot \nabla A(V)(U-V),\\[2mm]
    &\partial_\xi G(U;V)=\left(\nabla\eta(U)-\nabla\eta(V)\right)\cdot \partial_\xi A(U)-\partial_\xi\nabla \eta(V)\cdot\left(A(U)-A(V)\right).
\end{aligned}
\end{equation*}

Using \eqref{relative_e} and \eqref{vh-nabla}, we have
\begin{equation}\label{eq:rel-3}
\begin{aligned}
I_1&=\int_\bbr a^{-\mathscr{X}}_\xi G(U;\wt U)\,d\xi\\
&
=\int_\bbr a^{-\mathscr{X}}_\xi\big(p(v)-p(\wt v)\big)\big(h-\wt h\big)\,d\xi-\frac{\s}{2}\int_\bbr a^{-\mathscr{X}}_\xi|h-\wt h|^2\,d\xi
-\s\int_\bbr a^{-\mathscr{X}}_\xi Q(v|\wt v)\,d\xi ,
\end{aligned}
\end{equation}
and
\begin{equation}\label{eq:rel-4}
    I_2=-\int_\bbr a^{-\mathscr{X}}\wt h_\xi\,p(v|\wt v)\,d\xi.
\end{equation}
By integration by parts, we have
\begin{equation}\label{eq:rel-5}
\begin{aligned}
I_3&=\int_\bbr a^{-\mathscr{X}}\big(p(v)-p(\wt v)\big)
\partial_\xi\Big(\frac1{\gamma p(v)}\partial_\xi\big(p(v)-p(\wt v)\big)\Big)d\xi\\
&=-\int_\bbr \frac{a^{-\mathscr{X}}}{\gamma p(v)}\big|\partial_\xi\big(p(v)-p(\wt v)\big)\big|^2d\xi
-\int_\bbr a^{-\mathscr{X}}_\xi\frac{p(v)-p(\wt v)}{\gamma p(v)}\partial_\xi\big(p(v)-p(\wt v)\big)d\xi,
\end{aligned}
\end{equation}
\begin{equation}\label{eq:rel-6}
\begin{aligned}
I_4&=\int_\bbr a^{-\mathscr{X}}\big(p(v)-p(\wt v)\big)
\partial_\xi\Big(\frac{p(\wt v)-p(v)}{\gamma p(v)p(\wt v)}\partial_\xi p(\wt v)\Big)d\xi\\
&=\int_\bbr a^{-\mathscr{X}}_\xi\frac{\big(p(v)-p(\wt v)\big)^2\partial_\xi p(\wt v)}{\gamma p(v)p(\wt v)}d\xi
-\int_\bbr a^{-\mathscr{X}}\partial_\xi\big(p(v)-p(\wt v)\big)
\frac{p(\wt v)-p(v)}{\gamma p(v)p(\wt v)}\partial_\xi p(\wt v)d\xi,
\end{aligned}
\end{equation}
where we used
$\nabla\eta(U)-\nabla\eta(\wt U)=\big(-p(v)+p(\wt v),\ h-\wt h\big)$,
$M(U)-M(\wt U)=\begin{pmatrix}\frac1{\gamma p(v)}-\frac1{\gamma p(\wt v)}&0\\0&0\end{pmatrix}$
and \eqref{vh-log}. Using \eqref{vh-nabla} and
$\nabla^2\eta(U)=\begin{pmatrix}-p'(v)&0\\0&1\end{pmatrix}$, we have
\begin{equation}\label{eq:rel-7}
I_5=-\int_\bbr a^{-\mathscr{X}}p(v|\wt v)(\ln\wt v)_{\xi\xi}\,d\xi,
\end{equation}
and
\begin{equation}\label{eq:rel-8}
\begin{aligned}
I_6&=\int_\bbr a^{-\mathscr{X}}p'(\wt v)(v-\wt v)F_3\,d\xi
-\int_\bbr a^{-\mathscr{X}}(h-\wt h)F_2\,d\xi\\
&=-\int_\bbr a^{-\mathscr{X}}p(v|\wt v)F_3\,d\xi
+\int_\bbr a^{-\mathscr{X}}\big(p(v)-p(\wt v)\big)F_3\,d\xi
-\int_\bbr a^{-\mathscr{X}}(h-\wt h)F_2\,d\xi\\
&=:I_7+\int_\bbr a^{-\mathscr{X}}\big(p(v)-p(\wt v)\big)F_3\,d\xi
-\int_\bbr a^{-\mathscr{X}}(h-\wt h)F_2\,d\xi,
\end{aligned}
\end{equation}
\begin{equation}\label{eq:rel-9}
\begin{aligned}
I_6^{\mathrm{per}}&=\int_\bbr a^{-\mathscr{X}}p'(\wt v)(v-\wt v)R_1\,d\xi
-\int_\bbr a^{-\mathscr{X}}(h-\wt h)R_3\,d\xi\\
&=\int_\bbr a^{-\mathscr{X}}\big(p(v)-p(\wt v)\big)R_1\,d\xi
-\int_\bbr a^{-\mathscr{X}}p(v|\wt v)R_1\,d\xi
-\int_\bbr a^{-\mathscr{X}}(h-\wt h)R_3\,d\xi,
\end{aligned}
\end{equation}
where in \eqref{eq:rel-8}--\eqref{eq:rel-9} we used
$p'(\wt v)(v-\wt v)=\big(p(v)-p(\wt v)\big)-p(v|\wt v)$.

\smallskip
\noindent\textbf{Key cancellation.}
By \eqref{eq:ansatz-h}, i.e.
$\wt h=\wt u-\big(\ln(\wt v^S)^{-\mathscr{X}}\big)_\xi
-\big[(\ln v_{-})_\xi W+(\ln v_{+})_\xi s\big]
=\wt u^{\mathrm{core}}+\wt{u}^{\mathrm{per}}-\big(\ln(\wt v^S)^{-\mathscr{X}}\big)_\xi
-\big[(\ln v_{-})_\xi W+(\ln v_{+})_\xi s\big]$,
and the definition of $F_3$ in \eqref{eq:f1f2}, we have
\begin{equation}\label{eq:rel-10}
\begin{aligned}
\wt h_\xi+(\ln\wt v)_{\xi\xi}+F_3
&=\Big[(\wt u^{\mathrm{core}})_\xi+\wt{u}^{\mathrm{per}}_\xi-(\ln(\wt v^S)^{-\mathscr{X}})_{\xi\xi}-\big[(\ln v_{-})_\xi W+(\ln v_{+})_\xi s\big]_\xi\Big]\\
&\qquad+(\ln\wt v)_{\xi\xi}+\Big[\big(\ln(\wt v^S)^{-\mathscr{X}}-\ln\wt v\big)_{\xi\xi}+\big[(\ln v_{-})_\xi W+(\ln v_{+})_\xi s\big]_\xi\Big]\\
&=(\wt u^{\mathrm{core}})_\xi+\wt{u}^{\mathrm{per}}_\xi
=\wt u^R_\xi+(\wt u^S)^{-\mathscr{X}}_\xi+\wt{u}^{\mathrm{per}}_\xi
=\wt u^R_\xi-\s(\wt v^S)^{-\mathscr{X}}_\xi+\wt{u}^{\mathrm{per}}_\xi,
\end{aligned}
\end{equation}
where the last equality used $(\wt u^S)'=-\s(\wt v^S)'$. Note that the two brackets
$\pm\big[(\ln v_{-})_\xi W+(\ln v_{+})_\xi s\big]_\xi$ cancel \textbf{exactly}, since $\wt h$ in \eqref{eq:ansatz-h}
and $F_3$ in \eqref{eq:f1f2} contain the \emph{same} oscillation correction. Thus \eqref{eq:rel-4}, \eqref{eq:rel-7} and the definition of $I_7$ in \eqref{eq:rel-8} yield
\begin{equation}\label{eq:rel-11}
\begin{aligned}
    I_2+I_5+I_7&=-\int_\bbr a^{-\mathscr{X}}\big(\wt h_\xi+(\ln\wt v)_{\xi\xi}+F_3\big)\,p(v|\wt v)\,d\xi \\
    &=-\int_\bbr a^{-\mathscr{X}}\big(\wt u^R_\xi-\s(\wt v^S)^{-\mathscr{X}}_\xi+\wt{u}^{\mathrm{per}}_\xi\big)\,p(v|\wt v)\,d\xi .
\end{aligned}
\end{equation}

\smallskip
\noindent\textbf{Assembly.}
Substituting \eqref{eq:rel-3}-\eqref{eq:rel-11} into \eqref{eq:rel-2}, we obtain
\begin{equation*}
\begin{aligned} 
\frac{d}{dt}\int_\bbr a^{-\mathscr{X}}(\xi)\eta(U|\wt U)\,d\xi&=\dot{\mathscr{X}}(\tau)\,\mathcal{Y}(U)+\sum_{i=1}^5I_i+I_7+(I_6-I_7)+I_6^{\mathrm{per}}\\
&=\dot{\mathscr{X}}(\tau)\,\mathcal{Y}(U)+\mathcal J^{\mathrm{bad}}(U)-\mathcal J^{\mathrm{good}}(U)
+\mathcal{R}^{\mathrm{per}}(U),
\end{aligned}
\end{equation*}
\end{proof}

\begin{lemma}[Maximization in terms of $h-\wt h$]\label{lem:max}
Let $a:\bbr\to\bbr_{+}$ be as in \eqref{eq:weight}, and $\wt U$ be the periodicized
shifted wave as in \eqref{tilU}. Then, for any $U\in\bbr_{+}\times\bbr$,
\begin{equation}\label{max}
\mathcal J^{\mathrm{bad}}(U)-\mathcal J^{\mathrm{good}}(U)=\mathcal B(U)-\mathcal G(U),
\end{equation}
where
\begin{equation}\label{defB}
\begin{aligned}
\mathcal B(U):=&\frac1{2\s}\int_\bbr a^{-\mathscr{X}}_\xi\big|p(v)-p(\wt v)\big|^2d\xi
+\s\int_\bbr a^{-\mathscr{X}}(\wt v^S)^{-\mathscr{X}}_\xi\,p(v|\wt v)\,d\xi\\
&-\int_\bbr a^{-\mathscr{X}}_\xi\frac{p(v)-p(\wt v)}{\gamma p(v)}\,\partial_\xi\big(p(v)-p(\wt v)\big)\,d\xi\\
&+\int_\bbr a^{-\mathscr{X}}_\xi\frac{\big(p(v)-p(\wt v)\big)^2\partial_\xi p(\wt v)}{\gamma p(v)p(\wt v)}\,d\xi\\
&-\int_\bbr a^{-\mathscr{X}}\,\partial_\xi\big(p(v)-p(\wt v)\big)
\frac{p(\wt v)-p(v)}{\gamma p(v)p(\wt v)}\,\partial_\xi p(\wt v)\,d\xi\\
&+\int_\bbr a^{-\mathscr{X}}\big(p(v)-p(\wt v)\big)F_3\,d\xi
-\int_\bbr a^{-\mathscr{X}}\big(h-\wt h\big)F_2\,d\xi,
\end{aligned}
\end{equation}
and
\begin{equation}\label{defG}
\begin{aligned}
\mathcal G(U):=&\frac{\s}{2}\int_\bbr a^{-\mathscr{X}}   _\xi\Big|h-\wt h-\frac{p(v)-p(\wt v)}{\s}\Big|^2d\xi
+\s\int_\bbr a^{-\mathscr{X}}_\xi\,Q(v|\wt v)\,d\xi\\
&+\int_\bbr a^{-\mathscr{X}}\,\wt u^R_\xi\,p(v|\wt v)\,d\xi
+\int_\bbr \frac{a^{-\mathscr{X}}}{\gamma p(v)}\big|\partial_\xi\big(p(v)-p(\wt v)\big)\big|^2d\xi,
\end{aligned}
\end{equation}
where $F_2$ is the core-based quantity as in \eqref{ff1f2} and $F_3$ is the localized quantity as in \eqref{eq:f1f2}.
\end{lemma}

\begin{remark}\label{rem:good}
Since $\s a_\xi>0$ (see \eqref{eq:a-prime}) and $a>0$ (see \eqref{eq:a-bound}),
$-\mathcal G$ consists of four good terms.
\end{remark}

\begin{proof}[Proof of Lemma \ref{lem:max}]
Let $J_1$ and $J_2$ be the first terms of $\mathcal J^{\mathrm{bad}}(U)$ and
$-\mathcal J^{\mathrm{good}}(U)$ respectively:
\begin{equation*}
J_1:=\int_\bbr a^{-\mathscr{X}}_\xi\big(p(v)-p(\wt v)\big)\big(h-\wt h\big)d\xi,\qquad
J_2:=-\frac{\s}{2}\int_\bbr a^{-\mathscr{X}}_\xi\big|h-\wt h\big|^2d\xi .
\end{equation*}
Applying the quadratic identity
$\di\alpha z^2+\beta z=\alpha\big(z+\frac{\beta}{2\alpha}\big)^2-\frac{\beta^2}{4\alpha}$
with $\di z:=h-\wt h$, $\di\alpha:=-\frac{\s}{2}$, $\di \beta:=p(v)-p(\wt v)$
to the integrands of $J_1+J_2$, we have
\begin{equation}\label{quad}
-\frac{\s}{2}\big|h-\wt h\big|^2+\big(p(v)-p(\wt v)\big)\big(h-\wt h\big)
=-\frac{\s}{2}\Big|h-\wt h-\frac{p(v)-p(\wt v)}{\s}\Big|^2
+\frac{\big|p(v)-p(\wt v)\big|^2}{2\s}.
\end{equation}
The remaining terms of $\mathcal J^{\mathrm{bad}}(U)$ and $-\mathcal J^{\mathrm{good}}(U)$
are left unchanged, which gives \eqref{max}--\eqref{defG}.
\end{proof}

\subsection{Maximization in terms of $h-\wt h$}
First of all, using Lemma \ref{lem:relent} and Lemma \ref{lem:max} together
with the change of variable $\xi\mapsto \xi+\mathscr{X}(\tau)$, we have
\begin{equation}\label{mainrhs}
\frac{d}{dt}\int_\bbr a\,\eta\big(U^{\mathscr{X}}|\wt U^{\mathscr{X}}\big)d\xi
=\dot{\mathscr{X}}(\tau)\,\mathcal{Y}(U^{\mathscr{X}})+\mathcal B(U^{\mathscr{X}})-\mathcal G(U^{\mathscr{X}})
+\mathcal{R}^{\mathrm{per}}(U^{\mathscr{X}}),
\end{equation}
where, noting from \eqref{tilU} and \eqref{Fh} (with the dependence on $\mathscr{X}$ restored),
\begin{equation}\label{432-U}
\wt U^{\mathscr{X}}:=\begin{pmatrix}\wt v^{\mathscr{X}}\\[1mm]\wt h^{\mathscr{X}}\end{pmatrix}
=\begin{pmatrix}
(\wt v^R)^{\mathscr{X}}+\wt v^S-v_m+(\wt{v}^{\mathrm{per}})^{\mathscr{X}}\\[1mm]
(\wt u^R)^{\mathscr{X}}+\wt h^S-u_m+F_h^{\mathscr{X}}
\end{pmatrix}.
\end{equation}

For the bad terms and good terms, we use the following notations:
\begin{equation}\label{sbg}
\mathcal B(U):=\sum_{i=1}^{5}\mathcal{B}_i(U)+\mathcal{S}_1(U)+\mathcal{S}_2(U),
\qquad
\mathcal G(U):=\mathcal{G}_1(U)+\mathcal{G}_2(U)+\mathcal{G}^R(U)+\mathcal{D}(U),
\end{equation}
where
\begin{equation}\label{433-B}
\begin{aligned}
\mathcal{B}_1(U)&:=\frac1{2\s}\int_\bbr a_\xi\big|p(v)-p(\wt v^{\mathscr{X}})\big|^2d\xi,\qquad
\mathcal{B}_2(U):=\s\int_\bbr a\,(\wt v^S)_\xi\,p(v|\wt v^{\mathscr{X}})\,d\xi,\\[1mm]
\mathcal{B}_3(U)&:=-\int_\bbr a_\xi\frac{p(v)-p(\wt v^{\mathscr{X}})}{\gamma p(v)}\,
\partial_\xi\big(p(v)-p(\wt v^{\mathscr{X}})\big)d\xi,\\[1mm]
\mathcal{B}_4(U)&:=\int_\bbr a_\xi\frac{\big(p(v)-p(\wt v^{\mathscr{X}})\big)^2\partial_\xi p(\wt v^{\mathscr{X}})}
{\gamma p(v)p(\wt v^{\mathscr{X}})}d\xi,\\[1mm]
\mathcal{B}_5(U)&:=-\int_\bbr a\,\partial_\xi\big(p(v)-p(\wt v^{\mathscr{X}})\big)
\frac{p(\wt v^{\mathscr{X}})-p(v)}{\gamma p(v)p(\wt v^{\mathscr{X}})}\,\partial_\xi p(\wt v^{\mathscr{X}})\,d\xi,\\[1mm]
\mathcal{S}_1(U)&:=\int_\bbr a\big(p(v)-p(\wt v^{\mathscr{X}})\big)
\Big[\big(\ln\wt v^S-\ln\wt v^{\mathscr{X}}\big)_{\xi\xi}
+\big((\ln v_{-})^{\mathscr{X}} W^{\mathscr{X}}_\xi+(\ln v_{+})^{\mathscr{X}} s^{\mathscr{X}}_\xi\big)_\xi\Big]d\xi,\\[1mm]
\mathcal{S}_2(U)&:=-\int_\bbr a\big(h-\wt h^{\mathscr{X}}\big)
\big(p(\wt v^{\mathrm{core}})^{\mathscr{X}}-p((\wt v^R)^{\mathscr{X}})-p(\wt v^S)\big)_\xi d\xi,
\end{aligned}
\end{equation}
and
\begin{equation}\label{433-G}
\begin{aligned}
\mathcal{G}_1(U)&:=\frac{\s}{2}\int_\bbr a_\xi\Big|h-\wt h^{\mathscr{X}}
-\frac{p(v)-p(\wt v^{\mathscr{X}})}{\s}\Big|^2d\xi,\qquad
\mathcal{G}_2(U):=\s\int_\bbr a_\xi\,Q(v|\wt v^{\mathscr{X}})\,d\xi,\\[1mm]
\mathcal{G}^R(U)&:=\int_\bbr a\,(\wt u^R_\xi)^{\mathscr{X}}\,p(v|\wt v^{\mathscr{X}})\,d\xi,\qquad
\mathcal{D}(U):=\int_\bbr \frac{a}{\gamma p(v)}\big|\partial_\xi\big(p(v)-p(\wt v^{\mathscr{X}})\big)\big|^2d\xi,
\end{aligned}
\end{equation}
where $(\wt u^R_\xi)^{\mathscr{X}}:=\wt u^R_\xi(\tau,\xi+\s \tau+\mathscr{X}(\tau))$.
Note that $\mathcal{S}_1,\mathcal{S}_2$ are nothing but the shifted versions of the
$F_3$- and $F_2$-terms of \eqref{Jbad}, i.e.
\[\mathcal{S}_1=\int_{\bbr}a(p(v)-p(\wt v^{\mathscr{X}}))F_3^{\mathscr{X}}d\xi,\;\mathcal{S}_2=-\int_{\bbr}a(h-\wt h^{\mathscr{X}})F_2^{\mathscr{X}}d\xi,\]
with $F_2,F_3$ defined in \eqref{ff1f2}, \eqref{eq:f1f2}.

For notational simplicity in this section, we omit the dependence of the solution
on the shift, i.e., $(v,h)=(v^{\mathscr{X}},h^{\mathscr{X}})$.
First, note from the a priori assumption with the change of variable
$\xi\mapsto\xi+\mathscr{X}(\tau)$ that
\begin{equation}\label{smpressure}
\big\|p(v)-p(\wt v^{\mathscr{X}})\big\|_{L^\infty((0,T)\times\bbr)}
\le C\big\|v-\wt v^{\mathscr{X}}\big\|_{L^\infty((0,T)\times\bbr)}
\le C\big\|v-\wt v^{\mathscr{X}}\big\|_{L^\infty(0,T;H^1(\bbr))}\le C\eps_1 .
\end{equation}

For $\mathcal{Y}$, we have from \eqref{relative_e} and $\nabla^2\eta(U)=\begin{pmatrix}-p'(v)&0\\0&1\end{pmatrix}$
(after the same change of variable) that
\begin{equation}\label{435-Y}
\begin{aligned}
\mathcal{Y}(U)&=-\int_\bbr a_\xi\,\eta(U|\wt U^{\mathscr{X}})\,d\xi
+\int_\bbr a\,\nabla^2\eta(\wt U^{\mathscr{X}})\,(\wt U^S)_\xi\,(U-\wt U^{\mathscr{X}})\,d\xi\\
&=-\int_\bbr a_\xi\Big(\frac{|h-\wt h^{\mathscr{X}}|^2}{2}+Q(v|\wt v^{\mathscr{X}})\Big)d\xi
+\int_\bbr a\,\wt h^S_\xi\,(h-\wt h^{\mathscr{X}})\,d\xi
-\int_\bbr a\,p'(\wt v^{\mathscr{X}})\,\wt v^S_\xi\,(v-\wt v^{\mathscr{X}})\,d\xi .
\end{aligned}
\end{equation}
We decompose the functional $\mathcal{Y}$ as follows:
\begin{equation}\label{435-decomp}
\mathcal{Y}:=\sum_{i=1}^{6}\mathcal{Y}_i,
\end{equation}
where
\begin{equation}\label{435-Yi}
\begin{aligned}
\mathcal{Y}_1(U)&:=\int_\bbr \frac a\s\,\wt h^S_\xi\,\big(p(v)-p(\wt v^{\mathscr{X}})\big)d\xi,\qquad
\mathcal{Y}_2(U):=-\int_\bbr a\,p'(\wt v^S)\,\wt v^S_\xi\,(v-\wt v^{\mathscr{X}})\,d\xi,\\[1mm]
\mathcal{Y}_3(U)&:=\int_\bbr a\,\wt h^S_\xi\Big(h-\wt h^{\mathscr{X}}
-\frac{p(v)-p(\wt v^{\mathscr{X}})}{\s}\Big)d\xi,\\[1mm]
\mathcal{Y}_4(U)&:=-\int_\bbr a\big(p'(\wt v^{\mathscr{X}})-p'(\wt v^S)\big)\wt v^S_\xi\,(v-\wt v^{\mathscr{X}})\,d\xi,\\[1mm]
\mathcal{Y}_5(U)&:=-\frac12\int_\bbr a_\xi\Big(h-\wt h^{\mathscr{X}}
-\frac{p(v)-p(\wt v^{\mathscr{X}})}{\s}\Big)
\Big(h-\wt h^{\mathscr{X}}+\frac{p(v)-p(\wt v^{\mathscr{X}})}{\s}\Big)d\xi,\\[1mm]
\mathcal{Y}_6(U)&:=-\int_\bbr a_\xi\,Q(v|\wt v^{\mathscr{X}})\,d\xi
-\int_\bbr \frac{a_\xi}{2\s^2}\big(p(v)-p(\wt v^{\mathscr{X}})\big)^2d\xi .
\end{aligned}
\end{equation}

Notice from \eqref{X(t)} (after the change of variable $\xi\mapsto\xi+\mathscr{X}(\tau)$) that
\begin{equation}\label{defxy}
\dot{\mathscr{X}}(\tau)=-\frac M{\deltas}\big(\mathcal{Y}_1+\mathcal{Y}_2\big),
\end{equation}
and so,
\begin{equation}\label{XY}
\dot{\mathscr{X}}(\tau)\,\mathcal{Y}=-\frac{\deltas}{M}\big|\dot{\mathscr{X}}(\tau)\big|^2
+\dot{\mathscr{X}}(\tau)\sum_{i=3}^{6}\mathcal{Y}_i .
\end{equation}

Finally, the shifted periodic residual in \eqref{eq:Rper} reads
\begin{equation}\label{eq:RperX}
\begin{aligned}
\mathcal{R}^{\mathrm{per}}(U^{\mathscr{X}})=&\int_\bbr a\big(p(v)-p(\wt v^{\mathscr{X}})\big)R_1^{\mathscr{X}}d\xi
-\int_\bbr a\,p(v|\wt v^{\mathscr{X}})\,R_1^{\mathscr{X}}d\xi\\[1mm]
&-\int_\bbr a\big(h-\wt h^{\mathscr{X}}\big)R_3^{\mathscr{X}}d\xi-\int_\bbr a\,(\wt{u}^{\mathrm{per}})^{\mathscr{X}}_\xi\,p(v|\wt v^{\mathscr{X}})\,d\xi.
\end{aligned}
\end{equation}

We have the following estimate.

\begin{lemma}\label{lem-sharp}
There exists $C>0$ such that
\begin{equation}\label{sharp-eq}
\begin{aligned}
&-\frac{\deltas}{2M}\big|\dot{\mathscr{X}}\big|^2
+\mathcal{B}_1+\mathcal{B}_2 -\mathcal{G}_2 -\frac{3}{4}\mathcal{D} \\
\le &-C\int_\bbr \big|(\wt v^S)_\xi\big|\big|p(v)-p(\wt v^{\mathscr{X}})\big|^2d\xi
+C\int_\bbr |a_\xi|\big|p(v)-p(\wt v^{\mathscr{X}})\big|^3d\xi\\
&\quad +C\int_\bbr |a_\xi|\big|(\wt v^R)^{\mathscr{X}}-v_m\big|\big|p(v)-p(\wt v^{\mathscr{X}})\big|^2d\xi+C\eps_{\mathrm{per}}e^{-\alpha t}\int_\bbr |a_\xi||w|^2d\xi 
 .
\end{aligned}
\end{equation}
\end{lemma}
\begin{proof}
    We first rewrite the main terms in terms of the new variables $y$ and $w$:
\begin{equation}\label{omega}
w :=p(v)-p(\wt v^{\mathscr{X}}),
\end{equation}
and
\begin{equation}\label{y-xi}
y:=\frac{p(v_m)-p(\wt v^S(\xi))}{\deltas}.
\end{equation}
Note that
\begin{equation}
\frac{dy}{d\xi} =-\frac{1}{\delta_S}p(\wt v^S)_\xi>0,
\end{equation}
and the change of variable $\xi\in\bbr\mapsto y\in (0,1)$ will be used below. Note also that $a(\xi)=1+\lambda y$ and so $a'(\xi)=\lambda (dy/d\xi)$.

To perform the sharp estimates, we will consider the $O(1)$-constants:
\[
\s_m:=\sqrt{-p'(v_m)},\qquad \alpha_m:=\frac{\gamma+1}{2\gamma\s_m p(v_m)},
\]
which are indeed independent of the small constants $\deltas,\deltar$, since $\di\frac{v_{+}}{2}\le v_m\le v_{+}$. 

Note that
\begin{equation}\label{sm1}
    |\sigma-\sigma_m|\le C\delta_S,
\end{equation}
and
\begin{equation}\label{sm2}
\begin{aligned}
|\wt v-v_m|&\leq |\wt v^{S}-v_m|+|(\wt v^R)^{\mathscr{X}}-v_m|+|(\wt v^{\mathrm{per}})^\mathscr{X}|\\
&\leq \delta_S+\delta_R+C\eps_{per}\leq C\delta_0    
\end{aligned}
\end{equation}
with together with $\s_m^2 = -p'(v_m)=\gamma p(v_m)^{\frac1\gamma+1}$ implies
\begin{equation}\label{sm3}
 |\s_m^2 -|p'(\wt v^S)||\le C\deltas,\quad \left|\frac{1}{\sigma_m^2}-\frac{p(\wt v^S)^{-\frac1\gamma-1}}{\gamma}\right|\le C\delta_S,\quad \left|\frac{1}{\sigma_m^2}-\frac{p(\wt v^{\mathscr{X}})^{-\frac1\gamma-1}}{\gamma}\right|\le C\delta_0 .
\end{equation}

Then, the rest of the proof is the same as \cite[Lemma 4.5]{KVW2023}. We leave this part in Appendix \ref{apd:B}.
\end{proof}

The following proposition is the main conclusion of this section.
\begin{proposition}\label{prop-zvh}
Under the hypotheses of Proposition \ref{prop2}, there exists $C>0$ (independent of $\delta_0, \eps_1, T$) such that for all $t\in (0,T]$,
\begin{align}
\begin{aligned}\label{esthv}
&\int_{\bbr} \left(\frac{|h-\wt h|^2}{2} +Q(v|\wt v)\right) d\xi +\deltas\int_0^t|\dot{\mathscr{X}}|^2 ds +\int_0^t \left( G_1(U)+ G^S(U) + D(U) \right) ds\\
&\quad\le C\int_{\bbr} \left(\frac{|h(0,\xi)-\wt h(0,\xi)|^2}{2} +Q(v_0|\wt v(0,\xi))\right)  d\xi  + C \deltar^{1/3},
\end{aligned}
\end{align}
where $h(0,\xi):= u_0(\xi)-(\ln v_0)_\xi(\xi)$, and
\begin{align}
\begin{aligned}\label{good1}
&G_1(U):= \frac{\lambda}{\deltas}\int_\bbr  |(\wt v^S)_\xi^{-\mathscr{X}} |  \left| h-\wt h-\frac{p(v)-p(\wt v)}{\sigma}\right|^2 d\xi,\\
&G^S(U):=\int_\bbr |(\wt v^S)_\xi^{-\mathscr{X}} | |p(v)-p(\wt v)|^2 d\xi,\\
& D(U):= \int_\bbr  |\partial_\xi \big(p(v)-p(\wt v)\big)|^2 d\xi.
\end{aligned}
\end{align}
\begin{proof}
    
First of all, we use \eqref{mainrhs}, \eqref{sbg}, \eqref{XY} to have
\begin{align*}
\begin{aligned}
\frac{d}{d\tau}\int_{\bbr} a \eta\big(U|\wt U^{\mathscr{X}} \big) d\xi &=-\frac{\deltas}{2M} |\dot{\mathscr{X}}|^2 + \mathcal{B}_1+\mathcal{B}_2 -\mathcal{G}_2 -\frac{3}{4}\mathcal{D} \\
&\quad -\frac{\delta_S}{2M} |\dot{\mathscr{X}}|^2+\dot{\mathscr{X}}\sum_{i=3}^6\mathcal{Y}_i +\sum_{i=3}^5 \mathcal{B}_i +\mathcal{S}_1 +\mathcal{S}_2 - \mathcal{G}_1- \mathcal{G}^R - \frac14\mathcal{D}\\
&\quad +\mathcal{R}^{\mathrm{per}}(U^{\mathscr{X}}).
\end{aligned}
\end{align*}
Using Lemma \ref{lem-sharp} and the Young's inequality, we find that there exist $C_1, C>0$ such that
\begin{align*}
\begin{aligned}
\frac{d}{dt}\int_{\bbr} a \eta\big(U|\wt U^{\mathscr{X}} \big) d\xi 
&\le - C_1\int_{\bbr}|(\wt v^S)_\xi| |p(v)-p(\wt v^{\mathscr{X}})|^2 d\xi +\underbrace{C\int_{\bbr}|a_\xi| |p(v)-p(\wt v^{\mathscr{X}})|^3 d\xi}_{=:K_1} \\
&\quad +\underbrace{ C\int_{\bbr}|a_\xi| |(\wt v^R)^{\mathscr{X}} -v_m | |p(v)-p(\wt v^{\mathscr{X}})|^2 d\xi}_{=:K_2} +\underbrace{C\eps_{\mathrm{per}}e^{-\alpha t}\int_\bbr |a_\xi||w|^2d\xi }_{=:K_3}\\
&\quad -\frac{\delta_S}{4M} |\dot{\mathscr{X}}|^2 +\frac{C}{\deltas}\sum_{i=3}^6|\mathcal{Y}_i|^2 +\sum_{i=3}^5 \mathcal{B}_i +\mathcal{S}_1 +\mathcal{S}_2 - \mathcal{G}_1- \mathcal{G}^R - \frac14\mathcal{D}\\
&\quad +\mathcal{R}^{\mathrm{per}}(U^{\mathscr{X}}).
\end{aligned}
\end{align*}
In what follows, to control the above bad terms, we will use the above good terms $\mathcal{G}_1,\mathcal{G}^R, \mathcal{D}$ and
\begin{equation}\label{gs-1}
\mathcal{G}^S(U):=\int_{\bbr}|(\wt v^S)_\xi| |p(v)-p(\wt v^{\mathscr{X}})|^2 d\xi.
\end{equation}
Note that from \eqref{good1} and \eqref{gs-1}, it is obvious that $G^S=\mathcal{G}^S$ with the change of variables $\xi\mapsto\xi+\mathscr{X}(\tau)$.

\noindent$\bullet$ {\bf Estimate on the cubic term $K_1$ :}
For simplicity, we use the notation $w=p(v)-p(\wt v^{\mathscr{X}})$ as in \eqref{omega}. 
We first use \eqref{eq:d-weight} and the interpolation inequality to have
\begin{align*}
\begin{aligned}
K_1 &\le C\frac{\lambda}{\deltas} \int_{\bbr} \|w\|_{L^\infty(\bbr)}^2 |(\wt v^S)_\xi| |w| d\xi\\
&\le C\frac{\lambda}{\deltas} \|w\|_{L^\infty(\bbr)}^2 \sqrt{\int_{\bbr} |(\wt v^S)_\xi| w^2 d\xi} \sqrt{\int_{\bbr} |(\wt v^S)_\xi| d\xi}\\
&\le C\frac{\lambda}{\sqrt{\deltas}}  \|w_\xi\|_{L^2(\bbr)} \|w\|_{L^2(\bbr)} \sqrt{\int_{\bbr}|(\wt v^S)_\xi| w^2 d\xi}.
\end{aligned}
\end{align*}
Using \eqref{eq:lamsmall}, \eqref{apri-ass} with \eqref{pressure2}, we have
\begin{align*}
\begin{aligned}
K_1 &\le  C\eps_1 \|w_\xi\|_{L^2(\bbr)} \sqrt{\int_{\bbr} |(\wt v^S)_\xi| w^2 d\xi}\\
&\le C\eps_1    \|w_\xi\|_{L^2(\bbr)}^2 +C\eps_1 \int_{\bbr} |(\wt v^S)_\xi| w^2 d\xi \le  \frac{1}{40}(\mathcal{D} + C_1\mathcal{G}^S).
\end{aligned}
\end{align*}
\noindent$\bullet$ {\bf Estimate on the term $K_2$ :}
Likewise, using  \eqref{eq:d-weight} and the interpolation inequality,
\begin{align*}
\begin{aligned}
K_2 &\le C\frac{\lambda}{\deltas} \|w\|_{L^4(\bbr)}^2 \| |(\wt v^S)_\xi| |(\wt v^R)^{\mathscr{X}} -v_m |\|_{L^2(\bbr)}  \\
&\le C\frac{\lambda}{\deltas} \|w_\xi\|_{L^2(\bbr)}^{\frac12}  \|w\|_{L^2(\bbr)}^{\frac32} \| |(\wt v^S)_\xi| |(\wt v^R)^{\mathscr{X}} -v_m |\|_{L^2(\bbr)} .
\end{aligned}
\end{align*}
Using \eqref{apri-ass}, Lemma \ref{interaction}, \eqref{eq:lamsmall} and Young's inequality, it holds that
\begin{align*}
\begin{aligned}
K_2 &\le C\eps_1 \|w_\xi\|_{L^2(\bbr)}^{\frac12} \frac{\lambda}{\deltas} \deltas^{\frac32} \deltar e^{-C\deltas t} \le C\eps_1 \|w_\xi\|_{L^2(\bbr)}^{\frac12}  \deltas \deltar e^{-C\deltas t} \\
&\le C\eps_1 \|w_\xi\|_{L^2(\bbr)}^2 + C\eps_1 \deltas^{4/3} \deltar^{4/3} e^{-C\deltas t} \le  \frac{1}{40} \mathcal{D} +C\eps_1 \deltas^{4/3} \deltar^{4/3} e^{-C\deltas t}.
\end{aligned}
\end{align*}

\noindent$\bullet$ {\bf Estimate on the term $K_3$ :}
\begin{align*}
K_3 &=C\eps_{\mathrm{per}}e^{-\alpha t}\int_{\bbr}|a_\xi||w|^2d\xi\leq C\eps_{\mathrm{per}}\lambda \deltas e^{-\alpha t}\int_{\bbr}|w|^2d\xi\leq C\eps_{\mathrm{per}}\deltas\eps_1^2 e^{-\alpha t}.
\end{align*}

\noindent$\bullet$ {\bf Estimates on the terms $\mathcal{Y}_i$ :}
Since
\[
|\mathcal{Y}_3| \le C\frac{\deltas}{\lambda} \int_{\bbr}|a_\xi| \left| h-\wt h^{\mathscr{X}}-\frac{p(v)-p(\wt v^{\mathscr{X}})}{\sigma}\right|d\xi \le C\frac{\deltas}{\sqrt\lambda} \sqrt{\mathcal{G}_1},
\]
we have
\[
\frac{C}{\deltas}|\mathcal{Y}_3|^2 \le C\frac{\deltas}{\lambda} \mathcal{G}_1\le\frac14 \mathcal{G}_1.
\]

Using \eqref{rel_Q}, \eqref{Q-est1}, Lemma \ref{lem:ARW} and Lemma \ref{lem:esti-ansatz}, we have
\begin{equation*}
    \begin{aligned}
    |\mathcal{Y}_4|&\le C\int_{\bbr}| (\wt v^R)^{\mathscr{X}} -v_m+(\wt{v}^{\mathrm{per}})^{\mathscr{X}}| |\wt v^S_\xi| |v-\wt v^{\mathscr{X}}| d\xi \\
    &\le C\deltar \int_{\bbr}|\wt v^S_\xi| w d\xi \le C\deltar\sqrt{\deltas} \sqrt{\int_{\bbr}|\wt v^S_\xi| w^2 d\xi },
    \end{aligned}
\end{equation*}
and so
\[
\frac{C}{\deltas}|\mathcal{Y}_4|^2 \le C\deltar^2 \mathcal{G}^S \le \frac{C_1}{40} \mathcal{G}^S.
\]

For $\mathcal{Y}_5$, we first estimate $h-\wt h^{\mathscr{X}}$ in terms of $u-\wt u^{\mathscr{X}}$ and $v-\wt v^{\mathscr{X}}$ (using the definition of $h$ in \eqref{h} and $\wt h$ in \eqref{eq:ansatz-h}) as follows.
Observe that
\begin{align}
\begin{aligned} \label{newph}
|h-\wt h^{\mathscr{X}}|&= |u-\wt u^{\mathscr{X}}-[(\ln v )_\xi-(\ln \wt{v}^{\mathscr{X}})_\xi]-[(\ln \wt{v}^{\mathscr{X}})_\xi-(\ln \wt{v}^S)_\xi-W^\mathscr{X}(\ln \wt{v}_{-}^{\mathscr{X}})_\xi-s^\mathscr{X}(\ln \wt{v}_{+}^{\mathscr{X}})_\xi]|\\
&\leq |u-\wt u^{\mathscr{X}}|+|(\ln v )_\xi-(\ln \wt{v}^{\mathscr{X}})_\xi|+|(\ln \wt{v}^{\mathscr{X}})_\xi-(\ln \wt{v}^S)_\xi-W^\mathscr{X}(\ln \wt{v}_{-}^{\mathscr{X}})_\xi-s^\mathscr{X}(\ln \wt{v}_{+}^{\mathscr{X}})_\xi|\\
&\leq |u-\wt u^{\mathscr{X}}|+|(\ln v )_\xi-(\ln \wt{v}^{\mathscr{X}})_\xi|+|(\ln (\wt{v}^{\mathscr{\mathrm{core}}})^{\mathscr{X}})_\xi-(\ln \wt{v}^S)_\xi|\\
&\quad+|(\ln \wt{v}^{\mathscr{X}})_\xi-(\ln( \wt{v}^\mathrm{core})^{\mathscr{X}})_\xi-W^\mathscr{X}(\ln \wt{v}_{-}^{\mathscr{X}})_\xi-s^\mathscr{X}(\ln \wt{v}_{+}^{\mathscr{X}})_\xi|\\
&=:H_{1}+H_2+H_3+H_4.
\end{aligned}
\end{align}
It's easy to obtain
\[    H_2\leq |\wt v^{\mathscr{X}}_\xi||v-\wt v^{\mathscr{X}}|+|(v-\wt v^{\mathscr{X}})_\xi|,\]
and
\[
    \ H_3\leq |\wt v^S_\xi||(\wt{v}^\mathrm{core})^{\mathscr{X}}-\wt v^S|+|\wt v^S||\left((\wt{v}^\mathrm{core})^{\mathscr{X}}-\wt v^S\right)_\xi|\leq  |\wt v^S_\xi||(\wt{v}^R)^{\mathscr{X}}-v_m|+|(\wt{v}^R_\xi)^{\mathscr{X}}|.\]
We recall that $\wt{v}^\mathrm{per}_\xi=W_\xi q_{-}+s_\xi q_{+}+W(q_{-})_\xi+s(q_{+})_\xi$ and $W_\xi=-s_\xi$ to obtain
\[
\begin{aligned}
H_4&=\left|\frac{(\wt v^{\mathrm{core}}_\xi)^{\mathscr{X}}+(\wt v^{\mathrm{per}}_\xi)^{\mathscr{X}}}{\wt v^{\mathscr{X}}}-\frac{(\wt v^{\mathrm{core}}_\xi)^{\mathscr{X}}}{(\wt v^{\mathrm{core}})^{\mathscr{X}}}-W^\mathscr{X}\frac{(q_{-}^{\mathscr{X}})_\xi}{\wt{v}_{-}^{\mathscr{X}}}-s^\mathscr{X}\frac{(q_{+}^{\mathscr{X}})_\xi}{\wt{v}_{+}^{\mathscr{X}}}\right|\\
&\leq |(\wt v^{\mathrm{core}}_\xi)^{\mathscr{X}})|\cdot\left|\frac{1}{\wt v^{\mathscr{X}}}-\frac{1}{(\wt v^{\mathrm{core}})^{\mathscr{X}}}\right|+\left|\frac{(W_\xi)^{\mathscr{X}}(q_{-}^{\mathscr{X}}-q_{+}^{\mathscr{X}})}{\wt v^{\mathscr{X}}}\right|\\
&\quad+W^{\mathscr{X}}|(q_{-}^{\mathscr{X}})_\xi|\left|\frac{1}{\wt v^{\mathscr{X}}}-\frac{1}{\wt{v}_{-}^{\mathscr{X}}}\right|+s^{\mathscr{X}}|(q_{+}^{\mathscr{X}})_\xi|\left|\frac{1}{\wt v^{\mathscr{X}}}-\frac{1}{\wt{v}_{+}^{\mathscr{X}}}\right|\\
&\leq C |(\wt v^{\mathrm{core}}_\xi)^{\mathscr{X}})|\cdot|{\wt v^{\mathscr{X}}}-(\wt v^{\mathrm{core}})^{\mathscr{X}}|+C|(W_\xi)^{\mathscr{X}}|\cdot|(q_{-}^{\mathscr{X}}-q_{+}^{\mathscr{X}})|\\
&\quad+C(W^{\mathscr{X}}|(q_{-}^{\mathscr{X}})_\xi||{\wt v^{\mathscr{X}}}-{\wt{v}_{-}^{\mathscr{X}}}|+s^{\mathscr{X}}|(q_{+}^{\mathscr{X}})_\xi||{\wt v^{\mathscr{X}}}-{\wt{v}_{+}^{\mathscr{X}}}|)\\
&\le C\eps_{\mathrm{per}}e^{-\alpha t}\left(
|(\wt v^{\mathrm{core}}_\xi)^{\mathscr{X}}|+|(W_\xi)^{\mathscr{X}}|+W^{\mathscr{X}}|(\wt v^{\mathrm{core}})^{\mathscr{X}}-\overline v_-|
+s|(\wt v^{\mathrm{core}})^{\mathscr{X}}-\overline v_+|+\eps_{\mathrm{per}}Ws
\right).
\end{aligned}
\]
where we used 
\[\wt v-v_{-}=\wt v^{\mathrm{core}}-\overline v_{-}+s(q_{+}-q_{-}),
\wt v-v_{+}=\wt v^{\mathrm{core}}-\overline v_{+}+W(q_{-}-q_{+}),\]
This together with the wave interaction estimates in Lemma \ref{interaction}, Lemma \ref{lem:esti-intp} and Lemma \ref{lem:esti-ansatz} implies 
\[\|h-\wt h^{\mathscr{X}}\|_{L^2(\bbr)}\leq C\left(\|u-\wt u^{\mathscr{X}}\|_{L^2(\bbr)}+\|v-\wt v^{\mathscr{X}}\|_{H^1(\bbr)}+\deltar\right)+C\sqrt{\eps_{\mathrm{per}}}e^{-\alpha t}\sqrt{1+t}.\]
Then, by using \eqref{apri-ass},
\begin{equation}\label{eq:hhe}
\|h-\wt h^{\mathscr{X}}\|_{L^\infty(0,T;L^2(\bbr))}\leq  C(\varepsilon_1+\sqrt{\deltar}).
\end{equation}
This together with \eqref{apri-ass} and $\|a_\xi\|_{L^\infty(\bbr)}\le C\lambda\deltas$ yields
\[
\begin{array}{ll}
\di |\mathcal{Y}_5|\le C|\mathcal{G}_1|^{\frac12}\|a_\xi\|^{\frac12}_{L^\infty(\bbr)}\big[\|h-\wt h^{\mathscr{X}}\|_{L^\infty(0,T;L^2(\bbr))}+\|v-\wt v^{\mathscr{X}}\|_{L^\infty(0,T;L^2(\bbr))}\big]\\[2mm]
\di \qquad\leq  C(\varepsilon_1+\delta_R)(\lambda\delta_S)^{\frac12}\mathcal{G}_1^{\frac12},
\end{array}
\]
and so
\[
\frac{C}{\deltas}|\mathcal{Y}_5|^2\le C \lambda(\varepsilon_1+\delta_R)^2\mathcal{G}_1\le\frac14 \mathcal{G}_1.
\]

Using \eqref{Q-est1} with \eqref{smpressure}, we have
\[
\frac{C}{\deltas}|\mathcal{Y}_6|^2 \le \frac{C}{\deltas} \left(\int_{\bbr} |a_\xi| w^2 d\xi\right)^2
\le \frac{C\lambda^2}{\deltas^3} \left(\int_{\bbr}|(\wt v^S)_\xi| w^2 d\xi\right)^2.
\]
Thus, by  \eqref{apri-ass} with \eqref{pressure2}, we have
\[
\frac{C}{\deltas}|\mathcal{Y}_6|^2 \le \frac{C\lambda^2}{\deltas} \|w\|_{L^2(\bbr)}^2 \int_{\bbr}|(\wt v^S)_\xi| w^2 d\xi \le C\eps_1^2  \int_{\bbr}|(\wt v^S)_\xi| w^2 d\xi\le \frac{C_1}{40} \mathcal{G}^S.
\]

\noindent$\bullet$ {\bf Estimates on the terms $\mathcal{B}_i$ :}
Using the Young's inequality, we have
\begin{align*}
|\mathcal{B}_3(U)| &\le \int_{\bbr}|a_\xi|\frac{|w|}{\gamma p(v)}|\partial_\xi w| \ d\xi \\
&\leq \frac{1}{40}\int_{\bbr}\frac{a}{\gamma p(v)}|\partial_\xi w|^2\ d\xi+10\int_\bbr\frac{|a_\xi|^2}{a}\frac{|w|^2}{\gamma p(v)}\ d\xi\\
&\leq \frac{1}{40}\mathcal{D} + C \int_\bbr |a_\xi|^2 w^2 d\xi \\
&\leq \frac{1}{40}\mathcal{D} + C  \int_\bbr \lambda\deltas\cdot \frac{\lambda}{\deltas}|(\wt v^S)_\xi| w^2 d\xi \\
&\le \frac{1}{40}(\mathcal{D} +C_1\mathcal{G}^S).  
\end{align*}
For $\mathcal{B}_4, \mathcal{B}_5$, we use the facts that 
\[
|\partial_{\xi} p(\wt v^{\mathscr{X}})|\le C( |\wt v^S_\xi|+|(\wt u^R_\xi)^{\mathscr{X}}|+|(\wt{v}_\xi^{\mathrm{per}})^{\mathscr{X}}|) \quad \mbox{by Lemma \ref{lem:ARW}},
\]
\[
\|(\wt{v}_\xi^{\mathrm{per}})^{\mathscr{X}}\|_{L^\infty(\bbr)}\leq C\eps_{\mathrm{per}}e^{-\alpha t} \quad \mbox{by Lemma \ref{lem:esti-ansatz}},
\]
and 
\[
|w|^2=|p(v)-p(\wt v^{\mathscr{X}})|^2 \le C p(v|\wt v^{\mathscr{X}})\quad \mbox{by \eqref{rel_p} and \eqref{pressure2}}.
\]
Then,
\begin{align*}
    |\mathcal{B}_4(U)| &\leq C\int_{\bbr}|a_\xi||w|^2|\partial_\xi p(\wt{v}^{\mathscr{X}})|\ d\xi\\
    &\leq C\lambda\deltas\left[\int_{\bbr}|w|^2 |\wt v^S_\xi|\ d\xi+\int_{\bbr}|w|^2|(\wt u^R_\xi)^{\mathscr{X}}|\ d\xi+\int_{\bbr}|w|^2|(\wt{v}_\xi^{\mathrm{per}})^{\mathscr{X}}|) \ d\xi\right]\\
    &\leq C\lambda\deltas\left[\int_{\bbr}|w|^2 |\wt v^S_\xi|\ d\xi+\int_{\bbr}|(\wt u^R_\xi)^{\mathscr{X}}|p(v|\wt{v}^{\mathscr{X}})\ d\xi+\int_{\bbr}|w|^2|(\wt{v}_\xi^{\mathrm{per}})^{\mathscr{X}}| \ d\xi\right]\\
    &\le \frac18(C_1\mathcal{G}^S+\mathcal{G}^R)+C\lambda\deltas\eps_{\mathrm{per}}\eps_1^2e^{-\alpha t}.
\end{align*}

In addition, using $\|(\wt u^R_\xi)^{\mathscr{X}}\|_{L^\infty(\bbr)} \le C\deltar $ by Lemma \ref{lem:ARW} and Young's inequality, we have
\begin{align*}
|\mathcal{B}_5| &\leq C \int_{\mathbb{R}} a \, |\partial_\xi w| \, |w| \, |\partial_\xi p(\wt{v}^{\mathscr{X}})| \, d\xi \\
&\leq \frac{1}{40} \int_{\mathbb{R}} \frac{a}{\gamma p(v)} |\partial_\xi w|^2 \, d\xi + C \int_{\mathbb{R}} a \, |w|^2 |\partial_\xi p(\wt{v}^{\mathscr{X}})|^2 \, d\xi \\
&\leq \frac{1}{40} \mathcal{D}(U) + C\delta_0 \int_{\mathbb{R}} a \, |w|^2 |\partial_\xi p(\wt{v}^{\mathscr{X}})| \, d\xi \\
&\leq \frac{1}{40} \mathcal{D}(U) + C\delta_0 \int_{\mathbb{R}} a \left( |\tilde{v}_\xi^S| + |(\tilde{u}_\xi^R)^{\mathscr{X}}|+|(\wt{v}_\xi^{\mathrm{per}})^{\mathscr{X}}| \right) |w|^2 \, d\xi \\
&\leq \frac{1}{40} \mathcal{D}(U) + C\delta_0 \big( \mathcal{G}^S(U) + \mathcal{G}^R(U)+\eps_{\mathrm{per}}\eps_1^2e^{-\alpha t} \big) \\
&\leq \frac{1}{40} \mathcal{D}(U) + \frac{1}{8} \big( C_1 \mathcal{G}^S(U) + \mathcal{G}^R(U)\big)+C\delta_0 \eps_{\mathrm{per}}\eps_1^2e^{-\alpha t}.
\end{align*}

\noindent$\bullet$ {\bf Estimates on the terms $\mathcal{S}_i$ :}
Recall from \eqref{433-B} that
\[
\mathcal{S}_1=\int_\bbr a\,w\,F_3^{\mathscr{X}}\,d\xi,\qquad
\mathcal{S}_2=-\int_\bbr a\big(h-\wt h^{\mathscr{X}}\big)F_2^{\mathscr{X}}\,d\xi ,
\]
where $F_2$ is the core-based localized quantity \eqref{ff1f2} and $F_3$ is the localized
quantity \eqref{eq:f1f2}. The envelope (periodic) part of $F_3$ is separated as follows:
\[F_3=F_3^{\mathrm{core}}+F_3^{\mathrm{env}},\]
where
\begin{equation}\label{F3split}
    F_3^{\mathrm{core}}:=\big(\ln(\wt v^S)^{-\mathscr{X}}-\ln\wt v^{\mathrm{core}}\big)_{\xi\xi},
\qquad
F_3^{\mathrm{env}}:=\big(\ln\wt v^{\mathrm{core}}-\ln\wt v\big)_{\xi\xi}+\partial_\xi\left[
W(\ln v_{-})_\xi+s(\ln v_{+})_\xi\right].
\end{equation}
We first analysis $F_3^{\mathrm{env}}$. Through a direct calculation, we have
\[\begin{aligned}
F_3^{\mathrm{env}}&=\frac{\wt v^{\mathrm{core}}_{\xi\xi}}{\wt v^{\mathrm{core}}}-\frac{(\wt v^{\mathrm{core}}_{\xi})^2}{(\wt v^{\mathrm{core}})^2}-\frac{\wt v_{\xi\xi}}{\wt v}
+\frac{\wt v_\xi^2}{\wt v^2}+W(\ln v_{-})_{\xi\xi}
+s(\ln v_{+})_{\xi\xi}+W_\xi\big[(\ln v_{-})_\xi-(\ln v_{+})_\xi\big]\\
&=\frac{\wt v^{\mathrm{core}}_{\xi\xi}\wt v^{\mathrm{per}}}
{\wt v^{\mathrm{core}}\wt v}+\left\{
\frac{\wt v_\xi^2}{\wt v^2}-\frac{(\wt v^{\mathrm{core}}_\xi)^2}{(\wt v^{\mathrm{core}})^2}
-W\frac{[(q_{-})_\xi]^2}{v_{-}^2}-s\frac{[(q_{+})_\xi]^2}{v_{+}^2}
\right\}+W(q_{-})_{\xi\xi}\left(\frac1{v_{-}}-\frac1{\wt v}\right)+s(q_{+})_{\xi\xi}\left(\frac1{v_{+}}-\frac1{\wt v}\right)\\
&\quad-\frac{2W_\xi((q_{-})_\xi-(q_{+})_\xi)+W_{\xi\xi}(q_{-}-q_{+})}{\wt v}+W_\xi\left(\frac{(q_{-})_\xi}{v_{-}}-\frac{(q_{+})_\xi}{v_{+}}\right)\\
&=:F_{31}^{\mathrm{env}}+F_{32}^{\mathrm{env}}+F_{33}^{\mathrm{env}}+F_{34}^{\mathrm{env}}+F_{35}^{\mathrm{env}}+F_{36}^{\mathrm{env}},
\end{aligned}
\]
where we used \(s_\xi=-W_\xi\), $\wt v_{\xi\xi}
=\wt v^{\mathrm{core}}_{\xi\xi}+ \wt v^{\mathrm{per}}_{\xi\xi}$, and
\[
(\wt v^{\mathrm{per}})_{\xi\xi}
=W(q_{-})_{\xi\xi}+s(q_{+})_{\xi\xi}+2W_\xi((q_{-})_\xi-(q_{+})_\xi)+W_{\xi\xi}(q_{-}-q_{+}).
\]
It is obvious to observe that
\[
|F_{31}^{\mathrm{env}}|+|F_{35}^{\mathrm{env}}|+|F_{36}^{\mathrm{env}}|\leq C\eps_{\mathrm{per}}e^{-\alpha t}(|\wt v^R_\xi|+|(\wt v^S)^{-\mathscr{X}}_\xi|+|W_\xi|+|W_{\xi\xi}|).\]

Now, we estimate $F_{32}^{\mathrm{env}}$. By a direct calculation, we obtain 
\[\frac{\wt v_\xi^2}{\wt v^2}
-\frac{(\wt{v}^{\mathrm{core}}_\xi)^2}{(\wt{v}^{\mathrm{core}})^2}=(\wt{v}^{\mathrm{core}}_\xi)^2\left(\frac1{\wt v^2}-\frac1{(\wt{v}^{\mathrm{core}})^2}\right)
+\frac{2(\wt{v}^{\mathrm{core}}_\xi)(\wt v^{\mathrm{per}}_\xi)}{\wt v^2}
+\frac{(\wt v^{\mathrm{per}}_\xi)^2}{\wt v^2}.
\]
In order to process the term $\di\frac{(\wt v^{\mathrm{per}}_\xi)^2}{\wt v^2}$, we first estimate that
\[\begin{aligned}
    \left|\frac{(\wt v^{\mathrm{per}})_\xi}{\wt v}
-W\frac{(q_{-})_\xi}{v_{-}}-s\frac{(q_{+})_\xi}{v_{+}}\right|&\leq |W(q_{-})_\xi|\left|\frac1{\wt v}-\frac1{v_{-}}\right|+|s(q_{+})_\xi|\left|\frac1{\wt v}-\frac1{v_{+}}\right|+\frac{|W_\xi||q_{-}-q_{+}|}{|\wt v|}\\
&\leq C\eps_{\mathrm{per}}e^{-\alpha t}(W|\wt v-v_{-}|+s|\wt v-v_{+}|+|W_\xi|)\\
&\leq C\eps_{\mathrm{per}}e^{-\alpha t}(W|\wt v^{\mathrm{core}}-\overline{v}_{-}|+s|\wt v^{\mathrm{core}}-\overline{v}_{+}|+|W_\xi|+\eps_{\mathrm{per}}Ws).
\end{aligned}\]
where we have used
\[(\wt v^{\mathrm{per}})_\xi=W(q_{-})_\xi+s(q_{+})_\xi+W_\xi(q_{-}-q_{+}),
\]
and
\[\wt v-v_{-}=\wt v^{\mathrm{core}}-\overline v_{-}+s(q_{+}-q_{-}),
\wt v-v_{+}=\wt v^{\mathrm{core}}-\overline v_{+}+W(q_{-}-q_{+}).\]
On the other hand, since \(|q_{\pm,\xi}|\le C\eps_{\mathrm{per}}e^{-\alpha t}\),we have
\[\left|\frac{(\wt v^{\mathrm{per}})_\xi}{\wt v}+W\frac{(q_{-})_\xi}{v_{-}}+s\frac{(q_{+})_\xi}{v_{+}}\right|\leq
\left|\frac{(\wt v^{\mathrm{per}})_\xi}{\wt v}\right|
+\left|W\frac{(q_{-})_\xi}{v_{-}}+s\frac{(q_{+})_\xi}{v_{+}}\right|\le C\eps_{\mathrm{per}}e^{-\alpha t}.
\]
Thus, we have
\[
\begin{aligned}
\left|\frac{(\wt v^{\mathrm{per}}_\xi)^2}{\wt v^2}
-\left(W\frac{(q_{-})_\xi}{v_{-}}+s\frac{(q_{+})_\xi}{v_{+}}
\right)^2\right|&=\left|\frac{(\wt v^{\mathrm{per}})_\xi}{\wt v}-W\frac{(q_{-})_\xi}{v_{-}}-s\frac{(q_{+})_\xi}{v_{+}}\right|\left|\frac{(\wt v^{\mathrm{per}})_\xi}{\wt v}+W\frac{(q_{-})_\xi}{v_{-}}+s\frac{(q_{+})_\xi}{v_{+}}\right|\\
&\le C\eps_{\mathrm{per}}^2e^{-\alpha t}\left(
|W_\xi|+W|\wt v^{\mathrm{core}}-\overline v_{-}|+s|\wt v^{\mathrm{core}}-\overline v_{+}|+\eps_{\mathrm{per}}Ws\right).
\end{aligned}
\]

Finally, $F_{32}^{\mathrm{env}}$ can be estimated as
\[\begin{aligned}
   | F_{32}^{\mathrm{env}}|&=\left|
\frac{\wt v_\xi^2}{\wt v^2}-\frac{(\wt v^{\mathrm{core}}_\xi)^2}{(\wt v^{\mathrm{core}})^2}
-W\frac{[(q_{-})_\xi]^2}{v_{-}^2}-s\frac{[(q_{+})_\xi]^2}{v_{+}^2}
\right|\\
&\leq \left|(\wt{v}^{\mathrm{core}}_\xi)^2\left(\frac1{\wt v^2}-\frac1{(\wt{v}^{\mathrm{core}})^2}\right)
+\frac{2(\wt{v}^{\mathrm{core}}_\xi)(\wt v^{\mathrm{per}}_\xi)}{\wt v^2}\right|+\left|
\frac{(\wt v^{\mathrm{per}}_\xi)^2}{\wt v^2}-W\frac{[(q_{-})_\xi]^2}{v_{-}^2}-s\frac{[(q_{+})_\xi]^2}{v_{+}^2}\right|\\
&\leq C\left(|\wt{v}^{\mathrm{core}}_\xi|^2|\wt v-\wt{v}^{\mathrm{core}}|+|\wt{v}^{\mathrm{core}}_\xi||\wt v^{\mathrm{per}}_\xi|\right)+\left|\frac{(\wt v^{\mathrm{per}}_\xi)^2}{\wt v^2}
-\left(W\frac{(q_{-})_\xi}{v_{-}}+s\frac{(q_{+})_\xi}{v_{+}}
\right)^2\right|\\
&\quad+\left|\left(W\frac{(q_{-})_\xi}{v_{-}}
+s\frac{(q_{+})_\xi}{v_{+}}\right)^2-W\frac{[(q_{-})_\xi]^2}{v_{-}^2}
-s\frac{[(q_{+})_\xi]^2}{v_{+}^2}\right|\\
&\leq C\left(|\wt{v}^{\mathrm{core}}_\xi|^2|\wt v-\wt{v}^{\mathrm{core}}|+|\wt{v}^{\mathrm{core}}_\xi||\wt v^{\mathrm{per}}_\xi|\right)+\left|\frac{(\wt v^{\mathrm{per}}_\xi)^2}{\wt v^2}
-\left(W\frac{(q_{-})_\xi}{v_{-}}+s\frac{(q_{+})_\xi}{v_{+}}
\right)^2\right|+Ws\left|\frac{(q_{-})_\xi}{v_{-}}-\frac{(q_{+})_\xi}{v_{+}}\right|^2\\
&\le C\eps_{\mathrm{per}}e^{-\alpha t}(|\wt{v}^{\mathrm{core}}_\xi|+|\wt{v}^{\mathrm{core}}_\xi|^2)+C\eps_{\mathrm{per}}^2e^{-\alpha t}\left(|W_\xi|+W|\wt{v}^{\mathrm{core}}-\overline v_-|+s|\wt{v}^{\mathrm{core}}-\overline v_+|+\eps_{\mathrm{per}}Ws\right).
\end{aligned}\]
where we have used the algebraic equality $(ax+by)^2-ax^2-by^2=-ab(x-y)^2$ if $a+b=1$.

Next, we will estimate $F_{33}^{\mathrm{env}}+F_{34}^{\mathrm{env}}$. By recalling \[\wt v-v_{-}=\wt v^{\mathrm{core}}-\overline v_{-}+s(q_{+}-q_{-}),
\wt v-v_{+}=\wt v^{\mathrm{core}}-\overline v_{+}+W(q_{-}-q_{+}),\]
we have
\[\begin{aligned}
    |F_{33}^{\mathrm{env}}+F_{34}^{\mathrm{env}}|&\leq\left|
W(q_{-})_{\xi\xi}\left(\frac1{v_{-}}-\frac1{\wt v}\right)\right|+\left|s(q_{+})_{\xi\xi}\left(\frac1{v_{+}}-\frac1{\wt v}\right)\right|\\
&\leq C\eps_{\mathrm{per}}e^{-\alpha t}(W|\wt v-v_{-}|+s|\wt v-v_{+}|)\\
&\leq  C\eps_{\mathrm{per}}e^{-\alpha t}(W|\wt v^{\mathrm{core}}-\overline{v}_{-}|+s|\wt v^{\mathrm{core}}-\overline{v}_{+}|+\eps_{\mathrm{per}}Ws).
\end{aligned}\]
Thus, the above estimates yields
\begin{equation}\label{eq:env-L^2}
    \|F_{3}^{\mathrm{env}}\|_{L^2(\bbr)} \leq C\sqrt{\eps_{\mathrm{per}}}e^{-\alpha t}\sqrt{1+t}.
\end{equation}

For the core part, the estimate is similar to \cite[((4.53))]{KVW2023}, as following
\begin{equation}\label{eq:ccomp-C}
\big|F_3^{\mathrm{core}}\big|
\le C\Big( |(\wt v^R)^{\mathscr{X}}_{\xi\xi}|+|(\wt v^R)^{\mathscr{X}}_{\xi}|^2
+( |\wt v^S_{\xi\xi}|+|\wt v^S_{\xi}|^2) |(\wt v^R)^{\mathscr{X}} -v_m| +|(\wt v^R)^{\mathscr{X}}_\xi | |\wt v^S_\xi | \Big).
\end{equation}
and, for the core-based quantity $F_2$ of \eqref{ff1f2},
\begin{equation}\label{pcomp}
\begin{aligned}
&\big| \big(p(\wt v^{\mathrm{core}})^{\mathscr{X}}-p((\wt v^R)^{\mathscr{X}})-p(\wt v^S)\big)_\xi \big|\\
&\le |p'(\wt v^{\mathrm{core}})^{\mathscr{X}}-p'((\wt v^R)^{\mathscr{X}})||(\wt v^R_\xi)^{\mathscr{X}}|
+|p'(\wt v^{\mathrm{core}})^{\mathscr{X}}-p'(\wt v^S)||\wt v^S_\xi|\\
&\le C\big( |(\wt v^R)^{\mathscr{X}}_\xi| |\wt v^S-v_m| +|\wt v^S_\xi|\, |(\wt v^R)^{\mathscr{X}} -v_m| \big),
\end{aligned}
\end{equation}
where we used $p(\wt v^{\mathrm{core}})^{\mathscr{X}}:=p\big((\wt v^{\mathrm{core}})^{\mathscr{X}}\big)$ and
$(\wt v^{\mathrm{core}})^{\mathscr{X}}-(\wt v^R)^{\mathscr{X}}=\wt v^S-v_m$,
$(\wt v^{\mathrm{core}})^{\mathscr{X}}-\wt v^S=(\wt v^R)^{\mathscr{X}}-v_m$.
Then, by \eqref{F3split}, \eqref{eq:ccomp-C}, \eqref{pcomp} and \eqref{eq:env-L^2},
\begin{align*}
\begin{aligned}
&|\mathcal{S}_1|+|\mathcal{S}_2| \\&\le C \int_\bbr |w| \big( |(\wt v^R)^{\mathscr{X}}_{\xi\xi}|+|(\wt v^R)^{\mathscr{X}}_{\xi}|^2 \big) d\xi \\
&\quad + C \int_\bbr (|w| + |h-\wt h^{\mathscr{X}}| ) \big( |\wt v^S_\xi| |(\wt v^R)^{\mathscr{X}} -v_m| +|(\wt v^R)^{\mathscr{X}}_\xi| |\wt v^S-v_m|+|(\wt v^R)^{\mathscr{X}}_\xi | |\wt v^S_\xi | \big) d\xi \\
&\quad +\underbrace{C\|w\|_{L^2(\bbr)}\|F_3^{\mathrm{env}}\|_{L^2(\bbr)}}_{=:J_3}
 =: J_1 + J_2 + J_3.
\end{aligned}
\end{align*}
The envelope term $J_3$ is estimated by \eqref{apri-ass} and \eqref{eq:env-L^2}:
\[
J_3\le C\eps_1\|F_3^{\mathrm{env}}\|_{L^2(\bbr)}\le C\eps_1\sqrt{\eps_{\mathrm{per}}}e^{-\alpha t}\sqrt{1+t},
\]

The terms $J_1,J_2$ can be treated similarly as in \cite[Lemma 4.1]{KVW2023}. We use the interpolation inequality and \eqref{apri-ass} with Young's inequality to obtain 
\begin{align}
\begin{aligned}\label{j1c}
J_1 &\le C \|w\|_{L^\infty(\bbr)} \|(\wt v^R)^{\mathscr{X}}_{\xi\xi}\|_{L^1(\bbr)} + C \|w\|_{L^2(\bbr)} \|(\wt v^R)^{\mathscr{X}}_{\xi}\|_{L^4(\bbr)}^2 \\
&\le  C\|w\|_{L^2(\bbr)}^{\frac12}\|w_\xi\|_{L^2(\bbr)}^{\frac12}  \|(\wt v^R)^{\mathscr{X}}_{\xi\xi}\|_{L^1(\bbr)} + C \|w\|_{L^2(\bbr)} \|(\wt v^R)^{\mathscr{X}}_{\xi}\|_{L^4(\bbr)}^2 \\
&\le  C\sqrt{\eps_1} \sqrt[4]{\mathcal{D}} \|(\wt v^R)^{\mathscr{X}}_{\xi\xi}\|_{L^1(\bbr)} + C\eps_1 \|(\wt v^R)^{\mathscr{X}}_{\xi}\|_{L^4(\bbr)}^2 \\
&\le \frac{1}{40} \mathcal{D} + C\eps_1^{2/3} \|(\wt v^R)^{\mathscr{X}}_{\xi\xi}\|_{L^1(\bbr)}^{4/3}+ C\eps_1 \|(\wt v^R)^{\mathscr{X}}_{\xi}\|_{L^4(\bbr)}^2.
\end{aligned}
\end{align}
For $J_2$, using \eqref{pressure2}, \eqref{eq:hhe} and \eqref{apri-ass},
\[
\|w\|_{L^2(\bbr)}+\|h-\wt h^{\mathscr{X}}\|_{L^2(\bbr)}\le C (\varepsilon_1+\sqrt{\deltar}).
\]
Thus, 
\[
J_2 \le C(\eps_1 +\sqrt{\deltar})\big\| |\wt v^S_\xi| |(\wt v^R)^{\mathscr{X}} -v_m|+|(\wt v^R)^{\mathscr{X}}_\xi| |\wt v^S-v_m| +|(\wt v^R)^{\mathscr{X}}_\xi | |\wt v^S_\xi | \big\|_{L^2(\bbr)}.
\]

\noindent$\bullet$ {\bf Estimate on the periodic residual $\mathcal{R}^{\mathrm{per}}$ :}
By \eqref{eq:RperX}, the four terms of $\mathcal{R}^{\mathrm{per}}(U^{\mathscr{X}})$ are estimated as follows.
Using \eqref{apri-ass}, \eqref{smpressure}, \eqref{eq:hhe},
Lemma \ref{lem:esti-ansatz} and Lemma \ref{lem:res-est}, we have
\begin{equation}\label{rper-est}
\begin{aligned}
\Big|\int_\bbr a\big(p(v)-p(\wt v^{\mathscr{X}})\big)R_1^{\mathscr{X}}d\xi\Big|
&\le C\|w\|_{L^2(\bbr)}\|R_1\|_{L^2(\bbr)}
\le C\eps_1\eps_{\mathrm{per}}e^{-\alpha t},\\[1mm]
\Big|\int_\bbr a\,p(v|\wt v^{\mathscr{X}})R_1^{\mathscr{X}}d\xi\Big|
&\le C\|R_1\|_{L^2(\bbr)}\|p(v|\wt v^{\mathscr{X}})\|_{L^2(\bbr)}
\le C\eps_1^2\eps_{\mathrm{per}}e^{-\alpha t},\\[1mm]
\Big|\int_\bbr a\big(h-\wt h^{\mathscr{X}}\big)R_3^{\mathscr{X}}d\xi\Big|
&\le C\|h-\wt h^{\mathscr{X}}\|_{L^2(\bbr)}\|R_3\|_{L^2(\bbr)}\le C(\eps_1+\sqrt{\deltar})\sqrt{\eps_{\mathrm{per}}}e^{-\alpha t}\sqrt {1+t},\\[1mm]
\Big|\int_\bbr a\,(\wt{u}^{\mathrm{per}})^{\mathscr{X}}_\xi\,p(v|\wt v^{\mathscr{X}})d\xi\Big|
&\le C\|(\wt{u}^{\mathrm{per}})_\xi\|_{L^\infty(\bbr)}\|p(v|\wt v^{\mathscr{X}})\|_{L^1(\bbr)}
\le C\eps_1^2\eps_{\mathrm{per}}e^{-\alpha t}.
\end{aligned}
\end{equation}
Consequently, we have
\[\big|\mathcal{R}^{\mathrm{per}}(U^{\mathscr{X}})\big|+J_3
\le C(\eps_1+\sqrt{\deltar})\sqrt{\eps_{\mathrm{per}}}e^{-\alpha t}\sqrt{1+t}.\]
Thus, it yields
\[\int_0^t\big(\big|\mathcal{R}^{\mathrm{per}}(U^{\mathscr{X}})\big|+J_3\big)ds
\le C\sqrt{\eps_{\mathrm{per}}}\leq C\sqrt{\deltar}.\]

\noindent$\bullet$ {\bf Conclusion :} From the above estimates, we have
\begin{align*}
\begin{aligned}
\frac{d}{d\tau}\int_{\bbr} a \eta\big(U|\wt U^{\mathscr{X}} \big) d\xi 
&\le -\frac{\delta_S}{4M} |\dot{\mathscr{X}}|^2  -\frac12 \mathcal{G}_1 -\frac{C_1}{2} \mathcal{G}^S - \frac{1}{8}\mathcal{D} \\
&\quad +C\eps_1 \deltas^{4/3} \deltar^{4/3} e^{-C\deltas \tau}+C\eps_{\mathrm{per}}\deltas\eps_1^2 e^{-\alpha \tau} + C\eps_1^{2/3} \|(\wt v^R)^{\mathscr{X}}_{\xi\xi}\|_{L^1(\bbr)}^{4/3}+ C\eps_1 \|(\wt v^R)^{\mathscr{X}}_{\xi}\|_{L^4(\bbr)}^2  \\
&\quad +C(\eps_1+\delta_R) \big\| |\wt v^S_\xi| |(\wt v^R)^{\mathscr{X}} -v_m| +|(\wt v^R)^{\mathscr{X}}_\xi| |\wt v^S-v_m|+|(\wt v^R)^{\mathscr{X}}_\xi | |\wt v^S_\xi | \big\|_{L^2(\bbr)}\\
&\quad +C(\eps_1+\sqrt{\deltar})\sqrt{\eps_{\mathrm{per}}}e^{-\alpha \tau}\sqrt{1+\tau}.
\end{aligned}
\end{align*}
Integrating the above inequality over $[0,t]$ for any $t\le T$, we have
\begin{align*}
\begin{aligned}
&\sup_{t\in[0,T]}\int_{\bbr}  \eta\big(U|\wt U^{\mathscr{X}} \big) d\xi +\deltas\int_0^t|\dot{\mathscr{X}}|^2 ds +\int_0^t (\mathcal{G}_1+\mathcal{G}^S + \mathcal{D} ) ds\\
&\le C\int_{\bbr} \eta\big(U_0|\wt U(0,\xi) \big) d\xi  + C\eps_1 \deltar^{4/3} +C\eps_{\mathrm{per}}\deltas\eps_1^2+ C\eps_1^{2/3} \int_0^t \|(\wt v^R)^{\mathscr{X}}_{\xi\xi}\|_{L^1(\bbr)}^{4/3}ds+C\eps_1\int_0^t \|(\wt v^R)^{\mathscr{X}}_{\xi}\|_{L^4(\bbr)}^2 ds\\
&\quad +C (\eps_1+\delta_R) \int_0^t \big\| |\wt v^S_\xi| |(\wt v^R)^{\mathscr{X}} -v_m| +|(\wt v^R)^{\mathscr{X}}_\xi| |\wt v^S-v_m|+|(\wt v^R)^{\mathscr{X}}_\xi | |\wt v^S_\xi | \big\|_{L^2(\bbr)} ds\\
&\quad+C(\eps_1+\sqrt{\deltar})\sqrt{\eps_{\mathrm{per}}}\int_0^t e^{-\alpha s}\sqrt{1+s}\ ds.
\end{aligned} 
\end{align*}
Notice that by Lemma \ref{lem:ARW},
\[
\|(\wt v^R)_{\xi\xi}\|_{L^1(\bbr)} \le \left\{ \begin{array}{ll}
      \deltar&\quad\mbox{if } 1+t \le \deltar^{-1}\\[1mm]
      \di\frac{1}{1+t} &\quad\mbox{if }  1+t \ge \deltar^{-1} , \\
        \end{array} \right.
\]
and
\[
\|(\wt v^R)_{\xi}\|_{L^4(\bbr)} \le \left\{ \begin{array}{ll}
      \deltar&\quad\mbox{if } 1+t \le \deltar^{-1}\\[1mm]
      \di \deltar^{1/4}\frac{1}{(1+t)^{\frac34}} &\quad\mbox{if }  1+t \ge \deltar^{-1} , \\
        \end{array} \right.
\]
Thus,
\begin{equation}\label{v21}
\int_0^\infty \|(\wt v^R)^{\mathscr{X}}_{\xi\xi}\|_{L^1(\bbr)}^{4/3}ds \le C\deltar^{1/3} ,\qquad \int_0^\infty \|(\wt v^R)^{\mathscr{X}}_{\xi}\|_{L^4(\bbr)}^2 ds \le C\deltar.
\end{equation}
In addition, since it follows from Lemma \ref{interaction} that
\begin{equation}\label{v20}
\big\| |\wt v^S_\xi| |(\wt v^R)^{\mathscr{X}} -v_m| +|(\wt v^R)^{\mathscr{X}}_\xi| |\wt v^S-v_m|+|(\wt v^R)^{\mathscr{X}}_\xi | |\wt v^S_\xi | \big\|_{L^2(\bbr)} \le C\deltar\deltas e^{-C\deltas t},
\end{equation}
and so,
\begin{equation}\label{v22}
 \int_0^\infty \big\| |\wt v^S_\xi| |(\wt v^R)^{\mathscr{X}} -v_m| +|(\wt v^R)^{\mathscr{X}}_\xi| |\wt v^S-v_m|+|(\wt v^R)^{\mathscr{X}}_\xi ||\wt v^S_\xi |\big\|_{L^2(\bbr)} ds \le C\deltar,
\end{equation}
we have
\begin{align*}
\begin{aligned}
&\sup_{t\in[0,T]}\int_{\bbr}  \eta\big(U|\wt U^{\mathscr{X}} \big) d\xi +\deltas\int_0^t|\dot{\mathscr{X}}|^2 ds +\int_0^t (\mathcal{G}_1+G^S + \mathcal{D} ) ds\\
&\quad\le C\int_{\bbr} \eta\big(U_0|\wt U(0,\xi) \big) d\xi  + C \deltar^{1/3}.
\end{aligned} 
\end{align*}
This implies the desired estimate \eqref{esthv} together with the new notations \eqref{good1}, where note that
\[
G_1(U)=\mathcal{G}_1(U),\quad G^S(U)=\mathcal{G}^S(U),\quad D(U)= \mathcal{D}(U),\quad\deltar^{\frac12}\ll\deltar^{\frac13}.
\]
\end{proof}
\end{proposition}

\section{Proof of Proposition \ref{prop2}}\label{sec-vu}
\setcounter{equation}{0}

In this section, we use the original system \eqref{NS-1} to estimate $\|u-\tilde u\|_{L^\infty(0,T;H^1(\bbr))}$, and then we complete the proof of Proposition \ref{prop2}.

\subsection{Estimates for $\|u-\tilde u\|_{L^2(\bbr)}$}

We first present the zeroth-order energy estimates for the system \eqref{NS-1}.

\begin{lemma}\label{lem-vu0}
Under the hypotheses of Proposition \ref{prop2}, there exists $C>0$ (independent of $\delta_0, \eps_1, T$) such that for all $ t\in (0,T]$,
\begin{align}
\begin{aligned}\label{estu0}
&\|v-\wt v\|_{H^1(\bbr)}^2 +\|u-\wt u\|_{L^2(\bbr)}^2 +\deltas\int_0^t|\dot{\mathscr{X}}|^2 ds \\
&\qquad+\int_0^t \left( G^S(U) + G^R(U) + D(U) + D_1(U) \right) ds\\
&\quad\le C\left( \|v_0-\wt v(0,\cdot)\|_{H^1(\bbr)}^2 +\|u_0 -\wt u(0,\cdot)\|_{L^2(\bbr)}^2 \right) + C\deltar^{1/3}  ,
\end{aligned}
\end{align}
where $G^S, D$ are as in \eqref{good1}, and 
\begin{align}
\begin{aligned}\label{good2}
& G^R(U):= \int_\bbr  \wt u^R_\xi p(v|\wt v) d\xi, \\
&D_1(U):=  \int_\bbr \big|(u-\wt u)_\xi \big|^2  d\xi.
\end{aligned}
\end{align}
\end{lemma}

\begin{proof}
First of all, as in Section \ref{ssec:ent}, we first rewrite \eqref{NS-1} into the form: 
\begin{equation}\label{system-u}
\partial_\tau U +\partial_\xi A(U)= \partial_\xi\Big(M(U) \partial_\xi\nabla\eta(U) \Big),
\end{equation}
where 
\[
U:={v \choose u},\quad A(U):={-\s v -u \choose -\s u+p(v)},\quad M(U):={0 \quad 0 \choose 0\quad \frac{1}{v}},
\]
and note that by the entropy $\eta(U):=\frac{u^2}{2}+Q(v)$ of \eqref{NS-1},
\[
\nabla\eta(U)={-p(v)\choose u}.
\]
By the above representation, the system \eqref{eq:sws-u} can be written as
\begin{equation}\label{tilueq2}
\partial_\tau \wt U  +\partial_\xi A(\wt U)= \partial_\xi\Big(M(\wt U) \partial_\xi\nabla\eta(\wt U) \Big) -\dot{\mathscr{X}} \partial_\xi \big((\wt U^S)^{-\mathscr{X}} \big)+ \bmat{R_1}\\ {F_1+F_2+R_2}\emat ,
\end{equation}
where $F_1, F_2$ are as in \eqref{ff1f2} and $R_1, R_2$ are as in \eqref{residual}.\\

Then, applying the equality \eqref{genrhs} with $a\equiv1$ to the system \eqref{system-u}, we have
\[
\frac{d}{d\tau}\int_{\bbr} \eta\big(U(\tau,\xi)|\wt U(\tau,\xi) \big) d\xi  =\dot{\mathscr{X}} \mathcal{Z}(U)  +\sum_{i=1}^6 \mathcal{I}_i(U),
\]
\begin{align*}
& \mathcal{Z} (U) := \int_\bbr  \nabla^2\eta(\wt U) (\wt U^S)_\xi^{-\mathscr{X}}  (U-\wt U) d\xi,\\
&\mathcal{I}_1(U):=-\int_\bbr  \partial_\xi G(U;\wt U) d\xi,\\
&\mathcal{I}_2(U):=- \int_\bbr \partial_\xi \nabla\eta(\wt U) A(U|\wt U) d\xi,\\
&\mathcal{I}_3(U):=\int_\bbr \Big( \nabla\eta(U)-\nabla\eta(\wt U)\Big) \partial_\xi \Big(M(U) \partial_\xi \big(\nabla\eta(U)-\nabla\eta(\wt U)\big) \Big)  d\xi, \\
&\mathcal{I}_4(U):=\int_\bbr  \Big( \nabla\eta(U)-\nabla\eta(\wt U)\Big) \partial_\xi \Big(\big(M(U)-M(\wt U)\big) \partial_\xi \nabla\eta(\wt U) \Big)  d\xi, \\
&\mathcal{I}_5(U):=\int_\bbr (\nabla\eta)(U|\wt U)\partial_\xi \Big(M(\wt U) \partial_\xi \nabla\eta(\wt U) \Big)  d\xi,\\
&\mathcal{I}_6(U):=-\int_\bbr \nabla^2\eta(\wt U) (U-\wt U)   \bmat{0}\\ {F_1+F_2}\emat   d\xi\\
&\mathcal{I}_6^{\mathrm{per}}(U):=-\int_\bbr \nabla^2\eta(\wt U) (U-\wt U)   \bmat{R_1}\\ {R_2}\emat   d\xi.
\end{align*}
It follows from the above system that
\begin{align*}
&\mathcal{Z} =-\int_{\bbr} p^\prime(\wt v) ({\wt v}^S_\xi)^{-\mathscr{X}}  (v-\wt v) d\xi + \int_{\bbr}  ({\wt u}^S_\xi)^{-\mathscr{X}}  (u-\wt u) d\xi=:\mathcal{Z}_1+\mathcal{Z}_2,\\
&\mathcal{I}_1= -\int_\bbr  \partial_\xi \big((p(v)-p(\wt v)) (u-\wt u)-\s \eta(U|\wt U) \big) d\xi =0,\\
&\mathcal{I}_2=- \int_\bbr \wt u_\xi p(v|\wt v) d\xi =- \underbrace{\int_\bbr  \wt u^R_\xi p(v|\wt v) d\xi}_{=:G^R} \underbrace{- \int_\bbr  ({\wt u}^S_\xi)^{-\mathscr{X}} p(v|\wt v) d\xi}_{=:\mathcal{I}_{21}}\underbrace{- \int_\bbr  \wt u^{\mathrm{per}}_\xi p(v|\wt v) d\xi}_{=:\mathcal{I}_{22}} ,\\
&\mathcal{I}_3=\int_\bbr (u-\wt u)  \Big( \frac{1}{v} (u-\wt u)_\xi \Big)_\xi  d\xi = - \underbrace{ \int_\bbr \frac{1}{v} \big|(u-\wt u)_\xi \big|^2  d\xi}_{=: \mb D_1}, \\
&\mathcal{I}_4=\int_\bbr (u-\wt u)  \left(\left( \frac{1}{v}-\frac{1}{\wt v}\right) \wt u_\xi \right)_\xi  d\xi,\\
&\mathcal{I}_6=-\int_\bbr (u-\wt u)  \left(\left(\frac{ ({\wt u}^S_\xi)^{-\mathscr{X}} }{ ({\wt v}^S)^{-\mathscr{X}}} - \frac{ \wt{u}^{\mathrm{core}}_\xi }{\wt{v}^{\mathrm{core}}}  \right)_\xi +\big(p(\wt{v}^{\mathrm{core}})-p(\wt v^R)-p((\wt v^S)^{-\mathscr{X}})\big)_\xi \right)  d\xi\\
&\mathcal{I}_6^{\mathrm{per}}:=\int_\bbr p'(\wt v)(v-\wt v)R_1-(u-\wt u)R_2  d\xi.
\end{align*}
In addition, since $\di (\nabla\eta)(U|\wt U)={-p(v|\wt v) \choose 0}$, we have $\mathcal{I}_5=0$. Since \eqref{rel_p} and \eqref{p-est1} yields
\[
|\mathcal{Z}_1| \le \sqrt{ \int_{\bbr}|({\wt v}^S_\xi)^{-\mathscr{X}}| d\xi} \sqrt{\int_{\bbr} |({\wt v}^S_\xi)^{-\mathscr{X}}| |v-\wt v|^2 d\xi } \le \sqrt{\deltas} \sqrt{G^S},
\]
we have
\[
|\dot{\mathscr{X}}| |\mathcal{Z}_1 | \le \frac{\deltas}{4} |\dot{\mathscr{X}}|^2 + C G^S.
\]

To control $\mathcal{Z}_2$, we will use the follows estimate: as done in \eqref{newph},
\begin{align*}
    |u-\wt u| &\le |h-\wt h| +C(|(v-\wt v)_\xi| +|\wt v_\xi||v-\wt v|+|(\wt v_\xi^S)^{-\mathscr{X}}||\wt v^R-v_m|+|\wt v^R_\xi|)\\
    &\quad+C\eps_{\mathrm{per}}e^{-\alpha t}\left(
|\wt v^{\mathrm{core}}_\xi|+|W_\xi|+W|\wt v^{\mathrm{core}}-\overline v_-|
+s|\wt v^{\mathrm{core}}-\overline v_+|+\eps_{\mathrm{per}}Ws
\right).
\end{align*}
In addition, using the fact that 
\[
(p(v)-p(\wt v))_\xi = p'(v)(v-\wt v)_\xi + \wt v_\xi (p'(v)-p'(\wt v)),
\]
and so,
\[
|(v-\wt v)_\xi | \le C |(p(v)-p(\wt v))_\xi | +C|\wt v_\xi| |v-\wt v|,
\]
we have
\begin{align*}
|\mathcal{Z}_2| &\le C \int_{\bbr}  |({\wt v}^S_\xi)^{-\mathscr{X}}| \Big(\Big| h-\wt h-\frac{p(v)-p(\wt v)}{\sigma}\Big|+ |p(v)-p(\wt v)|\\
&\quad+ |(p(v)-p(\wt v))_\xi| +|\wt v_\xi||v-\wt v|+|(\wt v_\xi^S)^{-\mathscr{X}}||\wt v^R-v_m|+|\wt v^R_\xi|\Big) d\xi\\
&\quad+C\eps_{\mathrm{per}}e^{-\alpha t}\int_{\bbr}|({\wt v}^S_\xi)^{-\mathscr{X}}|\left(
|\wt v^{\mathrm{core}}_\xi|+|W_\xi|+W|\wt v^{\mathrm{core}}-\overline v_-|
+s|\wt v^{\mathrm{core}}-\overline v_+|+\eps_{\mathrm{per}}Ws
\right)d\xi.
\end{align*} 
Then, using Lemma \ref{interaction} to have
\begin{align*}
|\mathcal{Z}_2| &\le C \int_{\bbr} |({\wt v}^S_\xi)^{-\mathscr{X}}| \Big(\Big| h-\wt h-\frac{p(v)-p(\wt v)}{\sigma}\Big|+ |p(v)-p(\wt v)|\\
&\quad+ |(p(v)-p(\wt v))_\xi| +|\wt v_\xi||v-\wt v|+|(\wt v_\xi^S)^{-\mathscr{X}}||\wt v^R-v_m|+|\wt v^R_\xi|\Big) d\xi \\
&\quad+C\eps_{\mathrm{per}}e^{-\alpha t}\int_{\bbr}|({\wt v}^S_\xi)^{-\mathscr{X}}|\left(
|\wt v^{\mathrm{core}}_\xi|+|W_\xi|+W|\wt v^{\mathrm{core}}-\overline v_-|
+s|\wt v^{\mathrm{core}}-\overline v_+|+\eps_{\mathrm{per}}Ws
\right)d\xi\\
&\le C\left[\frac{\deltas}{\sqrt\lambda} \sqrt{ G_1}+ \sqrt{\deltas} \sqrt{ G^S}+\deltas\sqrt{ D}+\delta_S\delta_R e^{-C\delta_S t}+\eps_{\mathrm{per}}e^{-\alpha t}(1+t)\right].
\end{align*} 
Thus, by applying $\eps_{\mathrm{per}}\leq\min\{\deltas,\deltar\}$, we have
\[
|\dot{\mathscr{X}}| |\mathcal{Z}_2 | \le \frac{\deltas}{4} |\dot{\mathscr{X}}|^2 + C\frac{\deltas}{\lambda}  G_1 + C G^S + C\deltas D+C \delta_S\delta_R^2 e^{-C\delta_S t}+C\eps_{\mathrm{per}}e^{-2\alpha t}(1+t)^2.
\]

For $\mathcal{I}_2$, note first that $G^R\ge 0$ by $ \wt u^R_\xi >0$. 
Using Lemma \ref{lem-useful},
\[\mathcal{I}_{2}\leq -G^R+|\mathcal{I}_{21}|+|\mathcal{I}_{22}|\le -G^R+C G^S+C\eps_{\mathrm{per}}\eps_1^2e^{-\alpha t}.
\]
We will use the good terms $G^R$ and $\mb D_1$ to control $\mathcal{I}_4, \mathcal{I}_6$. Using $\di |\wt u^R_\xi|\le C\deltar,  |({\wt u}^S_\xi)^{-\mathscr{X}} |\le \deltas$ and Young's inequality, we have
\[
|\mathcal{I}_4|\le \int_\bbr |(u-\wt u)_\xi| \left|v-\wt v\right| \big(  |\wt u^R_\xi| + |({\wt u}^S_\xi)^{-\mathscr{X}} | \big)  d\xi \le \frac{1}{4} \mb D_1 + C\deltar G^R + C\deltas G^S.
\]

For $\mathcal{I}_6$, we take the same estimate as its counterpart in \cite[Lemma 5.1]{KVW2023} to obtain
\[\begin{aligned}
\mathcal{I}_6 &\le \frac{1}{4} \mb D_1 + C\eps_1^{2/3} \|\wt u^R_{\xi\xi}\|_{L^1(\bbr)}^{4/3}+ C\eps_1 \|(\wt u^R)_{\xi}\|_{L^4(\bbr)}^2\\
&\quad+ C\eps_1 \big\| |(\wt v^S)^{-\mathscr{X}}_{\xi}| |\wt v^R-v_m| +|\wt v^R_\xi| |(\wt v^S)^{-\mathscr{X}}-v_m|+ |\wt v^R_\xi | |(\wt v^S)^{-\mathscr{X}}_\xi |  \big\|_{L^2(\bbr)}
\end{aligned}\]

For $\mathcal{I}_6^{\mathrm{per}}$, we use Lemma \ref{lem:res-est} to obtain
\[|\mathcal{I}_6^{\mathrm{per}}|\leq \|R_1\|_{L^2(\bbr)}\|v-\wt v\|_{L^2(\bbr)}+\|R_2\|_{L^2(\bbr)}\|u-\wt u\|_{L^2(\bbr)}\leq C \eps_1\sqrt{\eps_{\mathrm{per}}}e^{-\alpha t}.\]
Therefore, from the above estimates, we find that for some constant $c_1>0$,
\begin{align*}
&\frac{d}{d\tau}\int_{\bbr} \eta\big(U(\tau,\xi)|\wt U(\tau,\xi) \big) d\xi  + \frac{1}{2} G^R + \frac{1}{2} \mb D_1\\
&\quad\le \frac{\deltas}{2} |\dot{\mathscr{X}}|^2 +C\frac{\deltas}{\lambda}  G_1 + c_1  G^S + C\deltas D + C\eps_1^{2/3} \|(\wt v^R)_{\xi\xi}\|_{L^1(\bbr)}^{4/3}+ C\eps_1 \|(\wt v^R)_{\xi}\|_{L^4(\bbr)}^2\\
&\qquad  +C\eps_1\big\| |(\wt v^S)^{-\mathscr{X}}_{\xi}| |\wt v^R-v_m| +|\wt v^R_\xi| |(\wt v^S)^{-\mathscr{X}}-v_m|+ |\wt v^R_\xi | |(\wt v^S)^{-\mathscr{X}}_\xi |  \big\|_{L^2(\bbr)}
\\
&\qquad  +C \delta_S\delta_R^2 e^{-C\delta_S \tau}+C\eps_{\mathrm{per}}e^{-2\alpha \tau}(1+\tau)^2+ C \eps_1\eps_{\mathrm{per}}e^{-\alpha \tau}.
\end{align*}
Integrating the above inequality over $[0,t]$ for any $t\le T$, and using \eqref{v21}-\eqref{v22}, we have
\begin{align}
\begin{aligned}\label{f00}
&\int_{\bbr} \left(\frac{|u-\wt u|^2}{2} +Q(v|\wt v)\right) d\xi +\frac{1}{2} \int_0^t \left( G^R(U)+\mb D_1(U) \right) ds\\
&\quad\le \int_{\bbr} \left(\frac{|u_0-\wt u(0,\xi)|^2}{2} +Q(v_0|\wt v(0,\xi))\right)  d\xi    \\
& \quad\quad + \int_0^t \left( \frac{\deltas}{2} |\dot{\mathscr{X}}|^2+C\frac{\deltas}{\lambda}  G_1 + c_1  G^S + C\deltas D \right) ds + C \deltar^{1/3} .
\end{aligned}
\end{align}
Therefore, multiplying \eqref{f00} by the constant $\di \frac{1}{2\max\{1,c_1\}}$, and then adding the result to \eqref{esthv}, together with the smallness of $\deltas/\lambda, \deltas, \eps_1$, we have
\begin{equation}\label{5e}
    \begin{aligned}
&\|v-\wt v\|_{L^2(\bbr)}^2+ \|h-\wt h\|_{L^2(\bbr)}^2 +\|u-\wt u\|_{L^2(\bbr)}^2 +\deltas\int_0^t|\dot{\mathscr{X}}|^2 ds \\
&+\int_0^t \left( G^R+ G^S+ D+\mb D_1\right) ds\\
&\le C\big(\|v_0-\wt v(0,\cdot)\|_{L^2(\bbr)}^2+ \|(h-\wt h)(0,\cdot)\|_{L^2(\bbr)}^2 +\|u_0-\wt u(0,\cdot)\|_{L^2(\bbr)}^2 \big)  + C\deltar^{1/3},
\end{aligned}
\end{equation}
where we have used that (by Lemma \ref{lem-useful} and \eqref{smpressure})
\[
C^{-1}\big|v-\wt v \big|^2 \le Q(v|\wt v) \le C \big|v-\wt v \big|^2.
\]

Finally, to complete the proof, we will show that
\begin{equation}\label{5ee}
\|(v-\wt v)_\xi\|_{L^2(\bbr)}\leq C\left(\|h-\wt h\|_{L^2(\bbr)} +\|u-\wt u\|_{L^2(\bbr)}+\|v-\wt v\|_{L^2(\bbr)}+ \sqrt{\deltar}\right),
\end{equation}
and 
\begin{equation}\label{5eee}
 \|(h-\wt h)(0,\cdot)\|_{L^2(\bbr)} \le  C\left( \|v_0-\wt v(0,\cdot)\|_{H^1(\bbr)} +\|u_0-\wt u(0,\cdot)\|_{L^2(\bbr)}+\sqrt{\deltar} \right).
\end{equation}
Using the definition of $h$ in \eqref{h} and $\wt h$ in \eqref{eq:ansatz-h}, we observe that
\[
\begin{aligned}
(v-\wt v)_\xi&=v\big[(\ln v)_\xi-(\ln\wt v)_\xi\big]+(v-\wt v)(\ln\wt v)_\xi\\
&=v\big[u-\wt u-(h-\wt h)\big]-v\Big[
(\ln\wt v)_\xi
-(\ln\wt v^S)_\xi^{-\mathscr{X}}
-W(\ln v_-)_\xi-s(\ln v_+)_\xi\Big]+(v-\wt v)(\ln\wt v)_\xi,
\end{aligned}
\]
and
\[
\begin{aligned}
&(\ln\wt v)_\xi
-(\ln\wt v^S)_\xi^{-\mathscr{X}}
-W(\ln v_-)_\xi-s(\ln v_+)_\xi\\
=&(\ln\wt v)_\xi-(\ln \wt v^{\mathrm{core}})_\xi
-W(\ln v_{-})_\xi-s(\ln v_{+})_\xi+(\ln \wt v^{\mathrm{core}})_\xi-(\ln\wt v^S)_\xi^{-\mathscr{X}}\\
=&-\frac{\wt v^{\mathrm{core}}_\xi\wt v^{\mathrm{per}}}{\wt v\wt v^{\mathrm{core}}}
+\frac{W_\xi(q_{-}-q_+)}{\wt v}+W(q_{-})_\xi\left(\frac1{\wt v}-\frac1{v_-}\right)+s(q_+)_\xi\left(\frac1{\wt v}-\frac1{v_+}\right)+\frac{\wt v^R_\xi}{\wt v^{\mathrm{core}}}
+\frac{(\wt v^S)^{-\mathscr{X}}_\xi
(v_m-\wt v^R)}
{\wt v^{\mathrm{core}}(\wt v^S)^{-\mathscr{X}}},
 \end{aligned}\]
which yields
\begin{align*}
\|(v-\wt v)_\xi\|_{L^2(\bbr)}&\leq\|h-\wt h\|_{L^2(\bbr)}+\|u-\wt u\|_{L^2(\bbr)}+\|v-\wt v\|_{L^2(\bbr)}\\
&\quad+C\eps_{\mathrm{per}}e^{-\alpha t}(\|\wt v^{\mathrm{core}}_\xi\|_{L^2(\bbr)}+\|W_\xi\|_{L^2(\bbr)})\\
&\quad+C\eps_{\mathrm{per}}e^{-\alpha t}(\|W(\wt v^{\mathrm{core}}-\overline v_{-})\|_{L^2(\bbr)}+\|s(\wt v^{\mathrm{core}}-\overline v_{+})\|_{L^2(\bbr)}+\|Ws\|_{L^2(\bbr)})\\
&\quad+\|\wt v^R_\xi\|_{L^2(\bbr)}+\|(\wt v^S)^{-\mathscr{X}}_\xi(v_m-\wt v^R)\||_{L^2(\bbr)}\\
& \leq\|h-\wt h\|_{L^2(\bbr)}+\|u-\wt u\|_{L^2(\bbr)}+\|v-\wt v\|_{L^2(\bbr)}+\deltar+C\sqrt{\eps_{\mathrm{per}}}e^{-\alpha t}\sqrt{1+t}\\
& \leq\|h-\wt h\|_{L^2(\bbr)}+\|u-\wt u\|_{L^2(\bbr)}+\|v-\wt v\|_{L^2(\bbr)}+\sqrt{\deltar}.
\end{align*}
As in \eqref{newph}, we have
\begin{align*}
     \|(h-\wt h)(0,\cdot)\|_{L^2(\bbr)} \le &C\left( \|v_0-\wt v(0,\cdot)\|_{H^1(\bbr)}+\|u_0-\wt u(0,\cdot)\|_{L^2(\bbr)}+\deltar\right)+C\sqrt{\eps_{\mathrm{per}}}e^{-\alpha t}\sqrt{1+t}\\
     &\le  C\left( \|v_0-\wt v(0,\cdot)\|_{H^1(\bbr)}+\|u_0-\wt u(0,\cdot)\|_{L^2(\bbr)}+\sqrt{\deltar}\right).
\end{align*}
Hence, by note that
\[\mb D_1\sim D_1,\]
the combination of \eqref{5e},\eqref{5ee} and \eqref{5eee} implies the desired estimate.
\end{proof}

\subsection{Estimates for $\|\partial_\xi (u-\tilde u)\|_{L^2(\bbr)}$}
We here complete the proof of Proposition \ref{prop2}, by using the following lemma together with the following two estimates (by using Lemma \ref{lem-useful}) :
\begin{align*}
\begin{aligned}
&\mb{G}^S(U)=\int_\bbr |(\wt v^S)_\xi^{-\mathscr{X}} | |v-\wt v|^2 d\xi \le C G^S(U),\\
& \mb{G}^R(U)=\int_\bbr  | \wt u^R_\xi| \big|v-\wt v \big|^2 d\xi \le C G^R(U).
\end{aligned}
\end{align*}

\begin{lemma}\label{lem-u1}
Under the hypotheses of Proposition \ref{prop2}, there exist $C_1, C>0$ (independent of $\delta_0, \eps_1, T$) such that for all $ t\in (0,T]$,
\begin{align*}
\begin{aligned}
&\|v-\wt v\|_{H^1(\bbr)}^2 +\|u-\wt u\|_{H^1(\bbr)}^2 +\deltas\int_0^t|\dot{\mathscr{X}}|^2 ds \\
&+\int_0^t \left( G^S(U) + G^R(U) + D(U) + D_1(U) + D_2(U) \right) ds\\
&\le C\left( \|v_0-\wt v(0,\cdot)\|_{H^1(\bbr)}^2 +\|u_0 -\wt u(0,\cdot)\|_{H^1(\bbr)}^2 \right) + C\deltar^{1/3} ,
\end{aligned}
\end{align*}
where $G^S, D$ are as in \eqref{good1}, and $G^R, D_1$ are as in \eqref{good2}, and
\[
D_2(U):=  \int_\bbr \big|(u-\wt u)_{\xi\xi} \big|^2  d\xi.
\]
\end{lemma}
\begin{proof}
For notational simplicity, we set $\psi:=u-\wt u$. Then, it follows from the second equations of \eqref{NS-1} and \eqref{eq:sws-u} that
\[
\psi_t-\s \psi_\xi -\dot{\mathscr{X}}(\wt u^S)^{-\mathscr{X}}_\xi+(p(v)-p(\wt v))_\xi=\left(\frac{u_\xi}{v} - \frac{\wt u_\xi}{\wt v}\right)_\xi -F_1-F_2-R_2.
\]
Multiplying the above equation by $-\psi_{\xi\xi}$ and integrating the result w.r.t. $\xi$, we have
\begin{align*}
&\frac{d}{dt}\int_{\bbr} \frac{|\psi_\xi|^2}{2} d\xi +\s \underbrace{\int_\bbr \left(\frac{|\psi_\xi|^2}{2} \right)_\xi d\xi}_{=0} \\
&\quad=    -\dot{\mathscr{X}} \int_\bbr (\wt u^S)^{-\mathscr{X}}_\xi \psi_{\xi\xi} d\xi + \int_\bbr (p(v)-p(\wt v))_\xi \psi_{\xi\xi} d\xi   \\
&\qquad - \int_\bbr \left(\frac{u_\xi}{v}- \frac{\wt u_\xi}{\wt v}\right)_\xi  \psi_{\xi\xi} d\xi + \int_\bbr (F_1+F_2+R_2) \psi_{\xi\xi} d\xi \\
&\quad=: J_1 + J_2 +J_3 +J_4. 
\end{align*}
First, we get a good term $$\mb D_2:= \int_\bbr \frac{1}{v} |\psi_{\xi\xi}|^2 d\xi$$  from $J_3$ as follows:
\begin{align*}
J_3 &= - \int_\bbr \frac{1}{v} |\psi_{\xi\xi}|^2 d\xi - \int_\bbr \left(\frac{1}{v}\right)_\xi \psi_\xi \psi_{\xi\xi} d\xi  - \int_\bbr \wt u_{\xi\xi} \left(\frac{1}{v} - \frac{1}{\wt v}\right)  \psi_{\xi\xi} d\xi  \\
&\quad - \int_\bbr \wt u_\xi \left(\frac{1}{v}- \frac{1}{\wt v}\right)_\xi  \psi_{\xi\xi} d\xi \\
&=: - \mb D_2 + J_{31}+ J_{32}+ J_{33}.
\end{align*}
We use the good terms $\mb D_2, D, D_2, G^S$ and $G^R$ to control the remaining terms as follows.\\
Using Young's inequality,
\[
|J_1| \le |\dot{\mathscr{X}}| \deltas^2 \int_\bbr |\psi_{\xi\xi}| d\xi \le \frac{\deltas}{2}|\dot{\mathscr{X}}|^2 + C\deltas^3 \mb D_2 \le \frac{\deltas}{2}|\dot{\mathscr{X}}|^2 +\frac18 \mb D_2,
\]
\[
|J_2|\le \frac18 \mb D_2 + C D.
\]
Using $\left(\frac{1}{v}\right)_\xi \le C|v_\xi| \le C(|(v-\wt v)_\xi| + |\wt v_\xi|)$, and the interpolation inequality and \eqref{apri-ass}, we have
\begin{align*}
|J_{31}| &\le \|(v-\wt v)_\xi\|_{L^2(\bbr)} \|\psi_\xi\|_{L^\infty(\bbr)}  \|\psi_{\xi\xi}\|_{L^2(\bbr)}  + \|\wt v_\xi\|_{L^\infty(\bbr)}   \|\psi_{\xi}\|_{L^2(\bbr)} \|\psi_{\xi\xi}\|_{L^2(\bbr)} \\
&\le C\eps_1 \|\psi_\xi\|_{L^2(\bbr)}^{\frac12} \|\psi_{\xi\xi}\|_{L^2(\bbr)}^{\frac12}  \|\psi_{\xi\xi}\|_{L^2(\bbr)}  + C(\deltas+\deltar) \|\psi_{\xi}\|_{L^2(\bbr)} \|\psi_{\xi\xi}\|_{L^2(\bbr)} \\
&\le C(\eps_1+\deltas+\deltar) \big( \|\psi_{\xi}\|_{L^2(\bbr)}^2 + \|\psi_{\xi\xi}\|_{L^2(\bbr)}^2 \big) \\
&\le \frac18 \mb D_2 + C(\eps_1+\deltas+\deltar) D_1.
\end{align*} 
Using $|(\wt u^R_{\xi\xi})| \leq C |(\wt u^R_{\xi})| $ (by Lemma \ref{lem:ARW}) and 
\[\begin{aligned}
    |(v-\wt v)_\xi|&=\left|-\frac{1}{\gamma}[p(v)]^{-1-\frac{1}{\gamma}}\partial_\xi\left(p(v)\right)+\frac{1}{\gamma}[p(\wt v)]^{-1-\frac{1}{\gamma}}\partial_\xi\left(p(\wt v)\right)\right|\\
    &\leq C|p(v)-p(\wt v)|+C|\partial_\xi\left(p(v)-p(\wt v)\right)|\\
    &\leq C|v-\wt v|+C\left|\partial_\xi\left(p(v)-p(\wt v)\right)\right|.
\end{aligned}\]we have
\[\begin{aligned}
    |J_{32}|& \le C\int_\bbr (|(\wt u^S_{\xi})^{-\mathscr{X}}| + |(\wt u^R_{\xi})|+ |(\wt u^{\mathrm{per}}_{\xi})| ) |v-\wt v| |\psi_{\xi\xi}| d\xi\\
    &\le \frac18 \mb D_2+C\int_\bbr|(\wt u^S_{\xi})^{-\mathscr{X}}|^2|v-\wt v|^2 d\xi+C\int_\bbr|(\wt u^R_{\xi})|^2|v-\wt v|^2 d\xi+C\int_\bbr|(\wt u^{\mathrm{per}}_{\xi})|^2|v-\wt v|^2 d\xi\\
    &\le \frac18 \mb D_2 + C\deltas G^S + C\deltar G^R+C\eps_{\mathrm{per}}^2\eps_1^2e^{-2\alpha t}, 
\end{aligned}\]
and
\begin{align*}
|J_{33}| &\le C\int_\bbr (|(\wt u^S_{\xi})| + |(\wt u^R_{\xi})|+ |(\wt u^{\mathrm{per}}_{\xi})| ) \big( |v-\wt v| +|(v-\wt v)_\xi| \big) |\psi_{\xi\xi}| d\xi \\
&\leq\frac18 \mb D_2+C\int_\bbr (|(\wt u^S_{\xi})|^2 + |(\wt u^R_{\xi})|^2+ |(\wt u^{\mathrm{per}}_{\xi})|^2 ) \big( |v-\wt v|^2 +|(v-\wt v)_\xi|^2 \big) d\xi \\
&\le  \frac18 \mb D_2 + C(\deltas + \deltar) ( G^S + G^R + D)+C\int_\bbr |(\wt u^{\mathrm{per}}_{\xi})|^2 \big( |v-\wt v|^2 +|(v-\wt v)_\xi|^2 \big) d\xi\\
&\le  \frac18 \mb D_2 + C(\deltas + \deltar) ( G^S + G^R + D)+C\eps_{\mathrm{per}}^2\eps_1^2e^{-2\alpha t}.
\end{align*}
For $|J_4|$, we have
\begin{align}
\begin{aligned} \label{eq:F_1}
|F_1|&= \left|\partial_\xi\left[(\wt u^S_\xi)^{-\mathscr{X}}\left(\frac{1}{(\wt v^S)^{\mathscr{-X}}}-\frac{1}{\wt v^{\mathrm{core}}}\right)\right]-\partial_\xi\left(\frac{\wt u^R_{\xi}}{\wt v^{\mathrm{core}}}\right) \right| \\
& \le C\bigg( |\wt u^R_{\xi\xi}|+|(\wt u^R)_{\xi}| |(\wt v^R)_{\xi}|  +( |(\wt u^S_{\xi\xi})^{-\mathscr{X}}|+|(\wt u^S)^{-\mathscr{X}}_{\xi}||(\wt v^S)^{-\mathscr{X}}_{\xi}|) |\wt v^R-v_m| \\
&\quad\qquad +|\wt u^R_\xi | |(\wt v^S)^{-\mathscr{X}}_\xi | +|\wt v^R_\xi | |(\wt u^S)^{-\mathscr{X}}_\xi | \bigg)\\
& \le C\big( |\wt u^R_{\xi\xi}|+|(\wt u^R)_{\xi}|^2 +( |(\wt v^S_{\xi\xi})^{-\mathscr{X}}|+|(\wt v^S)^{-\mathscr{X}}_{\xi}|^2) |\wt v^R-v_m| +|\wt v^R_\xi | |(\wt v^S)^{-\mathscr{X}}_\xi | \big) \\
&\le C\big( |\wt u^R_{\xi\xi}|+|(\wt u^R)_{\xi}|^2 +|(\wt v^S)^{-\mathscr{X}}_{\xi}||\wt v^R-v_m| +|\wt v^R_\xi | |(\wt v^S)^{-\mathscr{X}}_\xi | \big) ,
\end{aligned}
\end{align}
and
\begin{equation}\label{eq:F_2}
    \begin{aligned}
    |F_2|&=\big| \big(p(\wt v^{\mathrm{core}})-p(\wt v^R)-p((\wt v^S)^{-\mathscr{X}})\big)_\xi \big|\\
&\le C\big( |\wt v^R_\xi| |(\wt v^S)^{-{\mathscr{X}}}-v_m| +|(\wt v^S_\xi)^{-\mathscr{X}}|\, |\wt v^R-v_m| \big).
\end{aligned}
\end{equation}
Using \eqref{eq:F_1} and \eqref{eq:F_2}, we have
\begin{align*}
|J_4| & \le \frac{1}{8}\mb D_2+C\left(\|F_1\|_{L^2(\bbr)}^2+\|F_2\|_{L^2(\bbr)}^2+\|R_2\|_{L^2(\bbr)}^2\right)\\
& \le \frac{1}{8}\mb D_2+C\big( \|\wt u^R_{\xi\xi}\|_{L^2(\bbr)}^2+\|(\wt u^R)_{\xi}\|_{L^4(\bbr)}^4 +\|(\wt v^S)^{-\mathscr{X}}_{\xi}(\wt v^R-v_m)\|_{L^2(\bbr)}^2 \\
&\quad+\|\wt v^R_\xi (\wt v^S)^{-\mathscr{X}}_\xi \|_{L^2(\bbr)}^2+\| \wt v^R_\xi((\wt v^S)^{-{\mathscr{X}}}-v_m)\|_{L^2(\bbr)}^2 \big)+C\eps_{\mathrm{per}}e^{-2\alpha t}(1+t).
\end{align*}
Therefore, we find that for some $c_2>0$,
\begin{align*}
\frac{d}{d\tau}\int_{\bbr} \frac{|\psi_\xi|^2}{2} d\xi &=  -\frac14 \mb D_2 + \frac{\deltas}{2}|\dot{\mathscr{X}}|^2 + c_2 D + C(\eps_1 + \deltas + \deltar) ( G^S + G^R + D_1) \\
&\quad +C \|\wt u^R_{\xi\xi}\|_{L^2(\bbr)}^2 +C \|(\wt u^R)_{\xi}\|_{L^4(\bbr)}^4 + C\| |(\wt v^S)^{-\mathscr{X}}_{\xi}| |\wt v^R-v_m| \|_{L^2(\bbr)}^2+\||\wt v^R_\xi | |(\wt v^S)^{-\mathscr{X}}_\xi | \|_{L^2(\bbr)}^2\\
&\quad+C\| \wt v^R_\xi((\wt v^S)^{-{\mathscr{X}}}-v_m)\|_{L^2(\bbr)}^2+C\eps_{\mathrm{per}}e^{-2\alpha \tau}(1+\tau).
\end{align*}
Integrating the above estimate over $[0,t]$ for any $t\le T$, and using \eqref{v20} and the fact that (by Lemma \ref{lem:ARW}) 
\[
\int_0^\infty \|\wt u^R_{\xi\xi}\|_{L^2(\bbr)}^2 ds \le C\deltar,\qquad \int_0^\infty \|(\wt u^R)_{\xi}\|_{L^4(\bbr)}^4 ds \le C\deltar^3,\qquad \int_0^\infty e^{-2\alpha s}(1+s)ds=\frac{1}{2\alpha}+\frac{1}{4\alpha^2}<\infty,
\]
we have
\begin{align*}
\int_{\bbr} \frac{|(u-\wt u)_\xi|^2}{2} d\xi &\le \int_{\bbr} \frac{|(u_0-\wt u(0,\xi))_\xi|^2}{2} d\xi\\
&\quad+\int_0^t\left[ -\frac14 \mb D_2 + \frac{\deltas}{2}|\dot{\mathscr{X}}|^2 + c_2 D + C(\eps_1 + \deltas + \deltar) ( G^S + G^R + D_1) \right] ds+ C\deltar.
\end{align*}
Multiplying the above inequality by the constant $\di \frac{1}{2\max\{1,c_2\}}$, and then adding the result to \eqref{estu0}, together with the smallness of $\eps_1,\deltas,\deltar$, we have
\begin{align*}
&\|v-\wt v\|_{H^1(\bbr)}^2 +\|u-\wt u\|_{H^1(\bbr)}^2 +\deltas\int_0^t|\dot{\mathscr{X}}|^2 ds +\int_0^t \left( G^R+ G^S+ D+D_1+\mb D_2 \right) ds\\
&\quad\le C\big(\|v_0-\wt v(0,\cdot)\|_{H^1(\bbr)}^2 +\|u_0-\wt u(0,\cdot)\|_{H^1(\bbr)}^2 \big)  + C \deltar^{1/3} .
\end{align*}
This implies the desired result in Lemma \ref{lem-u1}.
\end{proof}

\section{Proof of Proposition \ref{prop:soln}}\label{sec-slon}
\setcounter{equation}{0}
\subsection{Preparation}
We first provide two useful propositions in the classical textbook \cite{Evans2010}.
\begin{proposition}\cite[Theorem 2, Section 5.9]{Evans2010}
    For a given Banach space $X$, let \(u \in W^{1,p}(0,T; X)\) for some \(1 \leq p \leq \infty\). Then
    \begin{enumerate}
    \item \(u \in C([0,T]; X)\) after possibly being redefined on a set of measure zero, and
    \item \(\di u(t) = u(s) + \int_s^t u'(\tau) \, d\tau\) \textit{for all} \(0 \leq s \leq t \leq T\).
    \item Furthermore, we have the estimate
    \begin{equation}
    \max_{0 \leq t \leq T} \lVert u(t) \rVert \leq C \lVert u \rVert_{W^{1,p}(0,T;X)}, 
\end{equation}
the constant \(C\) depending only on \(T\).
\end{enumerate}
\end{proposition}
The following proposition is a simple corollary of \cite[Theorem 4, Section 5.9]{Evans2010}. 
\begin{proposition}\label{prop:Partr}
For a given function
\[
z \in \mathcal{X}(0,T) := H^1(0,T; L^2(\mathbb{R})) \cap L^2(0,T; H^2(\mathbb{R})),
\]
then \(z\in C([0,T];H^1(\mathbb{R}))\).
\end{proposition}

Then, we have the following uniform estimate.    
\begin{lemma}\label{lem:esti-F-G}
    We define 
    \begin{equation}\label{eq:residuals}
F=U_x-V_t,\qquad
G=\left(\frac{U_x}{V}\right)_x-[p(V)]_x-U_t.
\end{equation}
Then we have
\begin{equation}\label{eq:residual-bound}
F\in C([0,+\infty);H^1(\bbr)),\quad G\in C([0,+\infty);L^2(\bbr)),\quad
\sup_{0 \leq t<  \infty} \bigl( \|F(t)\|_{H^1(\bbr)} + \|G(t)\|_{L^2(\bbr)}\bigr)< \infty.
\end{equation}
\end{lemma}

\begin{proof}
    Since $(V,U)=(v_\pm,u_\pm)$ when $|x|\geq 1$, we have the following immediately
    \[\operatorname{supp}F(t),\operatorname{supp}F_x(t),\ \operatorname{supp}G(t)\subset[-1,1].\]
    Now, we claim that
    \begin{equation}\label{eq:claimUV}
        V,U\in C([0,+\infty);W^{2,\infty}(\bbr)),\qquad V_t\in C([0,+\infty);W^{1,\infty}(\bbr)),\qquad U_t\in C([0,+\infty);L^\infty(\bbr)).
    \end{equation}
    By Lemma \ref{lem: period} and Sobolev embedding, we have $v_\pm,u_\pm\in C([0,\infty);W^{2,\infty}(\bbr))\cap L^{\infty}([0,\infty);W^{2,\infty}(\bbr))$. This implies that
    \[\|V\|_{W^{2,\infty}(\bbr)}\leq C_\chi (\|v_{-}\|_{W^{2,\infty}(\bbr)}+\|v_{+}\|_{W^{2,\infty}(\bbr)}),\]
    and
    \[\|U\|_{W^{2,\infty}(\bbr)}\leq C_\chi (\|u_{-}\|_{W^{2,\infty}(\bbr)}+\|u_{+}\|_{W^{2,\infty}(\bbr)}).\]
    Moreover, since $\eps_{\rm{per}}$ is sufficiently small, there exists a constant $m_0>0$ such that $v_\pm\ge m_0>0$. By recalling
    \[(v_{\pm})_t=(u_{\pm})_x,\qquad (u_{\pm})_t=\frac{(u_{\pm})_{xx}}{v_\pm}-\frac{(u_{\pm})_x(v_{\pm})_x}{v_\pm^2}-p'(v_\pm)(v_{\pm})_x,\]
    we have
    \[\begin{aligned}
        \|V_t\|_{W^{1,\infty}(\bbr)}&\leq C_\chi (\|(v_{-})_t\|_{W^{1,\infty}(\bbr)}+\|(v_{+})_t\|_{W^{1,\infty}(\bbr)})\\
        &= C_\chi (\|(u_{-})_x\|_{W^{1,\infty}(\bbr)}+\|(u_{+})_x\|_{W^{1,\infty}(\bbr)})\\
         &= C_\chi (\|u_{-}\|_{W^{2,\infty}(\bbr)}+\|u_{+}\|_{W^{2,\infty}(\bbr)}),
    \end{aligned}\]
    and
    \[\begin{aligned}
    \|U_t\|_{L^{\infty}(\bbr)}&\leq C_\chi (\|(u_{-})_t\|_{W^{1,\infty}(\bbr)}+\|(u_{+})_t\|_{W^{1,\infty}(\bbr)})\\
    &\leq C_\chi \sum_{\pm}(\|(u_\pm)_{xx}\|_{L^\infty(\bbr)}+\|(u_\pm)_x\|_{L^\infty(\bbr)}\|(v_\pm)_x\|_{L^\infty(\bbr)}+\|(v_\pm)_x\|_{L^\infty(\bbr)})\\
    &\leq C_\chi \sum_{\pm}(\|(u_\pm)\|_{W^{2,\infty}(\bbr)}+\|u_\pm\|_{W^{1,\infty}(\bbr)}\|v_\pm\|_{W^{1,\infty}(\bbr)}+\|v_\pm\|_{W^{1,\infty}(\bbr)}).
    \end{aligned}\]
    Hence, there exists constants $K$ such that
    \[\sup_{0\le t<\infty}\bigl(\|V\|_{W^{2,\infty}(\bbr)}+\|U\|_{W^{2,\infty}(\bbr)}
+\|V_t\|_{W^{1,\infty}(\bbr)}+\|U_t\|_{L^\infty(\bbr)}\bigr)\le K<\infty.\]
The continuity about $t$ can be verified as following
\[
\|V(t)-V(s)\|_{W^{2,\infty}}
\le C_\chi\bigl(\|v_-(t)-v_-(s)\|_{W^{2,\infty}}
+\|v_+(t)-v_+(s)\|_{W^{2,\infty}(\bbr)}
\bigr)\rightarrow0\quad \text{as}\quad s\rightarrow t,
\]
and similar properties holds for $U$, $V_t$ and $U_t$. So the claim \eqref{eq:claimUV} is obtained.

By applying the definition of $F$ and $G$ immediately, one can obtain
\[F,\ F_x,\ G\in C([0,\infty);L^\infty(\bbr)),\]
here we have noticed $V\geq \min\{\overline{v}_{-},\overline{v}_{+}\}-C\eps_{\rm{per}}>0$. 
Since the support of $F$, $F_x$ and $G$ is fixed, we have
\[F\in C([0,+\infty);H^1(\bbr)),\quad G\in C([0,+\infty);L^2(\bbr)),\]
and
\[\begin{aligned}
    &\sup_{0\leq t< \infty} \bigl(\|F\|_{H^1(\bbr)} +\|G\|_{L^2(\bbr)}\bigr)\\
    &\leq  C\sup_{0\leq t< \infty} \bigl(\|U_x\|_{H^1(\bbr)} + \|V_t\|_{H^1(\bbr)} +\|U_{xx}\|_{L^2(\bbr)} +\|U_xV_x\|_{L^2(\bbr)} +\|V_x\|_{L^2(\bbr)}+\|U_t\|_{L^2(\bbr)}\bigr)\\
    &\leq C \sup_{0\leq t< \infty} \bigl(\|U_x\|_{W^{1,\infty}(\bbr)} + \|V_t\|_{W^{1,\infty}(\bbr)} +\|U_{xx}\|_{L^\infty(\bbr)} +\|U_xV_x\|_{L^\infty(\bbr)} +\|V_x\|_{L^\infty(\bbr)}+\|U_t\|_{L^\infty(\bbr)}\bigr)\\
    &\leq C \sup_{0\leq t< \infty} \bigl(\|U\|_{W^{2,\infty}(\bbr)} + \|V_t\|_{W^{1,\infty}(\bbr)} +\|U\|_{W^{2,\infty}(\bbr)}\|V\|_{W^{2,\infty}(\bbr)} +\|V\|_{W^{2,\infty}(\bbr)}+\|U_t\|_{L^\infty(\bbr)}\bigr)<\infty.
\end{aligned}\]
So we reach the conclusion of this lemma.
\end{proof}

\subsection{Cut-off Approximation}
The following proposition is a simpler corollary of \cite[Theorem 2.1]{MV2008}. We will use this proposition to construct the cut-off approximation.
\begin{proposition}\cite{MV2008}\label{prop:constant}
Assume that the initial data \(v_0(x)\) and \(u_0(x)\) satisfy
\[\begin{gathered}
0 < \underline{\kappa}_0 \leq v_0(x) \leq \overline{\kappa}_0 < \infty, \\
v_0-a \in H^1(\mathbb{R}), u_0  \in H^1(\mathbb{R}),
\end{gathered}\]
for some constants \(\underline{\kappa}_0\) and \(\overline{\kappa}_0\). Then there exists a global strong solution \((v, u)\) of \eqref{eq:NS} on \(\mathbb{R}^+ \times \mathbb{R}\) such that for every \(T_0 > 0\):
\begin{align*}
&v-a \in L^\infty(0,T_0; H^1(\mathbb{R})), \\
&u  \in L^\infty(0,T_0; H^1(\mathbb{R})) \cap L^2(0,T_0; H^2(\mathbb{R})).
\end{align*}
\textit{Moreover, for every \(T_0 > 0\), there exist constants \(\underline{\kappa}(T_0)\) and \(\overline{\kappa}(T_0)\) such that}
\[
0 < \underline{\kappa}(T_0) \leq \rho(t,x) \leq \overline{\kappa}(T_0) < \infty \qquad \forall (t, x) \in (0, T_0) \times \mathbb{R}.
\]
\end{proposition}
\begin{remark}
    Observing $v_t=u_x$ and $u\in  L^2(0,T_0;H^2(\bbr))$, we have
    \[v-a\in H^1(0,T_0;H^1(\bbr))\hookrightarrow C(0,T_0;H^1(\bbr)).\]
    And since
    \[\begin{aligned}
    \|u_t\|_{L^2(0,T_0;L^2(\mathbb{R}))} &= \left\|\frac{u_{xx}}v-\frac{u_xv_x}{v^2}-p'(v)v_x\right\|_{L^2(0,T_0;L^2(\mathbb{R}))}\\
    &\leq C\|u_{xx}\|_{L^2(0,T_0;L^2(\mathbb{R}))}+C\|v_xu_x\|_{L^2(0,T_0;L^2(\mathbb{R}))}+C\|v_x\|_{L^2(0,T_0;L^2(\mathbb{R}))}\\
    &\leq C\|u_{xx}\|_{L^2(0,T_0;L^2(\mathbb{R}))}+\|v_x\|_{L^\infty(0,T_0;L^2(\mathbb{R}))}\|u_x\|_{L^2(0,T_0;L^\infty(\mathbb{R}))}+C\|v_x\|_{L^2(0,T_0;L^2(\mathbb{R}))}\\
    &<\infty,
\end{aligned}\]
    we have $u\in H^1(0,T_0;L^2(\bbr))$. From proposition \ref{prop:Partr}, we know that $u\in  C(0,T_0; H^1(\bbr))\cap\mathcal{X}(0,T_0)$.
\end{remark}
Now, we choose a function $\eta_n\in C_c^\infty(\bbr)$ such that
\[\eta_n=1\quad(|x|\le n),\quad \eta_n=0\quad(|x|\ge n+1),\quad0\le\eta_n\le1,\quad\text{and}\quad 0\leq|\eta_n'|\leq 2.\]
We set
\[V^n=\underline{\kappa}_0+\eta_n(V-\underline{\kappa}_0),\qquad U^n=\eta_nU,\]
and
\[v_0^n=\underline{\kappa}_0+\eta_n(v_0-\underline{\kappa}_0),\qquad u_0^n=\eta_nu_0.\]
Thus, it holds that
\[\underline{\kappa}_0\le v_0^n \le \overline{\kappa}_0.\]

For each initial data $(v_0^n,u_0^n)$, we note the solution $(v^n,u^n)$. The existence can be guaranteed by $v_0^n-\underline{\kappa}_0,u_0^n\in H^1(\R)$ and Proposition \ref{prop:constant}. We define
\[\phi^n=v^n-V^n,\qquad\psi^n=u^n-U^n.\]
Then the initial perturbation is
\[\phi^n(0)=\eta_n\phi_0,\qquad\psi^n(0)=\eta_n\psi_0.\]
Thus, there exists a constant $C_\eta$ such that
\begin{equation}\label{eq:initial-n-bound}
    \sup_n\bigl(\|\phi^n(0)\|_{H^1(\bbr)}^2+\|\psi^n(0)\|_{H^1(\bbr)}^2\bigr)
\le C_\eta^2\bigl(\|\phi_0\|_{H^1(\bbr)}^2+\|\psi_0\|_{H^1(\bbr)}^2\bigr),
\end{equation}
and
\[(\phi^n(0),\psi^n(0))\rightarrow(\phi_0,\psi_0)
\quad\text{in }H^1\times H^1.\]

For fixed $n$ and every $T_*<\infty$ (independent of $n$), Proposition \ref{prop:Partr} and Proposition \ref{prop:constant} ensures that
\begin{equation}\label{eq:n-regularity}
\phi^n\in C([0,T_*];H^1(\bbr))\cap H^1(0,T_*;H^1(\bbr)),\qquad
\psi^n\in C([0,T_*];H^1(\bbr))\cap\mathcal{X}(0,T_*).
\end{equation}
And $(\phi^n,\psi^n)$ satisfies the following equations
\begin{equation}\label{eq:perturbation-system}
\begin{cases}
\phi_t^n-\psi_x^n=F^n,\\[2pt]
\displaystyle
\psi_t^n-\left(\frac{\psi_x^n}{v^n}\right)_x
=-[p(v^n)-p(V^n)]_x
+\left[U_x^n\left(\frac1{v^n}-\frac1{V^n}\right)\right]_x+G^n,
\end{cases}
\end{equation}
here
\[F^n=U_x^n-V_t^n,\qquad  
G^n=\left(\frac{U_x^n}{V^n}\right)_x
-[p(V^n)]_x-U_t^n.\]
Then the following estimates holds
\begin{lemma}\label{uniform-residual}
    For every $T_*>0$ and $(F^n,G^n)$ defined above, we have the uniform estimate
    \begin{equation}\label{eq:uniform-residual}
    \sup_n\sup_{0\le t\le T_*}\left(\|F^n(t)\|_{H^1(\bbr)}+\|G^n(t)\|_{L^2(\bbr)}\right)<\infty.
\end{equation}
\end{lemma}
\begin{proof}
From the proof of Lemma \ref{lem:esti-F-G}, we recall that
    \[\sup_{0\le t<\infty}\bigl(\|V\|_{W^{2,\infty}(\bbr)}+\|U\|_{W^{2,\infty}(\bbr)}  
+\|V_t\|_{W^{1,\infty}(\bbr)}+\|U_t\|_{L^\infty(\bbr)}\bigr)<\infty.\]
By applying $V^n:=\underline{\kappa}_0+\eta_n(V-\underline{\kappa}_0)$ and $U^n:=\eta_n U$, we have
\begin{equation}\label{eq:reference-n-bounds}
    C_{T_*}:=\sup_n\sup_{0\le t\le T_*}\left(\|V^n\|_{W^{2,\infty}}
+\|U^n\|_{W^{2,\infty}}+\|V_t^n\|_{W^{1,\infty}}+\|U_t^n\|_{L^\infty(\bbr)}\right)<\infty.
\end{equation}
Through a direct calculation, we have
\[
\begin{aligned}
&\|F^n(t)\|_{L^\infty(\bbr)}
\le \|U_x^n(t)\|_{L^\infty(\bbr)}+\|V_t^n(t)\|_{L^\infty(\bbr)}\leq 2 C_{T_*},\\
&\|F_x^n(t)\|_{L^\infty(\bbr)}
\le \|U_{xx}^n(t)\|_{L^\infty(\bbr)}
+\|V_{tx}(t)\|_{L^\infty(\bbr)}\leq 2 C_{T_*},\\
\end{aligned}
\]
and \eqref{eq:reference-n-bounds} yields 
\[\begin{aligned}
    \|G^n(t)\|_{L^\infty(\bbr)}&\le \|U_{xx}^n(t)\|_{L^\infty(\bbr)}+\|V_x^n(t)\|_{L^\infty(\bbr)}\\
    &\quad+\|U_{x}^n(t)\|_{L^\infty(\bbr)}\|V_x^n(t)\|_{L^\infty(\bbr)}+\|U_t^n(t)\|_{L^\infty(\bbr)}\\
    &\leq 3 C_{T_*}+ C_{T_*}^2.
\end{aligned}\]

Next, we analyze the support of $(F^n,G^n)$. When $1\leq|x|\leq n$, $\eta_n=1$, so we have
\[(V^n,U^n)=(V,U)=(v_\pm,u_\pm),\] 
and this implies $F^n=G^n=0$. When $ |x|\ge n+1$, $\eta_n=0$, so we have 
\[(V^n,U^n)=(\underline{\kappa}_0,0),\]
and this also implies $F^n=G^n=0$. Therefore, the above analysis yields
\[\operatorname{supp}F^n\cup\operatorname{supp} G^n
\subset K_n:=[-1,1]\cup[-n-1,-n]\cup[n,n+1].\]
Meanwhile, since $F_x^n=F_x+\eta_n''U+\eta_n'U_x$, we have
\[\operatorname{supp} F_x^n\subset K_n.\]

Hence, we obtain
\[\begin{aligned}
\|F^n(t)\|_{H^1(\bbr)}^2+\|G^n(t)\|_{L^2(\bbr)}^2&=\int_{K_n}|F^n(t,x)|^2+|F_x^n(t,x)|^2+|G^n(t,x)|^2 dx\\
    &\leq\int_{K_n}\|F^n(t)\|_{L^\infty(\bbr)}^2+\|F_x^n(t)\|_{L^\infty(\bbr)}^2+\|G^n(t)\|_{L^\infty(\bbr)}^2 dx\\
    &=4\left(\|F^n(t)\|_{L^\infty(\bbr)}^2+\|F_x^n(t)\|_{L^\infty(\bbr)}^2+\|G^n(t)\|_{L^\infty(\bbr)}^2\right).
\end{aligned}\]
So far, we reach the conclusion.
\end{proof}

\begin{lemma}\label{uni-eng-esti}
    There exists a $T_0>0$ sufficiently small such that\begin{equation}\label{eq:all-uniform}
\begin{aligned}
\sup_n\Bigl[&\|\phi^n\|_{L^\infty(0,T_0;H^1)}
+\|\phi_t^n\|_{L^2(0,T_0;H^1)}\\
&+\|\psi^n\|_{L^\infty(0,T_0;H^1)}
+\|\psi^n\|_{L^2(0,T_0;H^2)}
+\|\psi_t^n\|_{L^2(0,T_0;L^2(\bbr))}\Bigr]\le C_{T_0}.
\end{aligned}
\end{equation}
and
\begin{equation}\label{eq:v-uniform}
    \underline{\kappa}_1\leq v^n(t,x)\leq \overline{\kappa}_1,\quad\forall (t,x)\in[0,T_0]\times\bbr.
\end{equation}
\end{lemma}
\begin{proof}
    For $(\phi^n,\psi^n)$ defined in  \eqref{eq:perturbation-system}, we note
    \[E_n(t)=\|\phi^n(t)\|_{H^1(\bbr)}^2+\|\psi^n(t)\|_{H^1(\bbr)}^2,\]
    and
    \[T_n:=\sup\left\{t:E_n(s)\leq 4M \quad \text{in}\quad  [0,t],\quad\text{and}\quad \underline{\kappa}_1\leq v^n(s,x)\leq \overline{\kappa}_1\quad \text{in}\quad [0,t]\times \bbr.\right\},\]
    where
    \begin{equation}\label{eq:M-def}
M:=1+C_\eta^2\bigl(\|\phi_0\|_{H^1(\bbr)}^2+\|\psi_0\|_{H^1(\bbr)}^2\bigr),
\end{equation}
    From \eqref{eq:n-regularity}, we can claim that  $T_n>0$.
    
    In this proof, all the constants "$C$" are independent of $n$. For simplicity, we note 
    \[D^n=p(v^n)-p(V^n),\quad B^n=U_x^n\left(\frac{1}{v^n}-\frac{1}{V^n}\right).\]
    By direct calculation, we have
    \begin{equation}\label{eq:DB-L2}
        \begin{aligned}
        \|D^n(t)\|_{L^2(\bbr)}+\|B^n(t)\|_{L^2(\bbr)}&\leq C\left(\|v^n-V^n\|_{L^2(\bbr)}+\|U_x^n\|_{L^\infty(\bbr)}\|v^n- V^n\|_{L^2(\bbr)}\right)\\
        &\leq C\|v^n-V^n\|_{L^2(\bbr)}=\|\phi^n\|_{L^2(\bbr)}.
    \end{aligned}
    \end{equation}
    Furthermore, applying $v_x^n=V_x^n+\phi_x^n$, we obtain
    \[\begin{aligned}
        &D_x^n=p'(v^n)\phi_x^n+[p'(v^n)-p'(V^n)]V_x^n\\
        &B_x^n=U_{xx}^n\left(\frac{1}{v^n}-\frac{1}{V^n}\right)+U_x^n\left[-\frac{\phi_x^n}{(v^n)^2}+V_x^n\left(\frac{1}{(V^n)^2}-\frac{1}{(v^n)^2}\right)\right]
    \end{aligned}\]
    This yields
    \begin{equation}\label{eq:DB-H1}
    \|D_x^n\|_{L^2(\bbr)}+\|B_x^n\|_{L^2(\bbr)}\le C\|\phi^n\|_{H^1(\bbr)}.
    \end{equation}
    We multiply $\psi$ on both sides of \eqref{eq:perturbation-system}$_2$  and integrate over $\bbr$ to reach
    \[
\frac12\frac{d}{dt}\|\psi^n\|_{L^2(\bbr)}^2+\int_{\R}\frac{(\psi_x^n)^2}{v^n}\ dx
=\int_{\R} D^n\psi_x^n  dx-\int_{\R} B^n\psi_x^n dx+\int_{\R} G^n\psi^n  d x.
\]
By applying Young's inequality, we have
\begin{equation}\label{eq:psi-L2}
    \begin{aligned}
    \frac{d}{dt}\|\psi^n\|_{L^2(\bbr)}^2+\|\psi_x^n\|_{L^2(\bbr)}^2&\leq C(\|\psi^n\|_{L^2(\bbr)}^2+\|D^n\|_{L^2(\bbr)}^2+\|B^n\|_{L^2(\bbr)}^2+\|G^n\|_{L^2(\bbr)}^2)\\
    &\leq C(\|\psi^n\|_{L^2(\bbr)}^2+\|\phi^n\|_{H^1(\bbr)}^2+\|G^n\|_{L^2(\bbr)}^2).
\end{aligned}
\end{equation}
We then rewrite \eqref{eq:perturbation-system}$_2$ into the following form,
\begin{equation}\label{eq:psi-nondiv}
\psi_t^n-\frac{1}{v^n}\psi_{xx}^n
=-\frac{V_x^n+\phi_x^n}{(v^n)^2}\psi_x^n-D_x^n+B_x^n+G^n.
\end{equation}
We multiply $\psi$ on both sides of \eqref{eq:psi-nondiv}to obtain
\begin{equation}\label{eq:psi-x-energy}
\frac12\frac{d}{dt}\|\psi_x^n\|_{L^2(\bbr)}^2+\int_{\R}\frac{(\psi_{xx}^n)^2}{v^n}dx
=\int_{\R}\frac{V_x^n+\phi_x^n}{(v^n)^2}\psi_x^n\psi_{xx}^n dx
+\int_{\R}(D_x^n-B_x^n-G^n)\psi_{xx}^n dx.
\end{equation}
By applying Young's inequality, we have
\[
\left|\int_{\R}\frac{V_x^n}{(v^n)^2}\psi_x^n\psi_{xx}^ndx\right|
\le\varepsilon\|\psi_{xx}^n\|_{L^2(\bbr)}^2+C_\varepsilon\|\psi_x^n\|_{L^2(\bbr)}^2.
\]
By applying Sobolev's and Young's inequality, we have
\[\begin{aligned}
\left|\int_{\R}\frac{\phi^n_x}{(v^n)^2}\psi_x^n\psi_{xx}^ndx\right|
&\le C\|\phi^n_x\|_{L^2(\bbr)}\|\psi_x^n\|_{L^\infty(\bbr)}\|\psi_{xx}^n\|_{L^2(\bbr)}\\
&\le C\|\phi^n_x\|_{L^2(\bbr)}\|\psi_x^n\|_{L^2(\bbr)}^{\frac12}\|\psi_{xx}^n\|_{L^2(\bbr)}^{\frac32}\\
&\le\varepsilon\|\psi_{xx}^n\|_{L^2(\bbr)}^2
+C_\varepsilon\|\phi^n_x\|_{L^2(\bbr)}^4\|\psi_x^n\|_{L^2(\bbr)}^2.
\end{aligned}\]
From \eqref{eq:DB-H1}, we have
\[\begin{aligned}
\left|\int_{\R}(D_x^n-B_x^n-G^n)\psi_{xx}^ndx\right|
&\le  \varepsilon\|\psi_{xx}^n\|_{L^2(\bbr)}^2+C_\eps(\|D_x^n\|_{L^2(\bbr)}^2+\|B_x^n\|_{L^2(\bbr)}^2+\|G^n\|_{L^2(\bbr)}^2)\\
&\le \varepsilon\|\psi_{xx}^n\|_{L^2(\bbr)}^2
+C_\varepsilon\bigl(\|\phi^n\|_{H^1(\bbr)}^2+\|G^n\|_{L^2(\bbr)}^2\bigr).
\end{aligned}\]
Therefore, we choose $\eps$ sufficiently small to obtain
\begin{equation}\label{eq:psi-H1}
\frac{d}{dt}\|\psi_x^n\|_{L^2(\bbr)}^2+\|\psi_{xx}^n\|_{L^2(\bbr)}^2\leq C(1+\|\phi^n_x\|_{L^2(\bbr)}^4)\|\psi_x^n\|_{L^2(\bbr)}^2+C\|\phi^n\|_{H^1(\bbr)}^2+C\|G^n\|_{L^2(\bbr)}^2.
\end{equation}

From \eqref{eq:perturbation-system}$_1$, we have
\[\phi^n_t=\psi_x^n+F^n,\qquad\phi^n_{xt}=\psi_{xx}^n+F_x^n.\]
So, this implies
\begin{equation}\label{eq:phi-H1}
\frac{d}{dt}\|\phi^n\|_{H^1(\bbr)}^2
\le\frac12\|\psi_{xx}^n\|_{L^2(\bbr)}^2
+C(\|\phi^n\|_{H^1(\bbr)}^2+\|\psi_x^n\|_{L^2(\bbr)}^2+\|F^n\|_{H^1(\bbr)}^2).
\end{equation}
Then, we combine \eqref{eq:psi-L2}, \eqref{eq:psi-H1}, \eqref{eq:phi-H1} and apply Lemma \ref{uniform-residual} to obtain
\[\begin{aligned}
        \frac{d}{dt}E_n(t)+\|\psi_{x}^n\|_{L^2(\bbr)}^2+\|\psi_{xx}^n\|_{L^2(\bbr)}^2&\leq C\bigl[(1+\|\phi_x^n\|_{L^2(\bbr)}^4)\|\psi_x^n\|_{L^2(\bbr)}^2\\
        &\quad+\|\phi^n\|_{H^1(\bbr)}^2+\|\psi^n\|_{H^1(\bbr)}^2+\|G^n\|_{L^2(\bbr)}^2+\|F^n\|_{L^2(\bbr)}^2\bigr]\\
        &\leq  C\left(1+E_n(t)+[E_n(t)]^3\right),\quad \forall t\leq T_n.
    \end{aligned}\]
This yields
\begin{equation}\label{eq:uniform-energy-differential}
    E_n(t)+\int_0^t\|\psi_{x}^n\|_{L^2(\bbr)}^2 ds+\int_0^t\|\psi_{xx}^n\|_{L^2(\bbr)}^2 ds
\le M-1+C t\bigl(1+4M+(4M)^3\bigr),
\end{equation}
where $M$ is defined in \eqref{eq:M-def}. 

Now we turn to finding a uniform lower bound of $T_n$. We first choose a moment $T_M$ that is independent of $n$ such that the last term in RHS of \eqref{eq:uniform-energy-differential} satisfies
\[C T_M\bigl(1+4M+(4M)^3\bigr)\leq M.\]
Thus,\ for $\forall n\geq 1$, we have
\begin{equation}\label{eq:energy-closed}
    E_n(t)+\int_0^t\|\psi_{x}^n\|_{L^2(\bbr)}^2 ds+\int_0^t\|\psi_{xx}^n\|_{L^2(\bbr)}^2 ds
\le 2M\quad\text{for}\quad\forall t\in[0,T_M].
\end{equation}
By applying Sobolev's and Young's inequality, we have that for $\forall t\in[0,T_M]$
\begin{equation}\label{eq:time-integrated-gradient}
\begin{aligned}
\int_0^t\|\psi_x^n\|_{L^\infty(\bbr)} ds
&\le C\|\psi_x^n\|_{L^\infty(0,t;L^2(\bbr))}^{\frac12}
\int_0^t\|\psi_{xx}^n\|_{L^2(\bbr)}^{\frac12}ds\\
&\le Ct^{\frac34}\|\psi_x^n\|_{L^\infty(0,t;L^2(\bbr))}^{\frac12}
\left(\int_0^t\|\psi_{xx}^n\|_{L^2(\bbr)}^2ds\right)^{1/4}\\
&\leq Ct^{\frac34}\left(\sup_{t\in[0,T_M]}E_n(t)\right)^{1/4}(2M)^{1/4}\\
&\le CM^{\frac12}t^{\frac34},
\end{aligned}
\end{equation}
where we have used \eqref{eq:uniform-energy-differential}. Then, by applying 
\[v^n(t)-v_0^n=\int_0^t u_x^n(s)\,ds=\int_0^t\bigl(U_x^n(s)+\psi_x^n(s)\bigr)\,ds,\]
and \eqref{eq:reference-n-bounds}, we have
\begin{equation}\label{eq:v-time-Linfty}
\|v^n(t)-v_0^n\|_{L^\infty(\bbr)}
\le\int_0^t\bigl(\|\psi_x^n\|_{L^\infty(\bbr)}+\|U_x^n\|_{L^\infty(\bbr)}\bigr)ds
\le Ct+Ct^{\frac34}M^{\frac12}.
\end{equation}
Now, we can choose a moment $T_0\in(0,T_M]$ independent of $n$ such that
\[CT_0+CT_0^{\frac34}M^{\frac12}\leq \Delta\kappa:= \frac12 \min\{\underline{\kappa}_0-\underline{\kappa}_1,\overline{\kappa}_1-\overline{\kappa}_0\}.\]
here the constant $C$ is the same as \eqref{eq:v-time-Linfty}.
We can observe that for every $t\in[0,T_0]$ and each $n\in\mathbb{N}$,
\[E_n(t)\leq 2M<4M\quad\text{and}\quad \underline{\kappa}_1<\underline{\kappa}_0-\Delta\kappa\leq v^n(t,x)\leq \overline{\kappa}_0+\Delta\kappa\leq  \overline{\kappa}_1.\]
This implies $0<T_0\leq \inf_{n\geq 1} T_n$ and obviously $T_0\leq T_M$. By applying \eqref{eq:energy-closed}, we have
\begin{equation}\label{eq:no time}
    \sup_n\Bigl[\|\phi^n\|_{L^\infty(0,T_0;H^1(\bbr))}+\|\psi^n\|_{L^\infty(0,T_0;H^1(\bbr))}
+\|\psi^n\|_{L^2(0,T_0;H^2(\bbr))}\Bigr]
\le C_{T_0}.
\end{equation}

Finally, we estimate the time derivative term $\psi_t^n$ and $\phi_t^n$. By referring to \eqref{eq:psi-nondiv} and applying Sobolev's inequality,we have
\begin{equation}\label{eq:psi-time}
    \begin{aligned}
    \|\psi_t\|_{L^2(\bbr)}&\le C\|\psi_{xx}^n\|_{L^2(\bbr)}+C\|\psi_x^n\|_{L^2(\bbr)}
+C\|\phi_x^n\|_{L^2(\bbr)}\|\psi_x^n\|_{L^\infty(\bbr)}+C\|\phi^n\|_{H^1(\bbr)}+\|G^n\|_{L^2(\bbr)}\\
&\leq C(\|\psi_{xx}^n\|_{L^2(\bbr)}+\|\psi_x^n\|_{L^2(\bbr)}+\|\phi_x^n\|_{L^2(\bbr)}\|\psi_x^n\|_{L^2(\bbr)}^{1/2}\|\psi_{xx}^n\|_{L^2(\bbr)}^{1/2}+\|\phi^n\|_{H^1(\bbr)}+\|G^n\|_{L^2(\bbr)})\\
&\leq C(\|\psi_{xx}^n\|_{L^2(\bbr)}+\|\psi_x^n\|_{L^2(\bbr)}+\|\phi_x^n\|_{L^2(\bbr)}^2\|\psi_x^n\|_{L^2(\bbr)}+\|\phi^n\|_{H^1(\bbr)}+\|G^n\|_{L^2(\bbr)}).
\end{aligned}
\end{equation}
Meanwhile, \eqref{eq:perturbation-system}$_1$ directly yields
\begin{equation}\label{eq:phi-time}
\|\phi_t^n\|_{H^1(\bbr)}^2
\le C\bigl(\|\psi_x^n\|_{L^2(\bbr)}^2+\|\psi_{xx}^n\|_{L^2(\bbr)}^2+\|F^n\|_{H^1(\bbr)}^2\bigr).
\end{equation}
We recall Lemma \ref{uniform-residual} and combine \eqref{eq:no time}, \eqref{eq:psi-time} and \eqref{eq:phi-time} to reach \eqref{eq:all-uniform}.
\end{proof}

\subsection{Proof of Proposition \ref{prop:soln}}
We first prove the existence of \eqref{eq:NS} that satisfies \eqref{eq:main-conclusion} in the sense of distribution. Then, we prove its uniqueness.

\noindent\textbf{Existence. }From \eqref{eq:all-uniform} and the weak compactness of Hilbert space and the weak-* compactness of $L^\infty$, we can deduce that there exists functions $\phi$, $\psi$ and a subsequence of $(\phi^n, \psi^n)$ (without loss of generality, we assume the subsequence is itself) such that
\begin{equation}\label{eq:weak-limits}
\begin{aligned}
\phi^n&\weak\phi
&&\text{in }H^1(0,T_0;H^1(\R)),\\
\psi^n&\weak\psi
&&\text{in }\mathcal{X}(0,T_0),\\
\phi^n&\weakstar\phi,\quad\psi^n\weakstar\psi
&&\text{in }L^\infty(0,T_0;H^1(\R)).
\end{aligned}
\end{equation}
Now, we fix $I_j=(-j,j)$. Then, we verify that $(\phi^n,\psi^n)\in C([0,T_0];L^2(I_j))$. For any $s,t\in[0,T_0]$, we have
\begin{align*}
    \|\phi^n(t)-\phi^n(s)\|_{L^2(I_j)}^2
+\|\psi^n(t)-\psi^n(s)\|_{L^2(I_j)}^2&=\int_{I_j} |\phi^n(t,x)-\phi^n(s,x)|^2+|\psi^n(t,x)-\psi^n(s,x)|^2 dx\\
&= \int_{I_j}\left(\int_s^t\phi_t^n(\hat{t},x)d\hat{t}\right)^2dx+ \int_{I_j}\left(\int_s^t\psi_t^n(\hat{t},x)d\hat{t}\right)^2dx\\
&\leq |t-s|\int_{I_j}\int_0^{T_0}|\phi_t^n(\hat{t},x)|^2+|\psi_t^n(\hat{t},x)|^2 dx\\
&=|t-s|(\|\phi_t^n\|_{L^2(0,T_0;L^2(\bbr))}^2+\|\psi_t^n\|_{L^2(0,T_0;L^2(\bbr))}^2)\\
&\leq C_{T_0}^2|t-s|.
\end{align*}
Here, the meaning of $C_{T_0}$ is refer to \eqref{eq:all-uniform}. Since $H^1(I_j)\hookrightarrow\hookrightarrow L^2(I_j)$, we know that $(\phi^n(t),\psi^n(t)))\to (\phi(t),\psi(t))$ in $L^2(I_j)$ for fixed a moment $t$ and indicator $j$. Then, we use the Arzel\`a-Ascoli theorem (in Banach space) to assert that $(\phi^n,\psi^n)$ has a subsequence (without loss of generality, we still assume the subsequence is itself) that strong convergence in $C([0,T_0];L^2(I_j))$. We note that the limit is $(\wt \phi,\wt \psi)$. Since the $\phi^n\weak\phi$
in $H^1(0,T_0;H^1(\R))$ which is embedded in $ C(0,T_0;L^2(\R))$, we use the fact that the convergence of the norm implies weak convergence and the uniqueness of weak limit to obtain $(\wt \phi,\wt \psi)=(\phi,\psi)$ for fixed $j$. Then we apply a diagonal argument for $j$ to obtain
\begin{equation}\label{eq:local-C-L2}
\phi^n\to\phi,\qquad\psi^n\to\psi
\quad\text{in }C([0,T_0];L^2(I_j))\quad \forall j\geq 1.
\end{equation}
Here, we still assume the subsequence is itself.
Furthermore, we have
\[\begin{aligned}
\sup_{t\in [0,T_0]}\|\phi^n(t)-\phi^m(t)\|_{L^\infty(I_j)}^2&\leq \sup_{t\in [0,T_0]}
\|\phi^n(t)-\phi^m(t)\|_{L^2(I_j)}
\|\phi^n(t)-\phi^m(t)\|_{H^1(I_j)}\\
&\leq C_{T_0,j}\sup_{t\in [0,T_0]} 
\|\phi^n(t)-\phi^m(t)\|_{L^2(I_j)},
\end{aligned}
\]
and 
\[\begin{aligned}
\sup_{t\in [0,T_0]}\|\psi^n(t)-\psi^m(t)\|_{L^\infty(I_j)}^2&\leq \sup_{t\in [0,T_0]}
\|\psi^n(t)-\psi^m(t)\|_{L^2(I_j)}
\|\psi^n(t)-\psi^m(t)\|_{H^1(I_j)}\\
&\leq C_{T_0,j}\sup_{t\in [0,T_0]} 
\|\psi^n(t)-\psi^m(t)\|_{L^2(I_j)}.
\end{aligned}
\]
Since $H^1(0,T_0;H^1(\R))\hookrightarrow C(0,T_0;H^1(\R))\hookrightarrow C(0,T_0;L^\infty(\R))$, we know that \[(\phi^n,\psi^n)\in  C([0,T_0];L^\infty(\R))\hookrightarrow C([0,T_0];L^\infty(I_j))\] are a Cauchy sequence in $C(0,T_0;L^\infty(I_j))$. Referring to the argument as in $C([0,T_0];L^2(I_j))$, we have
\begin{equation}\label{eq:local-C-Linfty}
\phi^n\to\phi,\qquad\psi^n\to\psi
\quad\text{in}\quad C([0,T_0];L^\infty(I_j))\quad \forall j\geq 1.
\end{equation}

By applying the interpolation inequality of $H^s$,  we have
\begin{equation*}
\begin{aligned}
\int_0^{T_0}\|\psi^n-\psi^m\|_{H^1(I_j)}^2 dt
&\le C_j\sup_{t\in[0,T_0]}\|\psi^n(t)-\psi^m(t)\|_{L^2(I_j)}
\int_0^{T_0}\|\psi^n-\psi^m\|_{H^2(I_j)} dt\\
&\le C_{T_0,j}\sup_{t\in[0,T_0]}\|\psi^n(t)-\psi^m(t)\|_{L^2(I_j)}\rightarrow0.
\end{aligned}
\end{equation*}
This yields
\begin{equation}\label{eq:local-strong-H1}
    \psi^n\to\psi\quad\text{in }L^2(0,T_0;H^1(I_j)).
\end{equation}

Now, we claim that $(\phi(0),\psi(0))=(\phi_0,\psi_0)\in H^1(\bbr)$, where $\phi_0$ and $\psi_0$ are defined in Proposition \ref{prop:soln}. By the definition of $(\phi^n,\psi^n)$, we have
\[\phi^n(0)\rightarrow\phi_0
\quad\text{in}\quad H^1(\bbr).\]
However, we know that,
\[\phi^n(0)\rightarrow\phi(0)\quad\text{in each}\quad L^2(I_j),\]from \eqref{eq:local-C-L2}. This implies $(\phi(0),\psi(0))=(\phi_0,\psi_0)$ in each $L^2(I_j)$ and so $(\phi(0),\psi(0))=(\phi_0,\psi_0)$ a.e. in $\bbr$. Obviously, this yields $(\phi(0),\psi(0))\in H^1(\bbr)$.

We define
\[v=V+\phi,\quad u=U+\psi.\]
Then, we will verify that $(v,u)$ is the solution in Proposition \ref{prop:soln}. Since $v^n=V^n+\phi^n$, $u^n=U^n+\psi^n$ and $V^n=V$, $U^n=U$ on $[0,T_0]\times I_j$ when $n>j$, we have $(v^n,u^n)\rightarrow (v,u)$ uniformly on $[0,T_0]\times I_j$ from \eqref{eq:local-C-Linfty}. Since $(v^n,u^n)$ is the solution of \eqref{eq:NS}, it implies
\[v_t-u_x=0,\]
in the sense of distribution. Furthermore, since \eqref{eq:v-uniform} implies $\di \underline{\kappa}_1\leq v\leq \overline{\kappa}_1$ we know that $1/v^n\to1/v$ locally uniformly. From \eqref{eq:local-strong-H1},we know that $u_x^n\to u_x$ in $L^2((0,T_0)\times I_j)$. This yields 
\[\frac{u_x^n}{v^n}\rightarrow\frac{u_x}{v}
\quad\text{in }L^2((0,T_0)\times I_j),\]
and $p(v^n)\rightarrow p(v)$ uniformly on $[0,T_0]\times I_j$ from \eqref{eq:local-strong-H1}. So we have 
\[u_t+[p(v)]_x=\left(\frac{u_x}{v}\right)_x,\] 
in the sense of distribution.

Finally, we will verify that $(v,u)$ satisfies \eqref{eq:main-conclusion}. First, it is obvious to find
\[v-V=\phi\in H^1(0,T_0;H^1(\bbr))\hookrightarrow C([0,T_0];H^1(\bbr)),\]
Next, we have
\[u-U=\psi\in \mathcal{X}(0,T_0)\hookrightarrow C([0,T_0];H^1(\bbr)).\]
We recall that
\[\mathcal{X}(0,T_0) := H^1(0,T_0; L^2(\mathbb{R})) \cap L^2(0,T_0; H^2(\mathbb{R})).\]
So we have
\[u-U=\psi\in C([0,T_0];H^1(\bbr))\cap L^2(0,T_0; H^2(\mathbb{R})).\]
From $\psi\in\mathcal{X}(0,T_0) \subset H^1(0,T_0; L^2(\mathbb{R}))$, we have
\[u_t-U_t=\psi_t\in L^2(0,T_0;L^2(\bbr)).\]
So far, we have proved the existence, and \eqref{eq:bddab} can be directly obtained by \eqref{eq:v-uniform}  and \eqref{eq:main-conclusion}.

\noindent\textbf{Uniqueness. }Here we note that
\[r:=v_1-v_2,\quad w:=u_1-u_2.\]
Then $(r,w)$ satisfies the following system,
\begin{equation}\label{eq:uniqueness-system}
\begin{cases}
r_t=w_x,\\[2pt]
\displaystyle
w_t+[p(v_1)-p(v_2)]_x
=\left[\frac{w_x}{v_1}+(u_2)_x\left(\frac1{v_1}-\frac1{v_2}\right)\right]_x.
\end{cases}
\end{equation}
We multiply $r$ on both sides of \eqref{eq:uniqueness-system}$_1$ and integrate over $\bbr$ to obtain
\begin{equation}\label{eq:uniqueness-r}
\frac12\frac{d}{dt}\|r\|_{L^2(\bbr)}^2
=\int_{\R} r w_x dx
\le\varepsilon\|w_x\|_{L^2(\bbr)}^2+C_\varepsilon\|r\|_{L^2(\bbr)}^2.
\end{equation}
We multiply $w$ on both sides of \eqref{eq:uniqueness-system}$_2$ and integrate by part over $\bbr$ to obtain
\[
\frac12\frac{d}{dt}\|w\|_{L^2(\bbr)}^2
+\int_{\bbr}\frac{w_x^2}{v_1}\,dx=
\int_{\bbr}[p(v_1)-p(v_2)]w_x\,dx-
\int_{\bbr}(u_2)_x
\left(\frac1{v_1}-\frac1{v_2}\right)w_x\,dx.
\]
By applying Young's inequality, we have
\begin{equation}\label{eq:uniqueness-u}
    \frac{d}{dt}\|w\|_{L^2(\bbr)}^2+\|w_x\|_{L^2(\bbr)}^2\leq C(\|w\|_{L^2(\bbr)}^2+\|(u_2)_x\|_{L^\infty(\bbr)}^2\|r\|_{L^2(\bbr)}^2)
\end{equation}
Now, we take $\eps$ in \eqref{eq:uniqueness-r} sufficiently small and combine \eqref{eq:uniqueness-r}, \eqref{eq:uniqueness-u} to obtain
\begin{equation}\label{eq:uniqueness-energy}
\frac{d}{dt}\mathcal E(t)+\|w_x\|_{L^2(\bbr)}^2
\le C\bigl(1+\|(u_2)_x\|_{L^\infty(\bbr)}^2\bigr)\mathcal E(t),
\end{equation}
where $\mathcal E=\|r\|_{L^2(\bbr)}^2+\|w\|_{L^2(\bbr)}^2$. This yields 
\begin{align*}
    \mathcal E(t)&\leq \mathcal{E}(0)\exp\left(C\int_0^t 1+\|(u_2)_x(s)\|_{L^\infty(\bbr)}^2 \ ds \right)\\
    &\leq \mathcal{E}(0)\exp\left(C\int_0^t 1+\|U_x(s)\|_{L^\infty(\bbr)}^2+\|(u_2-U)_x(s)\|_{L^\infty(\bbr)}^2 \ ds \right).
\end{align*}
This implies the uniqueness.

\section{Proof of Theorem \ref{thm:main}}\label{sec:main}
\setcounter{equation}{0}
\subsection{Global in time estimates on the perturbations} 
We first prove   \eqref{ext-main} from  Theorem \ref{thm:main} by using Proposition \ref{prop:soln} and Proposition \ref{prop2} and a continuation argument.\\
Let us consider the positive constants $\delta_0, \eps_1, C_0$ of Proposition \ref{prop2}.  The constant $\delta_0$ control the maximum size of the shock and the rarefaction, and  can be chosen even smaller if needed. First, by \eqref{eq:reference} in Proposition \ref{prop:soln} and the notation \eqref{eq:decomposition}, the  functions $V,U$ especially satisfy for some $C_*>0$,
\begin{align}\label{eq:underini}
\begin{aligned}
&\sum_{\pm}\Big(
 \|V(t,\cdot)-v_\pm(t,\cdot)\|_{H^1(\bbr_\pm)}
+\|U(t,\cdot)-u_\pm(t,\cdot)\|_{H^1(\bbr_\pm)}
\Big)\\
&\leq C\left(\int_{-1}^0|(\overline{v}_{+}-\overline{v}_{-})+(q_{+}-q_{-})|^2dx+\int_{-1}^0|(q_{+})_x-(q_{-})_x|^2dx\right)^{\frac12}\\
&\quad +C\left(\int_{-1}^0|(\overline{u}_{+}-\overline{u}_{-})+(r_{+}-r_{-})|^2dx+\int_{-1}^0|(r_{+})_x-(r_{-})_x|^2dx\right)^{\frac12}\\
&\quad +C\left(\int_0^1|(\overline{v}_{+}-\overline{v}_{-})+(q_{+}-q_{-})|^2dx+\int_0^1|(q_{+})_x-(q_{-})_x|^2dx\right)^{\frac12}\\
&\quad +C\left(\int_0^1|(\overline{u}_{+}-\overline{u}_{-})+(r_{+}-r_{-})|^2dx+\int_0^1|(r_{+})_x-(r_{-})_x|^2dx\right)^{\frac12}\\
&\leq C\left(
 |\overline{v}_{+}-\overline{v}_{-}|+|\overline{u}_{+}-\overline{u}_{-}|
 +\varepsilon_{\mathrm{per}}e^{-\alpha t}\right)\\
&\leq C_*(\delta_R+\delta_S)\leq 2C_*\delta_0.
\end{aligned}
\end{align}
For simlicity, we note that
\[\overline{V}(x)=(1-\chi(x))\overline{v}_{-}+\chi(x)\overline{v}_{+},\quad \overline{U}(x)=(1-\chi(x))\overline{u}_{-}+\chi(x)\overline{u}_{+}.\]
Then, \eqref{eq:underini} together with \cite[(3.21)]{KVW2023} implies that for some $C_1>0$,
\begin{equation}\label{eq:fffest}
    \begin{aligned}
       & \|V(0,\cdot)-\wt{v}(0,\cdot)\|_{H^1(\bbr)}
+\|U(0,\cdot)-\wt{u}(0,\cdot)\|_{H^1(\bbr)}\\
&\leq \|\overline{V}-\wt v^{\mathrm{core}}\|_{H^1(\bbr)}+\|\overline{U}-\wt u^{\mathrm{core}}\|_{H^1(\bbr)}\\
&\quad+\|(s(0,\cdot)-\chi)(q_{-}(0,\cdot)-q_{+}(0,\cdot))\|_{H^1(\bbr)}+\|(s(0,\cdot)-\chi)(r_{-}(0,\cdot)-r_{+}(0,\cdot))\|_{H^1(\bbr)}\\
&\leq C(\deltar+\sqrt{\deltas})+C\eps_{\mathrm{per}}\|s(0,\cdot)-\chi\|_{H^1(\bbr)}\\
&\leq C(\deltar+\sqrt{\deltas})+C\eps_{\mathrm{per}}( \|\chi-g^R(0)\|_{H^1(\bbr)}+\|(1-g^R(0))(g^S)^{-\mathscr{X}}\|_{H^1(\bbr)})\\
&\leq C(\deltar+\sqrt{\deltas})+C\eps_{\mathrm{per}}( \|\chi-g^R(0)\|_{L^2(\bbr)}+\|(1-g^R(0))(g^S)^{-\mathscr{X}}\|_{L^2(\bbr)})\\
&\quad +C\eps_{\mathrm{per}}(\|\chi'\|_{L^2(\bbr)}
+\|g_x^R(0)\|_{L^2(\bbr)}+\|g_x^S\|_{L^2(\bbr)})\\
&\leq C(\deltar+\sqrt{\deltas})+C\eps_{\mathrm{per}}\left(1+\frac{1}{\sqrt{\deltas}}\right)+C\eps_{\mathrm{per}}\\
&\leq C(\deltar+\sqrt{\deltas}).
\end{aligned}
\end{equation}
Indeed, $\|\chi-g^R(0)\|_{L^2(\bbr)}^2$ is estimated as follows:
\[
\begin{aligned}
\|\chi-g^R(0)\|_{L^2(\bbr)}^2
&=\int_{-\infty}^{-1}|g^R(0)|^2\,dx
+\int_{-1}^{1}|\chi-g^R(0)|^2\,dx
+\int_{1}^{\infty}|1-g^R(0)|^2\,dx\\
&\le C\int_{-\infty}^{-1}e^{4x}\,dx
+2+C\int_1^\infty e^{-4x}\,dx\le C.
\end{aligned}
\]

By smallness of $\delta_0$, we observe that for any $\deltas, \deltar \in (0,\delta_0)$, 
\begin{equation}\label{10}
\frac{\frac{\eps_1}{2}-C_0 \deltar^{1/6} }{C_0+1} -C_1(\deltar+\sqrt{\deltas})-C_*(\deltar+\deltas) >0.
\end{equation}
Let $\eps_0$ be the above positive constant:
\[
\eps_0:=\eps_*-C_*(\deltar+\deltas),\quad{\rm and} \ \ \eps_*:=\frac{\frac{\eps_1}{2}-C_0 \deltar^{1/6} }{C_0+1} -C_1(\deltar+\sqrt{\deltas}),
\]
where note that $\eps_0$ can be chosen independently on $\delta_S, \delta_R$, for example, as $\eps_0=\frac{\eps_1}{4(C_0+1)}$.\\
The specific constants $\eps_0, \eps_*$ will be used to apply Propositions \ref{prop:soln} and \ref{prop2} as below.\\
Consider any initial data $(v_0,u_0)$  verifying the hypothesis \eqref{eq:i-p} of Theorem \ref{thm:main}, that is, 
\begin{equation}\label{genini}\sum_{\pm}\|(v_0,u_0)-\sum_{\pm}\|(v_0,u_0)-(\overline{v}_{\pm}+\phi_{0\pm},\overline{u}_{\pm}+\psi_{0\pm})\|_{H^3(\bbr_{\pm})} < \eps_0,\quad \text{and} \quad 
(v_0,u_0)\in H^1_{\mathrm{loc}}(\mathbb R),
\end{equation}
which together with \eqref{eq:underini} yields
\begin{align}\label{eq:inie}
\begin{aligned}
\|v_0-V(0)\|_{H^1(\bbr)} +\|u_0 -U(0)\|_{H^1(\bbr)}&\leq  \sum_{\pm}\|v_0-V(0)\|_{H^1(\bbr_\pm)} +\|u_0 -U(0)\|_{H^1(\bbr_\pm)}  \\
&\le \sum_{\pm}\Big( \|v_0-(\overline{v}_{\pm}+\phi_{0\pm})\|_{H^1(\bbr_\pm)} +  \|u_0-(\overline{u}_{\pm}+\psi_{0\pm})\|_{H^1(\bbr_\pm)}\\
&\quad+\|V(0)-v_\pm(0)\|_{H^1(\mathbb R_\pm)}
+\|U(0)-u_\pm(0)\|_{H^1(\mathbb R_\pm)}\Bigr)\\
&\leq \eps_0+C_*(\deltar+\deltas) = \eps_*.
\end{aligned}
\end{align}
Here, we have noticed that $v_{\pm}(0)=\overline{v}_{\pm}+\phi_{0\pm}$ and $u_{\pm}(0)=\overline{u}_{\pm}+\psi_{0\pm}$.
Especially, this together with Sobolev embedding implies that 
\begin{equation}\label{betv}
\|v_0-V(0)\|_{L^\infty(\bbr)} \le C\eps_*,
\end{equation}
which together with smallness of $\eps_*$ implies that
\[
\frac{v_-}{2}< v_0 < 2v_+\; \text{  on  } \bbr.
\]
 Since $\eps_*$ satisfies $0<\eps_*<\frac{\eps_1}{2}$ by \eqref{10}, Proposition \ref{prop:soln} with \eqref{eq:inie} and \eqref{betv} implies that there exists $T_0>0$ such that 
\eqref{NS-1} has a unique solution $(v,u)$ on $[0,T_0]$ satisfying
\begin{equation}\label{341}
\|v-V\|_{L^\infty(0,T_0;H^1(\bbr))} + \|u-U\|_{L^\infty(0,T_0;H^1(\bbr))} \le \frac{\eps_1}{2},
\end{equation}
and
\[
\frac{v_-}{3}< v < 3v_+,\; \text{  on  }  [0,T_0]\times \bbr.
\]
Then, by referring \cite[Page 23]{KVW2023}, we find that for all $t\in [0,T_0]$,
\begin{align*}
\begin{aligned}
&\|V-\wt v\|_{H^1(\bbr)} + \|U-\wt u\|_{H^1(\bbr)}\\
&\leq \|\overline{V}-\wt{v}^{\mathrm{core}}\|_{H^1(\bbr)} +\|\overline{U}-\wt{u}^{\mathrm{core}}\|_{H^1(\bbr)} +\|(\chi-s)(q_+-q_-)\|_{H^1(\bbr)}+\|(\chi-s)(r_{+}-r_{-})\|_{H^1(\bbr)}\\
&\leq C\sqrt{\delta_0}(1+\sqrt{t})+C\eps_{\mathrm{per}}e^{-\alpha t}\|\chi-s\|_{H^1(\bbr)}\\
& \leq C\sqrt{\delta_0}(1+\sqrt{t})+C\eps_{\mathrm{per}}e^{-\alpha t}(\|\chi-g^R\|_{H^1(\bbr)}+\|(1-g^R)(g^S)^{-\mathscr{X}}\|_{H^1(\bbr)})\\
& \leq C\sqrt{\delta_0}(1+\sqrt{t})+C\eps_{\mathrm{per}}e^{-\alpha t}(1+\|\chi-g^R\|_{L^2(\bbr)}+\|(1-g^R)(g^S)^{-\mathscr{X}}\|_{L^2(\bbr)})\\
& \leq C\sqrt{\delta_0}(1+\sqrt{t}).
\end{aligned}
\end{align*}
Indeed, $\|\chi-g^R\|_{L^2(\bbr)}$ is estimated as follows:
\[\begin{aligned}
    \|\chi-g^R\|_{L^2(\bbr)}^2&=\int_{-\infty}^{\min\{-1,\lambda_1(v_{-})t\}}|g^R(t,x)|^2 dx+\int_{\min\{-1,\lambda_1(v_{-})t\}}^1|\chi(x)-g^R(t,x)|^2dx\\
    &\quad+\int_1^\infty|1-g^R(t,x)|^2dx\\
    &\leq \int_{-\infty}^{-1}|g^R(t,x)|^2 dx+C(1+t)+\int_1^\infty|1-g^R(t,x)|^2dx\\
    &\leq C(1+t).
\end{aligned}\]

Using smallness of $\delta_0$, and choosing $T_1\in (0, T_0)$ small enough such that $C\sqrt{\delta_0}(1+\sqrt{T_1})\le \frac{\eps_1}{2}$, we have
\begin{equation}\label{342}
\|V-\wt v\|_{L^\infty(0,T_1;H^1(\bbr))} + \|U-\wt u\|_{L^\infty(0,T_1;H^1(\bbr))} \le \frac{\eps_1}{2}.
\end{equation}
Therefore, \eqref{341} and \eqref{342} imply that
\[\|v-\wt v\|_{L^\infty(0,T_1;H^1(\bbr))} + \|u-\wt u\|_{L^\infty(0,T_1;H^1(\bbr))} \le \eps_1.\]

From Proposition \ref{prop:soln} and \eqref{eq:inie}, we know that
\[v -V, u -U \in C([0,T_1];H^1(\bbr)).\]
Moreover, since $\mathscr{X}$ is absolutely continuous, we have
\[V-\wt v,u-\wt u\in  C([0,T_1];H^1(\bbr)).\]
So this yields
\[v -\wt v, u -\wt u \in C([0,T_1];H^1(\bbr)).\]

We now consider the maximal existence time:
\[
T_M := \sup \left\{ t > 0 ~ \bigg| \sup_{\tau \in [0,t]} \left( \|(v - \wt{v})(\tau, \cdot)\|_{H^1(\mathbb{R})} + \|(u - \wt{u})(\tau, \cdot)\|_{H^1(\mathbb{R})} \right) \leq \varepsilon_1 \right\}.
\]
If $T_M<\infty$, then the continuation argument implies that
\begin{equation}\label{343}
 \sup_{\tau\in[0,T_M]} \left(\|(v-\wt v)(\tau,\cdot)\|_{H^1(\bbr)} + \|(u-\wt u)(\tau,\cdot)\|_{H^1(\bbr)} \right) =\eps_1.
\end{equation}
But, since it follows from \eqref{eq:fffest} and \eqref{eq:inie} that
\[
 \|v_0-\wt v(0,\cdot)\|_{H^1(\bbr)} +\|u_0 -\wt u(0,\cdot)\|_{H^1(\bbr)} < \frac{\frac{\eps_1}{2}-C_0 \deltar^{1/6} }{C_0+1},
\]
it holds from Proposition \ref{prop2} that
\[
 \sup_{[0,T_M]} \left(\|v-\wt v\|_{H^1(\bbr)} + \|u-\wt u\|_{H^1(\bbr)} \right) \le C_0  \frac{\frac{\eps_1}{2}-C_0 \deltar^{1/6} }{C_0+1} + C_0\deltar^{1/6} \le \frac{\eps_1}{2},
\]
which contradicts the above equality \eqref{343}. 

Therefore, $T_M=\infty$, which together with Proposition \ref{prop2} implies
\begin{align}
\begin{aligned}\label{eq:fcru}
&\sup_{t>0}\big(\|v-\wt v\|_{H^1(\bbr)} +\|u-\wt u\|_{H^1(\bbr)} \big) +\sqrt{\deltas\int_0^\infty |\dot{\mathscr{X}}|^2 ds} \\
&\qquad\quad +\sqrt{\int_0^\infty \big(\mb{G}^S(U)+\mb{G}^R(U)+D(U)+D_1(U)+D_2(U) \big) ds}\\
&\quad \le C_0\left( \|v_0-\wt v(0,\cdot)\|_{H^1(\bbr)} +\|u_0 -\wt u(0,\cdot)\|_{H^1(\bbr)} \right) + C_0\deltar^{1/6} < \infty,
\end{aligned}
\end{align}
and
\begin{equation}\label{xcru}
|\dot{\mathscr{X}}(t)|\leq C_0\|(v-\wt v)(t,\cdot)\|_{L^\infty(\bbr)}, \quad t>0.
\end{equation}
In addition, since the rarefaction wave $(v^r, u^r)$ is Lipschitz continuous in $x$ for all $t>0$ and from Lemma \ref{lem:ARW}, 
we have
 \begin{align*}
&v(t,x)- \Big( v^r\left(\frac{x}{t}\right)+\wt v^S(x-\s t-\mathscr{X}(t))-v_m +\wt v^{\mathrm{per}}(t,x)\Big) \in C([0,+\infty);H^1(\bbr)),\\
& u(t,x)- \Big( u^r\left(\frac{x}{t}\right)+\wt u^S(x-\s t-\mathscr{X}(t))-u_m +\wt u^{\mathrm{per}}(t,x)\Big) \in C([0,+\infty);H^1(\bbr)).
\end{align*}
Since $(u-\wt u)_{\xi\xi}\in L^2(0,+\infty; L^2(\bbr))$ by \eqref{eq:fcru}, and $(\wt u^R)_{\xi\xi}\in L^2(0,+\infty; L^2(\bbr))$ by Lemma \ref{lem:ARW},
we have
\[
u_{xx}(t,x)-\wt u^S_{xx}(x-\s t-\mathscr{X}(t))-\wt u_{xx}^{\mathrm{per}}(t,x)\in L^2(0,+\infty; L^2(\bbr)),
\]
which implies the desired result \eqref{ext-main}.\\
Especially, since the right-hand side of \eqref{eq:fcru} is small enough, we find that (by Sobolev embedding as before)
\begin{equation}\label{vabdd}
\frac{v_-}{3}< v(t,x) < 3v_+,\quad  \forall (t,x)\in [0,\infty)\times \bbr.
\end{equation}
These and the above estimates \eqref{eq:fcru}-\eqref{xcru} are useful to prove the long-time behaviors \eqref{con}-\eqref{as} as follows.

\subsection{Time-asymptotic behavior, and end of the proof of Theorem \ref{thm:main}} We now want to prove \eqref{con} and \eqref{as}.
Consider a function $g$ defined on $(0,\infty)$ by
\[
g(\tau):=\|(v-\wt v)_\xi\|_{L^2(\bbr)}^2 +\|(u-\wt u)_\xi\|_{L^2(\bbr)}^2 .
\]
The aim is to show the classical estimate:
\begin{equation}\label{asym}
\int_0^\infty(|g(\tau)|+|g'(\tau)|)d\tau<\infty.
\end{equation}
Since
\begin{align*}
\begin{aligned}
(p(v)-p(\wt v))_\xi &= p'(v)(v-\wt v)_\xi + (\wt v)_\xi (p'(v)-p'(\wt v))\\
&=p'(v)(v-\wt v)_\xi + \big(\wt v^R_\xi + (\wt v^S_\xi)^{-\mathscr{X}}+\wt v^{\mathrm{per}} \big) (p'(v)-p'(\wt v)),
\end{aligned}
\end{align*}
the uniform bound \eqref{vabdd} with $ |\wt u^R_\xi | \sim  |\wt v^R_\xi |$ yields
\begin{equation}\label{eq:8*}
\begin{aligned}
    \|(v-\wt v)_\xi \|_{L^2(\bbr)}^2 &\le C \|(p(v)-p(\wt v))_\xi \|_{L^2(\bbr)}^2 +C\left\|\left(|\wt v^R_\xi| +| (\wt v^S_\xi)^{-\mathscr{X}}|+|\wt v^{\mathrm{per}}_\xi| \right) |v-\wt v|\right\|_{L^2(\bbr)}^2\\
    &\leq C(\mb{G}^S(U)+\mb{G}^R(U)+D(U)+\eps_{\mathrm{per}}e^{-2\alpha t}\|v-\wt v\|_{L^2(\bbr)}^2).
\end{aligned}
\end{equation}
Thus, it follows from \eqref{eq:fcru} and \eqref{eq:8*} that
\[\begin{aligned}
    \int_0^\infty |g(\tau)| d\tau&\leq C\left(\eps_{\mathrm{per}}\sup_{0\leq \tau<\infty}\|v-\wt v\|_{L^2(\bbr)}^2+\int_0^\infty \big(\mb{G}^S(U)+\mb{G}^R(U)+D(U)+D_1(U) \big) dt\right)\\
    &\leq C\left(\int_0^\infty \mb{G}^S(U)+\mb{G}^R(U)+D(U)+D_1(U)  dt+\eps_{\mathrm{per}}\eps_1^2\right)<\infty,
\end{aligned}\]
which proves the first part of \eqref{asym}. 

To show the second part of \eqref{asym}, we combine the systems \eqref{NS-1} and \eqref{eq:sws-u} as follows:
\begin{equation}\label{combt}
\begin{cases}
(v-\wt v)_\tau-\sigma(v-\wt v)_\xi -\dot{\mathscr{X}}(\tau)(\wt v^S)^{-\mathscr{X}}_\xi -(u-\wt u)_\xi =-R_1\\
\di (u-\wt u)_\tau-\sigma(u-\wt u)_\xi-\dot{\mathscr{X}}(\tau) (\wt u^S)^{-\mathscr{X}}_\xi+(p(v)-p(\wt v))_\xi=\left(\frac{u_\xi}{v} - \frac{\wt u_\xi}{\wt v}\right)_\xi -F_1 -F_2-R_2.
\end{cases}
\end{equation}
Using \eqref{combt} and the integration by parts, we have
\begin{align*}
    \int_0^\infty |g^\prime(\tau)|d\tau&=\int_0^\infty2\left|\int_\bbr (v-\wt v)_\xi(v-\wt v)_{\xi\tau} d\xi+ \int_\bbr (u-\wt u)_\xi(u-\wt u)_{\xi \tau} d\xi\right| d\tau\\
    & \leq \int_0^\infty\left| \s \int_\bbr \partial_\xi [(v_\xi-\wt v_\xi)^2] d\xi + 2\int_\bbr (v-\wt v)_\xi \left[\dot{\mathscr{X}}(\tau)(\wt v^S)^{-\mathscr{X}}_{\xi\xi} +(u-\wt u)_{\xi\xi} - (R_1)_\xi \right] d\xi\right| d\tau\\
    &\quad + \int_0^\infty\left|\s \int_\bbr \partial_\xi [(u_\xi-\wt u_\xi)^2]d\xi\right| d\tau +2\int_0^\infty\left|\int_\bbr (u-\wt u)_\xi \dot{\mathscr{X}}(\tau) (\wt u^S)^{-\mathscr{X}}_{\xi\xi} d\xi\right|d\tau \\
    &\quad +2\int_0^\infty\int_\bbr\left| (u-\wt u)_{\xi\xi} \left[-(p(v)-p(\wt v))_{\xi} +\left(\frac{u_\xi}{v} - \frac{\wt u_\xi}{\wt v}\right)_{\xi} - F_1 - F_2 -R_2\right] d\xi\right| d\tau\\
    &\le 2\int_0^\infty\int_\bbr \bigg( |(v-\wt v)_\xi | \left[ |\dot{\mathscr{X}}(\tau)| |(\wt v^S)^{-\mathscr{X}}_{\xi\xi}| +|(u-\wt u)_{\xi\xi}|+|(R_1)_\xi|\right] \\
    &\quad\quad + |(u-\wt u)_\xi | |\dot{\mathscr{X}}(\tau)| |(\wt u^S)^{-\mathscr{X}}_{\xi\xi}|  \\
    &\quad\quad+ |(u-\wt u)_{\xi\xi}| \left[|(p(v)-p(\wt v))_{\xi}| +\left|\left(\frac{u_\xi}{v} - \frac{\wt u_\xi}{\wt v}\right)_{\xi}\right| + |F_1| + |F_2| +|R_2|\right] \bigg) d\xi d\tau\\
    &\leq C\int_0^\infty \|(v-\wt v)_\xi\|_{L^2(\bbr)}^2+|\dot{\mathscr{X}}(\tau)|^2\||(\wt v^S)^{-\mathscr{X}}_{\xi\xi}\|_{L^2(\bbr)}^2+\|(u-\wt u)_{\xi\xi}\|_{L^2(\bbr)}^2+\|(R_1)_\xi\|_{L^2(\bbr)}^2\\
    &\quad +C\int_0^\infty \|(u-\wt u)_\xi \|_{L^2(\bbr)}^2+|\dot{\mathscr{X}}(\tau)|^2\|(\wt u^S)^{-\mathscr{X}}_{\xi\xi}\|_{L^2(\bbr)}^2+\|(p(v)-p(\wt v))_{\xi}\|_{L^2(\bbr)}^2 \\
    & \quad +C\int_0^\infty \int_\bbr\left[\left|\left(\frac{u_\xi}{v} - \frac{\wt u_\xi}{\wt v}\right)_{\xi}\right|^2 + |F_1|^2 + |F_2|^2+|R_2|^2\right]d\xi d\tau\\
    &\leq C\int_0^\infty \big(|\dot{\mathscr{X}}(\tau)|^2+\mathcal{G}^S(U)+\mathcal{G}^R(U)+D(U)+D_1(U)+D_2(U) \big) d\tau\\
    & \quad +C\int_0^\infty \int_\bbr\left[\left|\left(\frac{u_\xi}{v} - \frac{\wt u_\xi}{\wt v}\right)_{\xi}\right|^2 + |F_1|^2 + |F_2|^2\right]d\xi d\tau+C\eps_{\mathrm{per}}.
\end{align*}

For the last three terms above, we get further estimates as follows. \\
Using \eqref{vabdd} with Lemma \ref{lem:ASW} and Lemma \ref{lem:ARW}, one has
\begin{align*}
&\int_0^\infty \int_\bbr\Big|\Big(\frac{u_\xi}{v} - \frac{\wt u_\xi}{\wt v}\Big)_{\xi}\Big|^2d\xi d\tau \\
&=\int_0^\infty \int_{\bbr}\bigg| \frac{1}{v}\left( u -\wt u \right)_{\xi\xi}+ \wt u_{\xi\xi}\left(\frac{1}{v}-\frac{1}{\wt v }\right) -\frac{u_\xi}{v^2} \left(v -\wt v \right)_\xi -\frac{\wt v_\xi}{v^2} \left(u -\wt u \right)_\xi  -\wt v_{\xi}\wt u_{\xi} \left(\frac{1}{v^2}-\frac{1}{\wt v^2 }\right)   \bigg| ^2d\xi d\tau \\
&\le C \int_0^\infty \int_{\bbr}\Big[|\left( u -\wt u \right)_{\xi\xi}|^2 + (|(\wt u^R)_{\xi}|^2+|(\wt u^S)^{-\mathscr{X}}_{\xi}|^2+|(\wt u^{\mathrm{per}})_{\xi}|^2+|(\wt u^{\mathrm{per}})_{\xi\xi}|^2)|v-\wt v|^2 \\
&\quad +  |(u-\wt u)_\xi|^2 |\left(v -\wt v \right)_\xi|^2  +  (|(\wt u^R)_{\xi}|^2+|(\wt u^S)^{-\mathscr{X}}_{\xi}|^2+|(\wt u^{\mathrm{per}})_{\xi}|^2) |\left(v -\wt v \right)_\xi|^2\\
&\quad +(|(\wt v^R)_{\xi}|^2+|(\wt v^S)^{-\mathscr{X}}_{\xi}|^2+|(\wt v^{\mathrm{per}})_{\xi}|^2) |\left(u -\wt u \right)_\xi|^2
\Big]d\xi d\tau.
\end{align*}
Then, using \eqref{maingood}, we have
\begin{align*}
\int_0^\infty \int_{\bbr}\Big|\Big(\frac{u_\xi}{v} - \frac{\wt u_\xi}{\wt v}\Big)_{\xi}\Big|^2d\xi d\tau &\le C\int_0^\infty \Big(\mb{G}^S(U)+\mb{G}^R(U)+D(U)+D_1(U)+D_2(U)\Big)d\tau\\
&\quad + C\eps_{\mathrm{per}}^2\int_0^\infty e^{-2\alpha \tau}(\|(v-\wt v)_\xi\|_{L^2(\mathbb{R})}^2+\|(u -\wt u)_\xi\|_{L^2(\mathbb{R})}^2)d\tau\\
&\quad + C\int_0^\infty\|(u -\wt u)_\xi\|_{L^\infty(\mathbb{R})}^2\|(v-\wt v)_\xi\|_{L^2(\mathbb{R})}^2  d\tau\\
&\le C\int_0^\infty \Big(\mb{G}^S(U)+\mb{G}^R(U)+D(U)+D_1(U)+D_2(U)\Big)d\tau\\
&\quad + C\eps_{\mathrm{per}}^2 + C\int_0^\infty\|(u -\wt u)_\xi\|_{L^2(\mathbb{R})}\|(u -\wt u)_{\xi\xi}\|_{L^2(\mathbb{R})}\|(v-\wt v)_\xi\|_{L^2(\mathbb{R})}^2  d\tau\\
&\le C\int_0^\infty \Big(\mb{G}^S(U)+\mb{G}^R(U)+D(U)+D_1(U)+D_2(U)\Big)d\tau\\
&\quad + C\eps_{\mathrm{per}}^2 + C\int_0^\infty\|(u -\wt u)_\xi\|_{L^2(\mathbb{R})}^2+\|(u -\wt u)_{\xi\xi}\|_{L^2(\mathbb{R})}^2 d\tau\\
&\le C\int_0^\infty \Big(\mb{G}^S(U)+\mb{G}^R(U)+D(U)+D_1(U)+D_2(U)\Big)d\tau + C\eps_{\mathrm{per}}^2 .
\end{align*}
Similarly, using Lemma \ref{lem:ASW} and Lemma \ref{lem:ARW} with recalling $\wt{v}^{\mathrm{core}}=\wt v^R+(\wt v^S)^{-\mathscr{X}} -v_m$, we have
\begin{align*}
\begin{aligned}
\int_0^\infty \int_{\bbr}|F_1|^2d\xi d\tau&=\int_0^\infty \int_\bbr\Big|\Big(\frac{ ({\wt u}^S_\xi)^{-\mathscr{X}} }{ ({\wt v}^S)^{-\mathscr{X}}}\Big)_\xi  - \left(\frac{(\wt{u}^{\mathrm{core}})_\xi}{\wt{v}^{\mathrm{core}}} \right)_\xi \Big|^2d\xi d\tau \\
&\le C\int_0^\infty \int_\bbr\bigg( |(\wt u^R)_{\xi\xi}|+|(\wt u^R)_{\xi}| |(\wt v^R)_{\xi}|  +( |(\wt u^S)^{-\mathscr{X}}_{\xi\xi}|+|(\wt u^S)^{-\mathscr{X}}_{\xi}||(\wt v^S)^{-\mathscr{X}}_{\xi}|) |\wt v^R-v_m| \\
&\quad\quad+|(\wt u^R)_\xi | |(\wt v^S)^{-\mathscr{X}}_\xi | +|(\wt v^R)_\xi | |(\wt u^S)^{-\mathscr{X}}_\xi | \bigg)^2d\xi d\tau\\
& \le C\int_0^\infty \left(\|(\wt u^R)_{\xi\xi}\|_{L^2(\bbr)}^2 + \|(\wt u^R)_{\xi}\|_{L^4(\bbr)}^4 + \||(\wt v^S)^{-\mathscr{X}}_{\xi}| |\wt v^R-v_m| +|(\wt v^R)_\xi | |(\wt u^S)^{-\mathscr{X}}_\xi | \|_{L^2(\bbr)}^2 \right) d\tau,\\
\end{aligned}
\end{align*}
and 
\begin{align*}
\int_0^\infty \int_\bbr|F_2|^2d\xi d\tau &=\int_0^\infty \int_\bbr\left| \big[p(\wt{v}^{\mathrm{core}})-p(\wt v^R)-p\big((\wt v^S)^{-\mathscr{X}}\big)\big]_\xi \right|^2d\xi d\tau \\
& \le C\int_0^\infty \| |\wt v^R_\xi| |(\wt v^S)^{-\mathscr{X}}-v_m| +|(\wt v^S)^{-\mathscr{X}}_\xi|  |\wt v^R -v_m| \|_{L^2(\bbr)}^2 d\tau .
\end{align*}
Notice that the right-hand sides above are finite by Lemma \ref{lem:ASW} and Lemma \ref{lem:ARW}. Thus, the above estimates with \eqref{eq:fcru} imply the proof of the second part of \eqref{asym}. 

Therefore, we have \eqref{asym}, which implies
\[
\lim_{\tau\rightarrow+\infty} \big(\|(v-\wt v)_\xi\|_{L^2(\bbr)}^2 +\|(u-\wt u)_\xi\|_{L^2(\bbr)}^2 \big) =0.
\]
This together with the interpolation inequality and \eqref{eq:fcru} implies
\begin{equation}\label{asym-b}
\lim_{\tau\rightarrow+\infty} \big(\|v-\wt v\|_{L^\infty(\bbr)} +\|u-\wt u\|_{L^\infty (\bbr)} \big) =0,
\end{equation}
which together with Lemma \ref{lem:ARW} (5) implies \eqref{con}. In addition, by \eqref{xcru}, \eqref{asym-b} and the Cauchy-Schwarz inequality, we have for any $S>0$ and $t>S$,
\[\frac{|\mathscr X(t)|}{\sqrt t}
\le\frac{|\mathscr X(S)|}{\sqrt t}
+\frac1{\sqrt t}\int_S^t|\dot{\mathscr X}(s)|\,ds\le\frac{|\mathscr X(S)|}{\sqrt t}
+\left(\int_S^\infty|\dot{\mathscr X}(s)|^2\,ds\right)^{1/2}.\]
By applying $\di\int_0^\infty|\dot{\mathscr X}(s)|^2\,ds<\infty$, we set $t\to\infty$ and then set $S\to \infty$ to obtain
\[\lim_{t\to \infty }\frac{\mathscr X(t)}{\sqrt t}=0.\]
Furthermore, we have
\[|\dot{\mathscr{X}}(t)|\leq C_0\|(v-\wt v)(t,\cdot)\|_{L^\infty(\bbr)} \rightarrow 0\quad {\rm as}\quad t\rightarrow +\infty,\]
which proves \eqref{as}. Thus, we complete the proof of Theorem \ref{thm:main}.

\section{Conclusion}
We have proved the global existence and asymptotic stability of solutions near a composite rarefaction-shock wave under small periodic far-field perturbations. The solution converges to the corresponding rarefaction wave and shifted viscous shock as $t \to \infty$, with the shift velocity tending to zero. Compared with \cite{KVW2023}, the present result allows spatial oscillations in the initial far fields.

This is also the first time that $a$-contraction method is applied to process the Cauchy problem with periodic initial data. The main contributions are the construction of the ansatz \eqref{eq:ansatz-v}-\eqref{eq:ansatz-u} and its effective-velocity counterpart \eqref{eq:ansatz-h}, the control of the resulting residuals within the weighted relative entropy estimates, and the establishment of local strong solutions under periodic far-field conditions.

\medskip
	\indent
{\bf Declaration on the use of AI:} ChatGPT (OpenAI) and Deepseek Harness (Deepseek) provided auxiliary assistance during the development of this work. The author led the research and takes full responsibility for all the mathematical derivations, results, and conclusions presented in this paper.

\medskip
	\indent
{\bf Acknowledgements:} The author thanks Professor Feimin Huang for his inspiring discussions and Professor Tianhong Li for her helpful suggestions on the manuscript.

\appendix
\section{Proof of Lemma \ref{interaction}}\label{apd:A}
First, by \eqref{dxbound} with \eqref{smp1}, it holds that
$$
|\dot{\mathscr{X}}(\tau)|\leq C\eps_1,\qquad 0\le \tau\le T,
$$
which together with $\mathscr{X}(0)=0$ yields
$$
|\mathscr{X}(\tau)|\leq C\eps_1 \tau,\qquad 0\le \tau\le T.
$$
Let us take $\eps_1$ so small such that the above bound is less than $ \frac{\s \tau}{4}$, that is,
\[
C\eps_1\tau < \frac{\s \tau}{4}.
\]
Then, since
\begin{align*}
\forall \xi<-\frac{\s \tau}{2},\quad & \xi-\mathscr{X}(\tau) < -\frac{\s \tau}{2} +C\eps_1 \tau <-\frac{\s \tau}{4}<0 \quad\mbox{and} \\
&| \xi-\mathscr{X}(\tau)| \ge |\xi| -|\mathscr{X}(\tau)| > \frac{\s \tau}{2} -C\eps_1 \tau > \frac{\s \tau}{4},
\end{align*}
it holds from Lemma \ref{lem:ASW} that
\begin{align*}
\forall \xi<-\frac{\s \tau}{2},\quad |\wt v^S(\xi-\mathscr{X}(\tau)) -v_m | &\le C\deltas e^{-C\deltas |\xi -\mathscr{X}(\tau)|} \\
&\le C\deltas \exp\left(-\frac{C\deltas |\xi -\mathscr{X}(\tau)|}{2} \right) \exp\left(-\frac{C\deltas \s \tau}{8} \right) .
\end{align*}
Likewise, by Lemma \ref{lem:ASW},
\begin{align*}
\forall \xi<-\frac{\s \tau}{2},\quad |\partial_\xi \wt v^S(\xi-\mathscr{X}(\tau))| &\le C\deltas^2 e^{-C\deltas |\xi -\mathscr{X}(\tau)|} \\
&\le C\deltas^2 \exp\left(-\frac{C\deltas |\xi -\mathscr{X}(\tau)|}{2} \right) \exp\left(-\frac{C\deltas \s \tau}{8} \right) .
\end{align*}
On the other hand, since
\[
\forall \xi\ge -\frac{\s \tau}{2},\quad x=\xi+\s \tau \ge \frac{\s \tau}{2} \ge 0, 
\]
it holds from Lemma \ref{lem:ARW} that
\[
\forall \xi\ge -\frac{\s \tau}{2},\quad |\wt v^R(\tau,\xi+\s \tau) -v_m | + |\partial_\xi \wt v^R(\tau,\xi+\s \tau)| \le C\deltar e^{-2( |\xi+\s \tau| + |\lambda_1(v_m)| t )},
\] 
where note that $|\lambda_1(v_m)|>0$ is $O(1)$-constant, since $\frac{v_{+}}{2}\le v_m\le v_{+}$.\\
Therefore, using the above estimates together with the bounds: (by Lemmas \ref{lem:ASW} and \ref{lem:ARW})
\begin{align*}
\forall \xi,\quad & |\wt v^R(\tau,\xi+\s \tau) -v_m | + |\partial_\xi \wt v^R(\tau,\xi+\s \tau)| \le C\deltar,\\
& |\wt v^S(\xi-\mathscr{X}(\tau)) -v_m | \le C\deltas,\qquad |\partial_\xi \wt v^S(\xi-\mathscr{X}(\tau))|  \le C\deltas^2,\\
& \|\partial_\xi \wt v^R(\tau,\cdot+\s \tau)\|_{L^1(\bbr)} \le C\deltar,\quad\forall t,
\end{align*}
we have
\begin{align*}
\big|(\wt v^S)^{-\mathscr{X}}_{\xi}\big| \big(|\wt v^R-v_m| + |\wt v^R_\xi |\big)  \le   \begin{cases}
    \displaystyle C\deltar\deltas^2 e^{-C\deltas |\xi-\mathscr{X}(\tau)|} e^{-C \deltas \tau},\quad \mbox{if } \xi<-\frac{\s \tau}{2}, \\
    \displaystyle C\deltar\deltas^2 e^{-C |\xi+\s \tau|} e^{-C t},\qquad \mbox{if } \xi\ge -\frac{\s \tau}{2},
  \end{cases}
\end{align*}
and
\begin{align*}
|\wt v^R_\xi| |(\wt v^S)^{-\mathscr{X}}-v_m| \le   \begin{cases}
    \displaystyle C|\wt v^R_\xi| \deltas e^{-C\deltas |\xi-\mathscr{X}(\tau)|} e^{-C \deltas \tau},\quad \mbox{if } \xi<-\frac{\s \tau}{2}, \\
    \displaystyle C\deltar\deltas e^{-C |\xi+\s \tau|} e^{-C t},\qquad \mbox{if } \xi\ge -\frac{\s \tau}{2}.
  \end{cases}
\end{align*}
Hence, this with the smallness of $\deltas$ implies that 
\begin{align*}
\int_\bbr \Big|\big|(\wt v^S)^{-\mathscr{X}}_{\xi}\big| \big(|\wt v^R-v_m| + |\wt v^R_\xi |\big)\Big| d\xi &\le C\deltar \deltas e^{-C \deltas \tau} \int_\bbr \deltas \left(  e^{-C\deltas |\xi-\mathscr{X}(\tau)|} +   e^{-C |\xi+\s \tau|}   \right) d\xi \\
&\le C\deltar \deltas e^{-C \deltas \tau},
\end{align*}
\begin{align*}
\int_\bbr \Big|\big|(\wt v^S)^{-\mathscr{X}}_{\xi}\big| \big(|\wt v^R-v_m| + |\wt v^R_\xi |\big)\Big|^2 d\xi &\le C\deltar^2 \deltas^3 e^{-C \deltas \tau} \int_\bbr \deltas \left(  e^{-C\deltas |\xi-\mathscr{X}(\tau)|} +   e^{-C |\xi+\s \tau|}   \right) d\xi \\
&\le C\deltar^2 \deltas^3 e^{-C \deltas \tau},
\end{align*}
and
\begin{align*}
\int_\bbr |\wt v^R_\xi|^2 |(\wt v^S)^{-\mathscr{X}}-v_m|^2 d\xi 
&\le C\deltar\deltas^2 e^{-C\deltas \tau} \int_{\bbr} |\wt v^R_\xi| d\xi +C\deltar^2\deltas^2 e^{-C\tau} \int_{\bbr} e^{-C |\xi+\s \tau|}  d\xi  \\
&\le C\deltar^2 \deltas^2 e^{-C \deltas \tau}.
\end{align*}

\section{Proof of Lemma \ref{lem-sharp}}\label{apd:B}
\noindent$\bullet$ {\bf Estimate on $\di -\frac{\deltas}{2M} |\dot{\mathscr{X}}|^2$ :}
First, to estimate the term $\di-\frac{\deltas}{2M} |\dot{\mathscr{X}}|^2$, we will estimate $\mathcal{Y}_1, \mathcal{Y}_2$ due to \eqref{defxy}.\\
By the change of variable, we have
\[
\mathcal{Y}_1=-\frac{\deltas}{\s^2}\int_0^1 a w dy.
\]
Using \eqref{sm1} and $|a-1|\le \lambda$, we have
\begin{equation}\label{y1}
\left|\mathcal{Y}_1 + \frac{\deltas}{\s_m^2}\int_0^1 w dy \right| \le C\deltas (\lambda+\delta_0) \int_0^1|w| dy.
\end{equation}

For 
\[
\mathcal{Y}_2 = -\int_{\bbr}a p(\wt v^S)_\xi (v-\wt v^{\mathscr{X}}) d\xi = \deltas\int_0^1 a (v-\wt v^{\mathscr{X}}) dy,
\] 
by considering $v=p(v)^{-\frac1\gamma}$, it follows from \eqref{smpressure} and \eqref{sm2} that
\begin{align*}
\left| v-\wt v^{\mathscr{X}} +\frac{w}{\s_m^2} \right|&=\left| v-\wt v^{\mathscr{X}} +\frac{1}{\s_m^2}(p(v)-p(\wt v^{\mathscr{X}})) \right|\\
    &\leq \left|v-\wt v^{\mathscr{X}}+\frac{p(\wt v^{\mathscr{X}})^{-\frac{1}{\gamma}-1}}{\gamma} (p(v)-p(\wt v^{\mathscr{X}}) )\right|+\left|\left(\frac{1}{\s_m^2}-\frac{p(\wt v^{\mathscr{X}})^{-\frac{1}{\gamma}-1}}{\gamma}\right) (p(v)-p(\wt v^{\mathscr{X}}) )\right|\\
    &\leq C|p(v)-p(\wt v^{\mathscr{X}})|^2+C\delta_0 |p(v)-p(\wt v^{\mathscr{X}})|\\
    &\le C(\delta_0+\eps_1)|p(v)-p(\wt v^{\mathscr{X}})|=C(\delta_0+\eps_1)|w|.
\end{align*}
This implies
\begin{equation}\label{y2}
\begin{aligned}
    \left|\mathcal{Y}_2 + \frac{\deltas}{\s_m^2}\int_0^1 w dy \right|&=\left|\deltas\int_0^1a(v-\wt v^{\mathscr{X}})+\frac{w}{\s_m^2}dy\right|\\
    &\leq \deltas\left(\int_0^1|a-1|\cdot|v-\wt v^{\mathscr{X}}|dy+\int_0^1 \left|v-\wt v^{\mathscr{X}} +\frac{w}{\s_m^2} \right|dy\right)\\
    &\le C\deltas (\lambda+\delta_0+\eps_1)\int_0^1|w| dy.
\end{aligned}
\end{equation}
Therefore, by \eqref{defxy}, \eqref{y1} and \eqref{y2}, we have
\[
\left| \dot{\mathscr{X}} -\frac{2M}{\s_m^2} \int_0^1 w dy\right| = \left| \sum_{i=1}^2\frac{M}{\deltas} \left(\mathcal{Y}_i + \frac{\deltas}{\s_m^2}\int_0^1 w dy \right) \right| \le C (\lambda+\delta_0+\eps_1)\int_0^1|w| dy,
\]
which yields
\[
\left( \left|\frac{2M}{\s_m^2} \int_0^1 w dy\right| - |\dot{\mathscr{X}} | \right)^2 \le  C(\lambda+\delta_0+\eps_1)^2 \int_0^1|w|^2 dy.
\]
This and the algebraic inequality $\frac{p^2}{2}-q^2 \le (p-q)^2$ for all $p,q\ge 0$ imply
\[
\frac{2M^2}{\s_m^4} \left(\int_0^1 w dy\right)^2 - |\dot{\mathscr{X}}|^2 \le  C(\lambda+\delta_0+\eps_1)^2 \int_0^1|w|^2 dy.
\]
Thus,
\begin{equation}\label{gxest}
-\frac{\deltas}{2M} |\dot{\mathscr{X}}|^2 \le -\frac{M\deltas}{\s_m^4} \left(\int_0^1 w dy\right)^2 +C\delta_S(\lambda+\delta_0+\eps_1)^2 \int_0^1|w|^2 dy.
\end{equation}
\noindent$\bullet$ {\bf Change of variable for $\mathcal{B}_1, \mathcal{B}_2$ :}
By the change of variable, we have
\[
\mathcal{B}_1 =\frac{\lambda}{2\s}\int_0^1 w^2 dy,
\]
which together with \eqref{sm1} yields
\begin{equation}\label{b1s}
\mathcal{B}_1\le \frac{\lambda}{2\s_m}\int_0^1 w^2 dy + C\lambda\deltas \int_0^1 w^2 dy.
\end{equation}
For $\mathcal{B}_2$, using $(\wt v^S)_\xi =p(\wt v^S)_\xi/p'(\wt v^S)$ and  the change of variable, we have
\[
\mathcal{B}_2 = \s \deltas \int_0^1 (1+\lambda y)\frac{1}{|p'(\wt v^S)|} p(v|\wt v^{\mathscr{X}}) dy.
\]
Using \eqref{p-est1} with \eqref{smpressure}, we have
\begin{equation}\label{b2s}
\mathcal{B}_2 \le \s \deltas(1+\lambda) \int_0^1 \left(\frac{1}{|p'(\wt v^S)|}  \left(\frac{\gamma+1}{2\gamma p(\wt v^{\mathscr{X}})} + C\eps_1\right) |p(v)-p(\wt v^{\mathscr{X}})|^2 \right) dy,
\end{equation}
which together with \eqref{sm1}-\eqref{sm2} yields
\[
\mathcal{B}_2 \le \deltas  \alpha_m (1+C(\delta_0+\lambda+\eps_1)) \int_0^1 w^2 dy.
\]
\noindent$\bullet$ {\bf Change of variable for $\mathcal{G}_2$ :}
For $\mathcal{G}_2$, we first use \eqref{Q-est11} with \eqref{smpressure} to split it into two parts:
\begin{align}
\begin{aligned} \label{ig2}
\mathcal{G}_2 &\ge \sigma \int_\bbr  a_\xi  \frac{p(\wt v^{\mathscr{X}})^{-\frac{1}{\gamma}-1}}{2\gamma}|p(v)-p(\wt v^{\mathscr{X}})|^2 d\xi -\sigma  \int_\bbr  a_\xi \frac{1+\gamma}{3\gamma^2} p(\wt v^{\mathscr{X}})^{-\frac{1}{\gamma}-2}(p(v)-p(\wt v^{\mathscr{X}}))^3  d\xi\\
&=\underbrace{ \sigma \int_\bbr  a_\xi  \frac{p(\wt v^S)^{-\frac{1}{\gamma}-1}}{2\gamma}|p(v)-p(\wt v^{\mathscr{X}})|^2 d\xi }_{=:\mathcal{G}_2} -\sigma  \int_\bbr  a_\xi \frac{1+\gamma}{3\gamma^2} p(\wt v^{\mathscr{X}})^{-\frac{1}{\gamma}-2}(p(v)-p(\wt v^{\mathscr{X}}))^3  d\xi
\\
&\quad + \frac{\s}{2\gamma} \int_\bbr  a_\xi  \left(p(\wt v^{\mathscr{X}})^{-\frac{1}{\gamma}-1} - p(\wt v^S)^{-\frac{1}{\gamma}-1} \right) |p(v)-p(\wt v^{\mathscr{X}})|^2 d\xi.
\end{aligned}
\end{align}
We only do the change of variable for the good term $\mathcal{G}_2$ as follows: by \eqref{sm1}-\eqref{sm2} and the change of variable,
\[
\mathcal{G}_2 \ge  \frac{1}{2\s_m}  (1 -C\deltas)  \int_\bbr  a_\xi |p(v)-p(\wt v^{\mathscr{X}})|^2 d\xi = \frac{\lambda}{2\s_m}  (1 -C\deltas) \int_0^1 w^2 dy.
\]
This and \eqref{b1s} yield
\begin{equation}\label{b1-g2}
\mathcal{B}_1 -\mathcal{G}_2 \le C \lambda \deltas  \int_0^1 w^2 dy.
\end{equation}
\noindent$\bullet$ {\bf Change of variable for $\mathcal{D}$ :}
First, using $a\ge 1$ and the change of variable, we have
\[
\mathcal{D}\ge  \int_\bbr \frac{1}{\gamma p(v)} |\partial_\xi \big(p(v)-p(\wt v^{\mathscr{X}})\big)|^2 d\xi = \int_0^1 |\partial_y w|^2 \frac{1}{\gamma p(v)} \Big(\frac{dy}{d\xi}\Big) dy.
\]
Integrating \eqref{hVS} over $(-\infty,\xi]$ yields
\[
(\ln \wt v^S)_\xi = -\s (\wt v^S -v_m) - \frac{p(\wt v^S)-p(v_m)}{\s}.
\]
Since
\[
\deltas  \frac{1}{\gamma p(\wt v^S)} \Big(\frac{dy}{d\xi}\Big) =  \frac{-p(\wt v^S)_\xi}{\gamma p(\wt v^S)} =(\ln \wt v^S)_\xi,
\]
we have
\begin{align*}
\begin{aligned}
\deltas  \frac{1}{\gamma p(\wt v^S)} \Big(\frac{dy}{d\xi}\Big) &=-\s (\wt v^S -v_m) - \frac{p(\wt v^S)-p(v_m)}{\s}\\
&=-\frac{1}{\s}\left( \s^2(\wt v^S -v_m) + (p(\wt v^S)-p(v_m)) \right),
\end{aligned}
\end{align*}
which together with $\s^2=\frac{p(v_m)-p(v_{+})}{v_{+}-v_m}$ yields
\begin{align*}
\begin{aligned}
\deltas  \frac{1}{\gamma p(\wt v^S)} \Big(\frac{dy}{d\xi}\Big)
&=-\frac{1}{\s(v_{+} -v_m)}\left( (p(v_m)-p(v_{+})) (\wt v^S -v_m) + (v_{+}-v_m)(p(\wt v^S)-p(v_m)) \right)\\
&=-\frac{1}{\s(v_{+} -v_m)}\bigg( (p(\wt v^S)-p(v_{+})) (\wt v^S -v_m) +  (\wt v^S -v_m) (p(v_m)-p(\wt v^S)) \\
&\qquad +  (\wt v^S- v_m ) (p(\wt v^S)-p(v_m)) + (v_{+}- \wt v^S)(p(\wt v^S)-p(v_m)) \bigg) \\
&=-\frac{1}{\s(v_{+} -v_m)}\left( (p(\wt v^S)-p(v_{+})) (\wt v^S -v_m) + (v_{+}- \wt v^S)(p(\wt v^S)-p(v_m)) \right).
\end{aligned}
\end{align*}
Since $y=\frac{p(v_m)-p(\wt v^S)}{\deltas}$ and $1-y=\frac{p(\wt v^S)-p(v_{+})}{\deltas}$,
\[
\frac{1}{y(1-y)}  \frac{1}{\gamma p(\wt v^S)} \Big(\frac{dy}{d\xi}\Big) =\frac{\deltas}{\s(v_{+}-v_m)}\left( \frac{v_m-\wt v^S}{p(v_m)-p(\wt v^S)}-\frac{v_{+}-\wt v^S}{p(v_{+})-p(\wt v^S)} \right).
\]
Since the right-hand side above is the same as the one in the proofs of \cite[Lemma 3.1]{Kang-V-NS17}), we have
\[
\left| \frac{1}{y(1-y)}  \frac{1}{\gamma p(\wt v^S)} \Big(\frac{dy}{d\xi}\Big) -\frac{\deltas p''(v_m)}{2|p'(v_m)|^2 \s_m} \right|\leq C\deltas^2.
\]
In addition, since \eqref{smpressure} yields $C^{-1}\le p(v)\le C$ and
\[
\left|\frac{p(\wt v^S)}{p(v)} -1 \right| \le C |\wt v^S -v| \le  C (|\wt v^S -\wt v| +|\wt v - v| ) \le C(\delta_0 + \eps_1),
\]
we have
\begin{eqnarray*}
\mathcal{D}&\ge&  \int_0^1 |\partial_y w|^2\frac{p(\wt v^S)}{p(v)} \frac{1}{\gamma p(\wt v^S)} \Big(\frac{dy}{d\xi}\Big) dy\\
&\ge& (1-C\delta_0 -C\eps_1) \left(\frac{\deltas p''(v_m)}{2|p'(v_m)|^2 \s_m} -C\deltas^2 \right)   \int_0^1y(1-y)  |\partial_y w|^2  \, dy.
\end{eqnarray*}
Since 
\[
\frac{p''(v_m)}{2|p'(v_m)|^2 \s_m} =\frac{\gamma+1}{2\gamma\s_m p(v_m)} =\alpha_m,
\]
we have
\[
\mathcal{D}\ge \deltas\alpha_m(1-C(\delta_0+\eps_1))  \int_0^1y(1-y)  |\partial_y w|^2 dy.
\]
\noindent$\bullet$ {\bf Conclusion :}
First, by \eqref{b2s}, \eqref{b1-g2} and the above estimates, we have
\[
\begin{array}{ll}
\di \mathcal{B}_1+\mathcal{B}_2 -\mathcal{G}_2 -\frac{3}{4}\mathcal{D}\\
\di \le  \deltas\alpha_m \left( (1+C(\delta_0+\lambda+\eps_1)) \int_0^1 w^2 dy -\frac34(1-C(\delta_0+\eps_1))  \int_0^1y(1-y)  |\partial_y w|^2 dy \right),
 \end{array}
\]
which together with the smallness of $\lambda,\delta_0,\eps_1$ yields
\[
\mathcal{B}_1+\mathcal{B}_2 -\mathcal{G}_2 -\frac{3}{4}\mathcal{D}\le \deltas\alpha_m \left( \frac98 \int_0^1 w^2 dy -\frac58  \int_0^1y(1-y)  |\partial_y w|^2 dy \right).
\]
Using Lemma \ref{lem-poin} and the fact that for $\bar w:=\int_0^1 w dy$,
\[
\int_0^1 |w-\bar w|^2 dy = \int_0^1w^2 dy -{\bar w}^2,
\]
we have
\[
 \mathcal{B}_1+\mathcal{B}_2 -\mathcal{G}_2 -\frac{3}{4}\mathcal{D} \le -\frac{\deltas\alpha_m}{8}  \int_0^1 w^2 dy +\frac{5\deltas\alpha_m}{4}  \left(\int_0^1 w dy\right)^2.
\]
Since the specific $O(1)$-constant $M$ satisfies
\begin{equation}\label{definitionM}
M=\frac{5}{4}\s_m^4\alpha_m,
\end{equation}
it holds from \eqref{gxest} and \eqref{ig2} that
\begin{align*}
\begin{aligned}
&-\frac{\deltas}{2M} |\dot{\mathscr{X}}|^2 + \mathcal{B}_1+\mathcal{B}_2 -\mathcal{G}_2 -\frac{3}{4}\mathcal{D} \\
&\quad\le -\frac{\alpha_m}{16}  \int_0^1 w^2 \deltas dy 
+\sigma  \int_\bbr  a_\xi \frac{1+\gamma}{3\gamma^2} p(\wt v^{\mathscr{X}})^{-\frac{1}{\gamma}-2}(p(v)-p(\wt v^{\mathscr{X}}))^3  d\xi\\
&\qquad-\frac{\s}{2\gamma} \int_\bbr  a_\xi  \left(p(\wt v^{\mathscr{X}})^{-\frac{1}{\gamma}-1} - p(\wt v^S)^{-\frac{1}{\gamma}-1} \right) |p(v)-p(\wt v^{\mathscr{X}})|^2 d\xi ,
\end{aligned}
\end{align*}
which implies the desired estimate. Indeed, by the mean value theorem,
\begin{align*}
\Big|p(\wt v^{\mathscr{X}})^{-\frac{1}{\gamma}-1}-p(\wt v^S)^{-\frac{1}{\gamma}-1}\Big|
&\le C\big|\wt v^{\mathscr{X}}-\wt v^S\big|
\le C\Big(\big|(\wt v^R)^{\mathscr{X}}-v_m\big|+\big|(\wt v^{\mathrm{per}})^{\mathscr{X}}\big|\Big),
\end{align*}
so that the last term is bounded by
\[
C\int_\bbr |a_\xi|\big|(\wt v^R)^{\mathscr{X}}-v_m\big||w|^2d\xi
+C\eps_{\mathrm{per}}e^{-\alpha t}\int_\bbr |a_\xi||w|^2d\xi ,
\]
which gives the last two terms of \eqref{sharp-eq}.


\begin{thebibliography}{99}
\setlength{\itemsep}{2pt}

\bibitem{BlochasCheng2026}
P. Blochas, J. Cheng, Viscous destabilization for large shocks of conservation laws,
\emph{SIAM J. Math. Anal.} \textbf{58} (2026), 4691--4722.

\bibitem{ChangHeMa2024}
L. Chang, L. He, J. Ma,
Stability of strong viscous shock wave under periodic perturbation for 1-D isentropic Navier-Stokes system in the half space,
\emph{J. Differential Equations} \textbf{396} (2024), 68--101.

\bibitem{ChenLi2024}
Z. Chen, Y. Li, Asymptotic stability of the rarefaction wave to one-dimensional compressible Navier-Stokes-Korteweg equations under space-periodic perturbations,
\emph{Discrete Contin. Dyn. Syst. Ser. B} \textbf{29} (2024), 4328--4344.

\bibitem{CKKV2020}
K. Choi, M. J. Kang, Y. Kwon, et.al,
Contraction for large perturbations of traveling waves in a hyperbolic-parabolic system arising from a chemotaxis model,
\emph{Math. Models Methods Appl. Sci.} \textbf{30} (2020), no. 2, 387-437.

\bibitem{Evans2010}
L. C. Evans,
\emph{Partial Differential Equations}, 2nd ed.,
Graduate Studies in Mathematics, Vol. 19,
American Mathematical Society, Providence, RI, 2010.

\bibitem{GKV2023}
W. M. Golding, S. G. Krupa, and A. F. Vasseur,
Sharp 
a
a-contraction estimates for small extremal shocks,
\emph{J. Hyperbolic Differ. Equ.} \textbf{20} (2023), 541--602.

\bibitem{Goodman1986}
J. Goodman, Nonlinear asymptotic stability of viscous shock profiles for conservation laws, \emph{Arch. Ration. Mech. Anal.} \textbf{95} (1986), 325-344.

\bibitem{HKK2023}
S. Han, M. J. Kang, J. Kim, Large-time behavior of composite waves of viscous shocks for the barotropic Navier-Stokes equations, \emph{SIAM J. Math. Anal.} \textbf{55} (2023), 5526-5574.

\bibitem{HanEtAl2026}
S. Han, M. J. Kang, J. Kim, et.al, Convergence to superposition of boundary layer, rarefaction and shock for the inflow problem of the 1D Navier-Stokes equations,
\emph{Comm. Math. Phys.} \textbf{407} (2026), Article 79.

\bibitem{HY2021}
F. Huang, Q. Yuan,
Stability of large-amplitude viscous shock under periodic perturbation for
1-d isentropic Navier-Stokes equations,
\emph{Comm.\ Math.\ Phys.} \textbf{387} (2021), 1655--1679.

\bibitem{HXY22}
F. Huang, L. Xu, Q. Yuan,
Asymptotic stability of planar rarefaction waves under periodic perturbations
for 3-d Navier-Stokes equations,
\emph{Adv.\ Math.} \textbf{404} (2022), 108452.

\bibitem{KVW2023}
M. J. Kang, A. F. Vasseur, Y. Wang,
Time-asymptotic stability of composite waves of viscous shock and rarefaction
for barotropic Navier-Stokes equations,
\emph{Adv.\ Math.}\ \textbf{419} (2023), 108963.

\bibitem{Kang-V-NS17}
M.-J. Kang, A. Vasseur,
Contraction property for large perturbations of shocks of the barotropic Navier-Stokes system,
\emph{J.\ Eur.\ Math.\ Soc.}\ \textbf{23} (2021), no.~2, 585--638.

\bibitem{KangVasseur2016}
M.-J. Kang and A. F. Vasseur,
Criteria on contractions for entropic discontinuities of systems of conservation laws,
\emph{Arch. Ration. Mech. Anal.} \textbf{222} (2016), 343--391.

\bibitem{KangVasseur2017}
M. J. Kang, A. F. Vasseur,
L
2
L 
2
 -contraction for shock waves of scalar viscous conservation laws,
\emph{Ann. Inst. H. Poincar'e C Anal. Non Lin'eaire}
\textbf{34} (2017), 139--156.

\bibitem{KVW2025}
M.-J. Kang, A. F. Vasseur, and Y. Wang,
Time-asymptotic stability of generic Riemann solutions for compressible Navier-Stokes-Fourier equations,
\emph{Arch. Ration. Mech. Anal.} \textbf{249} (2025), Article 42.

\bibitem{KM1985}
S. Kawashima, A. Matsumura, Asymptotic stability of traveling wave solutions of systems for one-dimensional gas motion, \emph{Comm. Math. Phys.} \textbf{101} (1985), 97--127.

\bibitem{KMV2026}
Y. S. Kwon, J. Meng, A. F. Vasseur,
a
a-contraction applied to the time-asymptotic stability of weak shocks for a general 1-D viscous system,
\emph{arXiv preprint} arXiv:2611.01258 (2026).

\bibitem{LegerVasseur2011}
N. L'eger, A. F. Vasseur,
Relative entropy and the stability of shocks and contact discontinuities for systems of conservation laws with non-BV perturbations,
\emph{Arch. Ration. Mech. Anal.} \textbf{201} (2011), 271--302.

\bibitem{LiMeiYuan2025}
Y. Li, Y. Mei, Y. Yuan,
Asymptotic stability of shock profiles and rarefaction waves to the Navier-Stokes-Poisson system under space-periodic perturbations,
\emph{J. Differential Equations} \textbf{420} (2025), 400--449.

\bibitem{LiuWangXu2023}
L. Liu, D. Wang, L. Xu, Asymptotic stability of the combination of a viscous contact wave with two rarefaction waves for 1-D Navier-Stokes equations under periodic perturbations, \emph{J. Differential Equations} \textbf{346} (2023), 254--276.

\bibitem{Liu1985}
T. P. Liu, Nonlinear stability of shock waves for viscous conservation laws, \emph{Mem. Amer. Math. Soc.} \textbf{56} (1985), no.~328.

\bibitem{LiuZeng2015}
T. P. Liu, Y. Zeng, Shock waves in conservation laws with physical viscosity,
\emph{Mem. Amer. Math. Soc.} \textbf{234} (2015), no.~1105.

\bibitem{MZ2004}
C. Mascia, K. Zumbrun,
Stability of large-amplitude viscous shock profiles of
hyperbolic-parabolic systems,
\emph{Arch. Ration. Mech. Anal.} \textbf{172} (2004), 93--131.

\bibitem{MN1986}
A. Matsumura, K. Nishihara,
Asymptotics toward the rarefaction waves of the solutions of a one-dimensional model system for compressible viscous gas,
\emph{Japan J.\ Appl.\ Math.}\ \textbf{3} (1986), 1--13.

\bibitem{MN1985}
A. Matsumura, K. Nishihara, On the stability of travelling wave solutions of a one-dimensional model system for compressible viscous gas, \emph{Japan J. Appl. Math.} \textbf{2} (1985), 17-25.

\bibitem{MW2010}
A. Matsumura, Y. Wang, Asymptotic stability of viscous shock wave for a one-dimensional isentropic model of viscous gas with density dependent viscosity, \emph{Methods Appl. Anal.} \textbf{17} (2010), 279-290.

\bibitem{MN1992}
A. Matsumura, K. Nishihara, Global stability of the rarefaction wave of a one-dimensional model system for compressible viscous gas, \emph{Comm. Math. Phys.} \textbf{144} (1992), 325--335.

\bibitem{MV2008}
A. Mellet, A. F. Vasseur,
Existence and uniqueness of global strong solutions for one-dimensional compressible Navier-Stokes equations,
\emph{SIAM J. Math. Anal.} \textbf{39} (2007/08), no. 4, 1344-1365.

\bibitem{Meng2025}
J. Meng, Time-asymptotic stability of composite weak planar waves for a general 
n
×
n
n×n multi-D viscous system,
\emph{arXiv preprint} arXiv:2501.14188 (2025).

\bibitem{NYZ2004}
K. Nishihara, T. Yang, H. Zhao, Nonlinear stability of strong rarefaction waves for compressible Navier-Stokes equations, \emph{SIAM J. Math. Anal.} \textbf{35} (2004), 1561--1597.

\bibitem{Riemann-1860}
B. Riemann,
"Uber die Fortpflanzung ebener Luftwellen von endlicher Schwingungsweite, \emph{Abhandlungen der Königlichen Gesellschaft der Wissenschaften zu Göttingen}\ \textbf{8} (1860), 43-65.

\bibitem{SzepessyXin1993}
A. Szepessy, Z. P. Xin,
Nonlinear stability of viscous shock waves,
\emph{Arch. Ration. Mech. Anal.} \textbf{122} (1993), 53--103.

\bibitem{VasseurYao2016}
A. F. Vasseur, L. Yao, Nonlinear stability of viscous shock wave to one-dimensional compressible isentropic Navier-Stokes equations with density dependent viscous coefficient, \emph{Commun. Math. Sci.} \textbf{14} (2016), 2215--2228.

\bibitem{XYY2019}
Z. Xin, Q. Yuan, Y. Yuan, Asymptotic stability of shock waves and rarefaction waves under periodic perturbations for 1-D convex scalar conservation laws, \emph{SIAM J. Math. Anal.} \textbf{51} (2019), 2971-2994.

\bibitem{XYY2021}
Z. Xin, Q. Yuan, Y. Yuan, Asymptotic stability of shock profiles and rarefaction waves under periodic perturbations for 1-D convex scalar viscous conservation laws, \emph{Indiana Univ. Math. J.} \textbf{70} (2021), 2295--2349.

\bibitem{QianYuan2025}
Q. Yuan, Time-asymptotic stability of planar Navier-Stokes shocks with spatial oscillations, \emph{Sci. China Math.} \textbf{68} (2025), 1355-1392.

\bibitem{YuanYuan2022}
Q. Yuan, Y. Yuan, Periodic perturbations of a composite wave of two viscous shocks for 1-d full compressible Navier-Stokes equations, \emph{SIAM J. Math. Anal.} \textbf{54} (2022), 2876--2905.
\end{thebibliography}
\end{document}